\documentclass[11pt,a4paper]{article}

\usepackage[T1]{fontenc}
\usepackage[utf8]{inputenc}
\usepackage{lmodern}
\usepackage{amsmath,amssymb,amsthm,mathtools}
\usepackage{booktabs}
\usepackage{array}
\usepackage{enumitem}
\usepackage{geometry}
\usepackage{indentfirst}
\usepackage{xcolor}
\usepackage{microtype}
\usepackage{needspace}
\usepackage[final,backref=page]{hyperref}

\allowdisplaybreaks[0]
\setlist[enumerate]{itemsep=2pt,topsep=3pt}
\hypersetup{
  colorlinks=true,
  linkcolor=black,
  citecolor=black,
  urlcolor=black,
  pdftitle={A circular Dunkl--Williams constant in complex Banach spaces},
  pdfauthor={Haiying Li, Yijia Zhao and Yongjin Li}
}

\newtheorem{theorem}{Theorem}[section]
\newtheorem{proposition}[theorem]{Proposition}
\newtheorem{lemma}[theorem]{Lemma}
\newtheorem{corollary}[theorem]{Corollary}
\theoremstyle{definition}
\newtheorem{example}[theorem]{Example}

\let\C\relax
\newcommand{\C}{\mathbb C}
\newcommand{\T}{\mathbb T}
\newcommand{\DW}{\mathrm{DW}}
\newcommand{\DC}{\mathrm{DW}_{C}}
\newcommand{\norm}[1]{\lVert#1\rVert}
\newcommand{\proofheading}[1]{%
  \par\noindent\hspace*{2em}%
  \textbf{\boldmath #1}\enspace\ignorespaces}

\title{\textbf{A circular Dunkl--Williams constant in complex Banach spaces}}

\author{Haiying Li, Yijia Zhao\\[2mm]
\small School of Mathematics and Statistics,\\
\small Henan Normal University,\\
\small Xinxiang 453007, China\\
\small \texttt{lihaiying@htu.edu.cn (Haiying Li)}\\
\small \texttt{zhaoyijia20259@stu.htu.edu.cn (Yijia Zhao)}\\[2mm]
Yongjin Li\\[2mm]
\small Department of Mathematics, Sun Yat-sen University,\\
\small Guangzhou 510275, Guangdong, China\\
\small \texttt{stslyj@mail.sysu.edu.cn}}
\date{}

\begin{document}
\maketitle

\begin{abstract}
We introduce the circular Dunkl--Williams constant $\DC(X)$ for every nonzero complex Banach space $X$ and establish its sharp range $[2,9/4]$. The equality $\DC(X)=2$ characterizes complex Hilbert spaces. For any sequence $(X_n)$ of nonzero complex Banach spaces, $\DC(X_n)\to2$ if and only if $C_{NJ}(X_n)\to1$, where $C_{NJ}$ is the von Neumann--Jordan constant. The equality $\DC(X)=9/4$ holds if and only if there exists a norm $N$ on $\C^2$, bounded between two explicit norms, such that $(\C^2,N)$ is finitely representable in $X$. The extremal plane for circular means is unique up to complex linear isometry whenever $1\le q<\infty$. In terms of the complex convexity moduli $H_q^X$,  we obtain the inequality
$\DW_{C,q}(X)\le 9/4-[H_q^X(1/2)]^2$ for $1\le q\le\infty$,
where $\DW_{C,\infty}=\DC$. Suppose that $\dim_{\C}X_n\ge2$ and $\DC(X_n)\to2$. Then
$\left|\frac{1+H_q^{X_n}(r)}{\sqrt{1+r^2}}-1\right|$
tends to zero as $n\to\infty$, uniformly in $2\le q\le\infty$ and $r\ge0$. We also obtained explicit estimates for complex $L_p$ spaces. We further prove that $\DC$ is not invariant under the duality conditions. Finally, for $1 \le q \le \infty$ and $r \ge 0$, the complex convexity moduli of $c_0$ and $\ell_\infty^2$ are the same, but their $\DW_{C,q}$ are different when $1 \le q < \infty$. 
\end{abstract}



\section{Introduction}
Let $X$ be a nonzero Banach space. The  Dunkl--Williams constant  $\DW(X)$ was defined:
\[
 \DW(X)=\sup_{x,y\ne0,\ x\ne y}
 \frac{\norm{x}+\norm{y}}{\norm{x-y}}
 \left\|\frac{x}{\norm{x}}-\frac{y}{\norm{y}}\right\|.
\]
Dunkl and Williams~\cite{DW} showed that $\DW(X)\le4$. Jim\'enez-Melado, Llorens-Fuster and Mazcu\~n\'an-Navarro~\cite{JLM} subsequently studied the interaction between this constant and nonsquareness, convexity and fixed points. When $X$ is complex, $\DW(X)$ is unchanged if we pass to the underlying real space. For instance, $\DW(\ell_1^2)=\DW(\ell_\infty^2)=4$, although their unit balls differ in complex convexity.

In the following, $X$ denotes a non-zero complex Banach space, and $X^*$ represents its complex dual space.The unit sphere, closed unit ball and unit circle are denoted by
\[
 S_X=\{x\in X:\norm{x}=1\},\qquad B_X=\{x\in X:\norm{x}\le1\},\qquad \T=\{\zeta\in\C:|\zeta|=1\},
\]
respectively.We use complex subspaces and complex linear isomorphisms to define finite representability

Introduce a symbol to uniformly represent the maximum phase value. Given two vectors $x,y\in X$,~put
\[
 M(x,y)=\max_{\zeta\in\T}\norm{x+\zeta y}\qquad(x,y\in X).
\]
Then, the circular Dunkl--Williams constant of $X$ is defined by
\begin{equation}\label{def}
 \boxed{\displaystyle
 \DC(X)=\sup_{\substack{u,v\in S_X\\0\le r\le1}}
 (1+r)\frac{\displaystyle\max_{|\zeta|=1}\norm{u+\zeta v}}
 {\displaystyle\max_{|\zeta|=1}\norm{u+r\zeta v}}.}
\end{equation}

Next, compare these two constants. Suppose $\|x\|\ge\|y\|>0$, and set $u=x/\|x\|$, $v=-y/\|y\|$, and $r=\|y\|/\|x\|$. Then the classical ratio can be written as $(1+r)\|u+v\|/\|u+rv\|$. Conversely, whenever $0<r\le1$ and $u+rv\neq 0$, any ratio of this form can be obtained by taking $x=u$ and $y=-rv$. Takahashi and Kato~\cite{TK} used weighted chords, while Alonso and Martín~\cite[Proposition 1]{AM} gave the corresponding formula, differing only in that they replaced $v$ by $-v$. When $r=1$, the ratio equals $2$ whenever the expression is defined; the same result is obtained by taking $u=v$ when $0<r<1$. Taking the limit as $r\to 0$ does not change the value of the supremum.

Next, replace $v$ by $\zeta v$ and take the maximum over the entire quotient as $\zeta\in\T$. Since the map $v\mapsto\zeta v$ maps $S_X$ onto itself, the resulting supremum over $u,v\in S_X$ with $0<r<1$ is still $\DW(X)$.

Kirk and Smiley~\cite{KS} proved that $\DW(X)=2$ characterizes inner product spaces. A natural question is whether $\DC(X)=2$ likewise forces the norm to arise from a complex inner product. However, the inequality $\DC(X)\le\DW(X)$ alone is not sufficient to answer this question.Theorem~\ref{hilb-rigid}, however,  gives an affirmative answer in all dimensions. To prove it, we first reduce the problem to the complex plane. In the complex plane, a Hermitian quadratic form that is tangent to the square norm from above gives rise to a linear reflection that preserves the norm near the point of tangency. Constructing such a reflection makes the square of the norm a real-analytic function on an open set.

This function coincides with a Hermitian quadratic form at this point, while the tangency estimate extends this coincidence to all directions.

Theorem~\ref{nj-stability} provides a version of this result for the approximate parallelogram law: $\DC(X_n) \to 2$ if and only if $C_{NJ}(X_n) \to 1$, even when the dimension varies.

By Theorem~\ref{rigid}, $\DC(X) = 9/4$ if and only if $(\mathbb{C}^2, N)$ is finitely representable in $X$ for some norm $N$ lying between the two bounds in Equation~\eqref{sandwich}.

For the circular mean for $1 \leq q < \infty$, Theorem~\ref{finite-rigidity} states that, under complex linear isometries, there are only planes with maximal norm.
On the outer circle, one supporting functional suffices to give the maximum at a single phase, whereas a finite mean can reach the same bound only if equality holds at every phase.
The example of $c_0$ shows why finite representability is needed even in this case.

Consider the dual planes $\ell_1^2$ and $\ell_\infty^2$. For both, $\DW=4$, the James constant is $J=2$, and the von Neumann--Jordan constant is $C_{NJ}=2$. Their $\DC$ values, by contrast, are far apart:
\[
 \DC(\ell_1^2)<20/9<9/4=\DC(\ell_\infty^2).
\]
So $\DC$ can change under duality (Corollary~\ref{duality}). Alonso and Mart\'in~\cite{AM} asked whether $\DW$ can change under duality as well. In a recent preprint, Qi and Liu~\cite[Theorem~5.3]{QL} answer this question in the negative: they prove that $\DW(X)=\DW(X^*)$ for every nonzero real or complex normed space $X$.

Globevnik~\cite{Glob} uses disks in the unit ball to prove that $L_1$ is complex uniformly convex. Davis, Garling, and Tomczak-Jaegermann~\cite{DGT} considered two types of norms: one defined by a maximum and the other by an integral average. Dilworth~\cite{Dil} compared two notions of convexity; Blasco and Pavlović~\cite{BP} used these two notions in their study of vector-valued analytic functions. In our notation, the maximum modulus and Jarosz's~\cite{Jar} parameter $\lambda(X)$ can be expressed as
\[
 H_\infty^X(r)=\inf_{u,v\in S_X}M(u,rv)-1\quad(r\ge0), \qquad \lambda(X)=1+H_\infty^X(1).
\]
For the other parameter, Jarosz first takes the minimum over the phases and then the supremum over the pairs. In \eqref{def}, each pair determines a polynomial $z\mapsto u+zv$, and this polynomial is used at both radii. Theorem~\ref{one-radius} states that, for $1\le q\le\infty$, $\tfrac94-\DW_{C,q}(X)\ge\bigl(H_q^X(1/2)\bigr)^2$, where $q=\infty$ denotes the supremum over the circle. As for the upper endpoint, Corollary~\ref{jar-end} relates it to $\lambda(X)$. Let $X_n$ be complex Banach spaces with $\dim_{\C}X_n\ge2$. Corollary~\ref{hilbert-modulus} shows that if $\DC(X_n)\to2$, then $(1+H_q^{X_n}(r))/\sqrt{1+r^2}$ converges uniformly to $1$ for $r\ge0$ and $2\le q\le\infty$.

For a real Radon plane $X$, the identity $IB(X)\DW(X)=2$~\cite[Theorem~3.5]{Miz2016} and Mizuguchi's estimates for $IB(X)$~\cite[Theorems~2.9 and~2.10]{Miz} yields $\DW(X)\le9/4$.
By Mizuguchi's equality criterion, $\DW(X)=9/4$ if and only if the unit sphere is an affine regular hexagon.
Alonso and Mart\'in~\cite[Example~1]{AM} directly computed the constant of this plane, while Fu, Xie, and Li~\cite[Proposition~2.16 and Theorem~2.18]{FXL} obtained the same characterization under Singer orthogonality.
In Section~\ref{sec:planes}, we obtained this hexagon on the real section of the complex extremal plane. There are also related deformations, some using Birkhoff orthogonality~\cite{FXLB} and others modifying the weights in front of the ratio expressions~\cite{ZLW}.

Both types of circular ratios can be derived from Singer orthogonality. Let $u,v\in S_X$, and define $U(\zeta)=u$ and $V(\zeta)=\zeta v$. In $C(\mathbb T;X)$ and $L_q(\mathbb T;X)$ ($1\le q<\infty$) equipped with the normalized arc measure, both functions have norm 1. For $0<r\le 1$, normalizing $U$ and $-rV$ yields $U$ and $-V$. By rotational invariance, $\|U+V\|=\|U-V\|$, so $U$ and $-rV$ are Singer-orthogonal. The corresponding classical DW ratios are precisely the double-radius ratios in the maximum-norm version and the $q$-mean version, respectively.

\section{Sharp bounds and characterization of the upper endpoint}\label{sec:main}
Complex Hahn--Banach {\cite[Theorem~3.3 and its corollary]{RudinFA}} gives
\begin{equation}\label{dual}
 M(x,y)=\max_{f\in B_{X^*}}\bigl(|f(x)|+|f(y)|\bigr)
 \qquad(\forall\,x,y\in X).
\end{equation}
In fact, by aligning the two scalar terms, each sum is at most $M(x,y)$. Taking a normalized functional at the phase where the maximum is attained yields the reverse inequality and the attainment of the maximum (the zero pair clearly satisfies this). Hence, $M(au,bv)$ is non-decreasing in each of the two nonnegative coefficients $a$ and $b$. For $u,v\in S_X$, we have $M(u,rv)\ge1$ for $r\ge0$, and the map $r\mapsto M(u,rv)$ is 1-Lipschitz continuous on $[0,\infty)$.

\begin{theorem}\label{sharp}
For every nonzero complex Banach space $X$,
\[
 2\le\DC(X)\le\min\{\DW(X),9/4\}.
\]
{The fixed-radius estimate is}
\[
 \sup_{u,v\in S_X}(1+r)\frac{M(u,v)}{M(u,rv)}
 \le (1+r)(2-r)\qquad(\forall\,r\in[0,1]).
\]
{For $X=\ell_\infty^2$, equality holds for every $r\in[0,1]$. Moreover,}
\begin{equation}\label{modbound}
 \DC(X)\le\max_{0\le r\le1}
 (1+r)\left(1+\frac{1-r}{1+H_\infty^X(r)}\right).
\end{equation}
In particular, $H_\infty^X(1/2)>0\Longrightarrow\DC(X)<9/4$.
\end{theorem}
\begin{proof}
Using the phases $\pm1$ gives
\[
 \begin{aligned}
 1=\left\|\frac{(u+rv)+(u-rv)}{2}\right\|
 &\le\frac{\norm{u+rv}+\norm{u-rv}}{2}\\
 &\le M(u,rv)
 \qquad(u,v\in S_X,\ r\in[0,1]).
 \end{aligned}
\]
Thus every denominator in \eqref{def} is positive. For any
$u,v\in S_X$, the choice $r=1$ gives
\[
 \DC(X)=\sup_{\substack{a,b\in S_X\\t\in[0,1]}}
 (1+t)\frac{M(a,b)}{M(a,tb)}
 \ge (1+1)\frac{M(u,v)}{M(u,v)}=2.
\]

Fix $u,v\in S_X$. For $r\in(0,1)$ and $\zeta\in\T$, take
$x=u$ and $y=-r\zeta v$. Then $0<\norm{y}=r<1=\norm{x}$, so
$x,y\ne0$ and $x\ne y$. The definition of $\DW(X)$ \cite{DW,JLM} gives
\[
 \begin{aligned}
 (1+r)\norm{u+\zeta v}
 &=\bigl(\norm{x}+\norm{y}\bigr)
   \left\|\frac{x}{\norm{x}}-\frac{y}{\norm{y}}\right\|\\
 &\le \DW(X)\norm{x-y}
 = \DW(X)\norm{u+r\zeta v}
 \qquad(\forall\,\zeta\in\T).
 \end{aligned}
\]
Since both sides of the inequality are continuous functions of $r$, the inequality holds throughout the entire interval $[0,1]$.
Taking the maximum phase value gives
\[
 \begin{aligned}
 (1+r)M(u,v)&=(1+r)\max_{\zeta\in\T}\norm{u+\zeta v}\\
 &\le\DW(X)\max_{\zeta\in\T}\norm{u+r\zeta v}
 =\DW(X)M(u,rv)\qquad(r\in[0,1]).
 \end{aligned}
\]
Since $M(u,rv)>0$, division gives $(1+r)M(u,v)/M(u,rv)\le\DW(X)$, and
\[
 \DC(X)=\sup_{\substack{u,v\in S_X\\0\le r\le1}}
 (1+r)\frac{M(u,v)}{M(u,rv)}\le\DW(X).
\]

The triangle inequality gives
\[
 \begin{aligned}
 \norm{u+\zeta v}
 &=\norm{(u+r\zeta v)+(1-r)\zeta v}\\
 &\le \norm{u+r\zeta v}+(1-r)\norm{\zeta v}
 =\norm{u+r\zeta v}+1-r
 \qquad(\forall\,\zeta\in\T).
 \end{aligned}
\]
Thus
\[
 M(u,v)\le\max_{\zeta\in\T}\bigl(\norm{u+r\zeta v}+1-r\bigr)
 =M(u,rv)+1-r.
\]
Since $M(u,rv)\ge1$ and $1-r\ge0$,
\[
 \frac{M(u,v)}{M(u,rv)}
 \le 1+\frac{1-r}{M(u,rv)}
 \le 1+(1-r)=2-r.
\]
Then
\begin{equation}\label{parabola}
 (1+r)\frac{M(u,v)}{M(u,rv)}
 \le (1+r)(2-r)=\tfrac94-(r-\tfrac12)^2
 \qquad(u,v\in S_X,\ r\in[0,1]).
\end{equation}
Consequently $\DC(X)\le\max_{r\in[0,1]}(1+r)(2-r)=\tfrac94$.
This yields $\DC(X)\le\min\{\DW(X),9/4\}$.

For the complex plane $\ell_\infty^2$, let $r\in[0,1]$ and take $u_r=(1-r,1)$ and $v=(1,0)$. The triangle inequality gives
\[
 \begin{aligned}
 |1-r+r\zeta|&\le 1-r+r=1,\\
 \norm{u_r+r\zeta v}_\infty&=\max\{|1-r+r\zeta|,1\}=1
 \qquad(\forall\,\zeta\in\T).
 \end{aligned}
\]
On the outer circle, $|1-r+\zeta|\le2-r$ and $2-r\ge1$, so
\[
 \norm{u_r+\zeta v}_\infty=\max\{|1-r+\zeta|,1\}\le2-r
 \qquad(\forall\,\zeta\in\T).
\]
At $\zeta=1$, $\norm{u_r+v}_\infty=\max\{2-r,1\}=2-r$. Thus
\[
 M(u_r,rv)=1,\qquad M(u_r,v)=2-r,\qquad
 (1+r)\frac{M(u_r,v)}{M(u_r,rv)}=(1+r)(2-r).
\]

Returning to $X$, the definition of the maximum modulus gives
\[
 M(u,rv)\ge \inf_{a,b\in S_X} M(a,rb)
 =1+H_\infty^X(r)\ge1
 \qquad(u,v\in S_X,\ r\in[0,1]).
\]
Since $1-r\ge0$, the triangle estimate above therefore gives
\[
 \frac{M(u,v)}{M(u,rv)}
 \le 1+\frac{1-r}{M(u,rv)}
 \le 1+\frac{1-r}{1+H_\infty^X(r)}.
\]
Then
\[
 (1+r)\frac{M(u,v)}{M(u,rv)}
 \le g(r):=(1+r)\left(1+\frac{1-r}{1+H_\infty^X(r)}\right).
\]
To verify continuity of $g$, fix $r,s\in[0,1]$. It is easy to see that $g$ is continuous on the compact
interval $[0,1]$. Thus
\[
 \DC(X)=\sup_{r\in[0,1]}\sup_{u,v\in S_X}
 (1+r)\frac{M(u,v)}{M(u,rv)}
 \le\sup_{r\in[0,1]}g(r)=\max_{r\in[0,1]}g(r),
\]
which proves \eqref{modbound}.

Finally, suppose $H_\infty^X(1/2)>0$. Then
\[
 g(1/2)=\frac32\left(1+\frac{1/2}{1+H_\infty^X(1/2)}\right)
 <\frac32\left(1+\frac12\right)=\frac94.
\]
By nonnegativity of $H_\infty^X(r)$ and \eqref{parabola},
\[
 g(r)\le(1+r)(2-r)<\tfrac94
 \qquad\bigl(\forall\,r\in[0,1]\setminus\{\tfrac12\}\bigr).
\]
Since $g$ attains its maximum on $[0,1]$, \eqref{modbound} gives
$\DC(X)<9/4$.
\end{proof}

The next result identifies the entire shape of the circular maximum for an extremizing sequence. A plane $E$ is finitely representable in $X$ when
\[
 \forall\,\varepsilon>0\quad
 \exists\ \text{a complex linear embedding }T:E\hookrightarrow X
 \quad\text{with}\quad \norm{T}\,\norm{T^{-1}}<1+\varepsilon,
\]
where $T^{-1}$ is taken on $T(E)$.

\begin{theorem}\label{rigid}
Let $X$ be a nonzero complex Banach space. The following conditions are equivalent.
\begin{enumerate}[label=\textup{(\roman*)}]
\item $\DC(X)=9/4$.
\item There exist sequences $(u_n)_{n\ge1}$ and $(v_n)_{n\ge1}$ in $S_X$ such that
\[
 \sup_{t\in[0,1]}
 \left|M(u_n,tv_n)-\max\{1,\tfrac12+t\}\right|\longrightarrow0.
\]
\item There is a norm $N$ on $\C^2$ such that $(\C^2,N)$ is finitely
representable in $X$ and
\begin{equation}\label{sandwich}
 \max\{|a|,|a/2+b|\}\ \le\ N(a,b)\ \le\
 \max\{|a|,|a|/2+|b|\}\qquad(a,b\in\C).
\end{equation}
\end{enumerate}
If $\dim_{\C}X<\infty$, condition \textup{(iii)} is equivalent to $X$
containing an isometric copy of a plane satisfying \eqref{sandwich}.
{For $u,v\in S_X$ and $r\in[0,1]$,}
\[
 (1+r)\frac{M(u,v)}{M(u,rv)}\ge \tfrac94-\eta
 \quad\Longrightarrow\quad |r-\tfrac12|\le\sqrt{\eta}
 \qquad(\eta\ge0).
\]
{Consequently, if the quotients of admissible triples $(u_n,v_n,r_n)$ tend to $9/4$, then $r_n\to1/2$.}
\end{theorem}

\begin{proof}
By \eqref{parabola}, whenever the quotient is at least $9/4-\eta$,
\[
 \tfrac94-\eta
 \le (1+r)\frac{M(u,v)}{M(u,rv)}
 \le \tfrac94-(r-\tfrac12)^2
 \quad\Longrightarrow\quad
 (r-\tfrac12)^2\le\eta
 \quad\Longrightarrow\quad |r-\tfrac12|\le\sqrt{\eta}.
\]
In particular, for any sequence of admissible triples with quotient
$Q_n\to9/4$, set $\eta_n=9/4-Q_n\ge0$. The estimate above gives
$|r_n-\tfrac12|\le\sqrt{\eta_n}\to0$.

\smallskip
\proofheading{\((\mathrm{i})\Rightarrow(\mathrm{ii})\).}\par\nopagebreak[4]
Suppose $\DC(X)=9/4$.  Choose triples
$(u_n,v_n,r_n)\in S_X\times S_X\times[0,1]$ such that
\[
 (1+r_n)\frac{M(u_n,v_n)}{M(u_n,r_n v_n)}\longrightarrow\frac94 .
\]
From the above, we know that $r_n\to1/2$. Set $m_n(t)=M(u_n,tv_n)$.
 Theorem~\ref{sharp} gives
\[
 (1+r_n)\frac{m_n(1)}{m_n(r_n)}
 \le(1+r_n)\left(1+\frac{1-r_n}{m_n(r_n)}\right)
 \le (1+r_n)(2-r_n).
\]
with
$(1+r_n)(2-r_n)\to9/4$. We claim that $m_n(r_n)\to1$. The converse does not hold.
Since $m_n(r_n)\ge1$, there exist $\delta>0$ and a subsequence
$(n_k)$ with $m_{n_k}(r_{n_k})\ge1+\delta$. Along this subsequence,
\[
 \begin{aligned}
 \limsup_{k\to\infty}(1+r_{n_k})
 \left(1+\frac{1-r_{n_k}}{m_{n_k}(r_{n_k})}\right)
 &\le\lim_{k\to\infty}(1+r_{n_k})
 \left(1+\frac{1-r_{n_k}}{1+\delta}\right)\\
 &=\frac32\left(1+\frac{1}{2(1+\delta)}\right)<\frac94.
 \end{aligned}
\]
This contradicts the fact that the lower bound tends to $9/4$. Hence $m_n(r_n)\to1$.
The Lipschitz estimate for $M$
in the proof of Theorem~\ref{sharp} gives
\[
 |m_n(t)-m_n(s)|\le|t-s|\qquad(\forall\,s,t\in[0,1]).
\]
In particular,
\[
 |m_n(1/2)-1|
 \le |1/2-r_n|+|m_n(r_n)-1|\longrightarrow0 .
\]
Thus $m_n(1/2)\to1$. The identity
\[
 m_n(1)=
 \left((1+r_n)\frac{m_n(1)}{m_n(r_n)}\right)
 \frac{m_n(r_n)}{1+r_n}
 \longrightarrow \frac94\cdot\frac23=\frac32
\]
now gives the outer-circle limit.

From the monotonicity, it follows that
\[
 0\le m_n(t)-1\le m_n(1/2)-1 \qquad(0\le t\le\tfrac12).
\]
from the Lipschitz bound:
\[
 \begin{aligned}
 m_n(1)-m_n(t)&\le |1-t|=1-t,\\
 m_n(t)-m_n(1/2)&\le |t-\tfrac12|=t-\tfrac12
 \qquad(\tfrac12\le t\le1).
 \end{aligned}
\]
Thus
\[
 m_n(1)-(1-t)\le m_n(t)\le m_n(1/2)+t-\tfrac12.
\]
The left and right bounds converge uniformly to $\tfrac12+t$ on
$[1/2,1]$. Combining the two intervals gives
\[
 \sup_{t\in[0,1]}
 \left|M(u_n,tv_n)-\max\{1,\tfrac12+t\}\right|\longrightarrow0.
\]

\smallskip
\proofheading{\((\mathrm{ii})\Rightarrow(\mathrm{i})\).}\par\nopagebreak[4]
For the sequences in (ii), write $m_n(t)=M(u_n,tv_n)$. Evaluating
the uniform limit at $t=\tfrac12$ and $t=1$ gives
$m_n(1/2)\to1$ and $m_n(1)\to3/2$. Hence
\[
 \left(1+\frac12\right)\frac{M(u_n,v_n)}{M(u_n,v_n/2)}
 =\frac32\frac{m_n(1)}{m_n(1/2)}\longrightarrow\frac94 .
\]
Theorem~\ref{sharp} and the definition of $\DC(X)$ give
\[
 \tfrac94=\lim_{n\to\infty}\frac32\,\frac{m_n(1)}{m_n(1/2)}
 \le\DC(X)\le\tfrac94.
\]

\smallskip
\proofheading{\((\mathrm{ii})\Rightarrow(\mathrm{iii})\).}\par\nopagebreak[4]
First consider unit vectors $u,v$ in any complex Banach space with
$M(u,v/2)=1$ and $M(u,v)=3/2$ in its norm. Choose a norm-one
functional $g$ with $g(u)=1$.
By \eqref{dual},
\[
 1=M(u,v/2)\ge |g(u)|+\tfrac12|g(v)|
 =1+\tfrac12|g(v)|,
\]
so $g(v)=0$. Choose a norm-one functional $f$ attaining the maximum
in \eqref{dual} for $M(u,v)$. Writing $A=|f(u)|$ and $B=|f(v)|$ gives
\[
 A+B=\frac32,\qquad A+\frac B2\le1,\qquad B\le1 .
\]
In particular,
\[
 \tfrac12\le (A+B)-(A+\tfrac12B)=\tfrac12B\le\tfrac12
 \quad\Longrightarrow\quad B=1,\quad A=\tfrac12.
\]
Adjust the phase of $f$ and $v$ in the following way
\[
f_1=\frac{\overline{f(u)}}{|f(u)|}\,f,\qquad
\omega=\overline{f_1(v)}\in\T,\qquad v_1=\omega v.
\]
At this point, $\norm{f_1}=1$, $f_1(u)=\tfrac12$,
$f_1(v_1)=|f_1(v)|^2=1$, and $g(v_1)=\omega g(v)=0$.
In addition, $\omega\T=\T$, so for $t\ge0$ we have $M(u,tv_1)=M(u,tv)$.
Substituting $au+bv_1$ into $g$ and $f_1$ respectively, we obtain
\[
\norm{au+bv_1}\ge
\max\bigl\{|g(au+bv_1)|,|f_1(au+bv_1)|\bigr\}
=\max\{|a|,|a/2+b|\}.
\]

\proofheading{Case 1. $|b|\le|a|/2$.}
If $a=0$, then both coefficients are zero, and the upper bound clearly holds.
When $a\neq0$, let
$c=b/a$. Write $c=t\zeta$, where $t=|c|\le\tfrac12$ and $\zeta\in\T$
(if $t=0$, then any $\zeta$ is acceptable). By the monotonicity in \eqref{dual},
\[
 \norm{u+cv_1}=\norm{u+t\zeta v_1}
 \le\max_{\xi\in\T}\norm{u+t\xi v_1}
 =M(u,tv_1)\le M(u,v_1/2)=1.
\]
Hence $\norm{au+bv_1}=|a|\,\norm{u+cv_1}\le|a|$.
\proofheading{Case 2. $|b|>|a|/2$.}
Write $b=|b|\zeta$ with $\zeta\in\T$ and split
\[
 b=b_1+b_2,\qquad
 b_1=\frac{|a|}{2}\zeta,\qquad
 b_2=\left(|b|-\frac{|a|}{2}\right)\zeta .
\]
Here $|b_1|=|a|/2$, so $\norm{au+b_1v_1}\le|a|$ by Case~1.
Also $\norm{b_2v_1}=|b_2|=|b|-|a|/2$. So
\[
 \norm{au+bv_1}\le\norm{au+b_1v_1}+\norm{b_2v_1}
 \le |a|+|b|-\frac{|a|}{2}=\frac{|a|}{2}+|b|.
\]
Combining the two cases together with the estimates for $f_1$ and $g$, we obtain
\[
 \max\{|a|,|a/2+b|\}
 \le\norm{au+bv_1}
 \le\max\{|a|,|a|/2+|b|\}\qquad(a,b\in\C).
\]
The lower bound ensures that $(a,b)\mapsto au+bv_1$ is injective.
Thus $N(a,b)=\norm{au+bv_1}$ is a norm on $\C^2$ ,and satisfies the inequality \eqref{sandwich}.

Now take the sequences in (ii), with $m_n(t)=M(u_n,tv_n)$, define
$N_n(a,b)=\norm{au_n+bv_n}$. On the compact coefficient sphere
$K=\{(a,b)\in\C^2: |a|+|b|=1\}$, these seminorms satisfy $0\le N_n\le1$
and
\[
 |N_n(a,b)-N_n(a',b')|\le |a-a'|+|b-b'|.
\]
With these estimates, one can conclude that the family of functions is uniformly bounded and equicontinuous on the set $K$.
By the Arzel\`a--Ascoli theorem \cite[Theorem~7.25]{Rudin}, there exists a subsequence (renumbered as $n$) that converges uniformly on $K$. Extend its
limit to
\[
 N(a,b)=(|a|+|b|)\,N\!\left(\frac{(a,b)}{|a|+|b|}\right)
 \quad((a,b)\ne(0,0)),\qquad N(0,0)=0.
\]
For $R>0$, writing each nonzero coefficient vector as a positive
multiple of some vector in $K$ yields
\[
 \sup_{|a|+|b|\le R}|N_n(a,b)-N(a,b)|
 \le R\sup_K|N_n-N|\longrightarrow0.
\]
Taking the limit for the triangle inequality and 
$N_n(\lambda a,\lambda b)=|\lambda|N_n(a,b)$ (where $\lambda\in\C$), we see that $N$ is a seminorm.

Choose $g_n\in S_{X^*}$ with $g_n(u_n)=1$. By \eqref{dual},
\[
 1+\tfrac12|g_n(v_n)|\le m_n(1/2)\longrightarrow1
 \quad\Longrightarrow\quad g_n(v_n)\to0.
\]
Since $N_n(a,b)\ge |g_n(au_n+bv_n)|=|a+bg_n(v_n)|$ and
$N_n(0,b)=|b|\norm{v_n}=|b|$, taking the limit yields
\[
 \begin{aligned}
 N(a,b)&=\lim_{n\to\infty}N_n(a,b)
     \ge\lim_{n\to\infty}|a+bg_n(v_n)|=|a|,\\
 N(0,b)&=\lim_{n\to\infty}N_n(0,b)=|b|.
 \end{aligned}
\] In particular,
\[
 N(a,b)=0\quad\Longrightarrow\quad a=0,\ b=0,
 \qquad \ker N=\{(0,0)\}.
\]
It follows that $N$ is a norm and $c=\min_K N>0$. Put
$\delta_n=\sup_K|N_n-N|$ and $\varepsilon_n=\delta_n/c$.
Since $\delta_n\le\varepsilon_n N$ on $K$,  by homogeneity we obtain
\[
 (1-\varepsilon_n)N(a,b)\le N_n(a,b)
 \le (1+\varepsilon_n)N(a,b),\qquad \varepsilon_n\longrightarrow0 .
\]
For $\varepsilon_n<1$, the lower bound estimate ensures that
$T_n:(a,b)\mapsto au_n+bv_n$ injective. With $(\C^2,N)$ as its domain and having an inverse mapping on its range, it satisfies
\[
 \norm{T_n}\le1+\varepsilon_n,\qquad
 \norm{T_n^{-1}}\le(1-\varepsilon_n)^{-1}.
\]
Hence $1\le\norm{T_n}\,\norm{T_n^{-1}}
\le(1+\varepsilon_n)/(1-\varepsilon_n)\to1$.

Since $N_n(e_1)=N_n(e_2)=1$, both coordinate vectors are unit vectors
in the limit norm as well. Uniform convergence on the bounded coefficient
set $\{(1,t\zeta):t\in[0,1],\ \zeta\in\T\}$ gives
\[
 \max_{\zeta\in\T}N(1,t\zeta)
 =\lim_{n\to\infty}\max_{\zeta\in\T}N_n(1,t\zeta)
 =\max\{1,\tfrac12+t\}
 \qquad(\forall\,t\in[0,1]).
\]
Thus $e_1,e_2$ have the two exact circle maxima at $t=\tfrac12$
and $t=1$ in the Banach space $(\C^2,N)$. Applying the exact-pair
argument there gives $\omega\in\T$ such that
$\widetilde N(a,b)=N(a,\omega b)$ satisfies \eqref{sandwich}.
The map $S(a,b)=(a,\omega b)$ is an isometry from
$(\C^2,\widetilde N)$ onto $(\C^2,N)$. Therefore, the embedding of $T_n\circ S$ has the same distortion as $T_n$, thereby proving (iii)

\proofheading{The finite-dimensional case.}
Suppose $\dim_{\C}X<\infty$ and $\DC(X)=9/4$. By compactness of
$S_X\times S_X\times[0,1]$,there exists a subsequence along which the functional attains an extremum.
\[
 (u_{n_k},v_{n_k},r_{n_k})\longrightarrow (u,v,\tfrac12)
 \in S_X\times S_X\times[0,1],
\]
From the triangle inequality, we obtain
\[
 |M(x,y)-M(x',y')|
 \le\max_{\zeta\in\T}
 \bigl|\norm{x+\zeta y}-\norm{x'+\zeta y'}\bigr|
 \le\norm{x-x'}+\norm{y-y'}.
\]
Together with $M(u,rv)\ge1$, this shows that the quotient is continuous, so $(u,v,\tfrac12)$ attains the value $9/4$. Then
\[
 \frac94=\frac32\,\frac{M(u,v)}{M(u,v/2)}
 \le \frac32\left(1+\frac{1}{2M(u,v/2)}\right)\le\frac94.
\]
The equality in the final inequality gives $M(u,v/2)=1$, and hence $M(u,v)=3/2$.
Thus, there exists an isometric copy of a plane in $X$ satisfying \eqref{sandwich}.

\smallskip
\proofheading{\((\mathrm{iii})\Rightarrow(\mathrm{i})\).}\par\nopagebreak[4]
Let $E=(\C^2,N)$ be as in (iii). The bounds \eqref{sandwich}
give $N(e_1)=N(e_2)=1$. Fix $t\in[0,1]$. The upper bound gives
\[
 N(1,t\zeta)\le\max\{1,\tfrac12+t\}\qquad(\forall\,\zeta\in\T).
\]
At $\zeta=1$, the lower bound in \eqref{sandwich} gives
$N(1,t)\ge\max\{1,|1/2+t|\}=\max\{1,1/2+t\}$. Consequently
\[
 M_E(e_1,t e_2)=\max\{1,\tfrac12+t\},
\]
where $M_E$ denotes the circle maximum in the norm $N$.

Let $\varepsilon_n>0$ with $\varepsilon_n\to0$. Since $E$ can be finitely represented in $X$, for each $n$ there exists an embedding $S_n:E\to X$ such that $\norm{S_n}\norm{S_n^{-1}}\le1+\varepsilon_n$, where $S_n^{-1}$ is defined  on the image set $S_n(E)$.
Taking $T_n=\norm{S_n^{-1}}S_n$, we have
\[
 N(z)\le\norm{S_n^{-1}}\,\norm{S_nz}=\norm{T_nz}
 \le(1+\varepsilon_n)N(z)\qquad(z\in E).
\]
For $z=e_1+t\zeta e_2$, taking the maximum over $\zeta\in\T$ gives
\[
 M_E(e_1,t e_2)
 \le\max_{\zeta\in\T}\norm{T_ne_1+t\zeta T_ne_2}
 =M(T_ne_1,tT_ne_2)
 \le(1+\varepsilon_n)M_E(e_1,t e_2).
\]
$T_n e_1$ and $T_n e_2$ are not necessarily unit vectors. We set
\[
 u_n=\frac{T_ne_1}{\norm{T_ne_1}},\qquad
 v_n=\frac{T_ne_2}{\norm{T_ne_2}},\qquad u_n,v_n\in S_X.
\]
As $N(e_j)=1$ when $j=1,2$, we obtain
\[
 1\le\norm{T_ne_j}\le1+\varepsilon_n,\qquad
 \left\|T_ne_j-\frac{T_ne_j}{\norm{T_ne_j}}\right\|
 =\norm{T_ne_j}-1\le\varepsilon_n .
\]
Using the reverse triangle inequality,
\[
 \bigl|M(u_n,tv_n)-M(T_ne_1,tT_ne_2)\bigr|
 \le \norm{u_n-T_ne_1}+t\norm{v_n-T_ne_2}
 \le(1+t)\varepsilon_n .
\]
For $0\le t\le1$, we have $M_E(e_1,t e_2)\le3/2$.
Combining this with the earlier estimates, we can conclude
\[
 \sup_{t\in[0,1]}
 \bigl|M(u_n,tv_n)-M_E(e_1,t e_2)\bigr|
 \le 2\varepsilon_n+\tfrac32\varepsilon_n\longrightarrow0.
\]
Setting t equal to \(1/2\) and 1, respectively, we have: \(M(u_n,v_n/2)\) tends to 1, and \(M(u_n,v_n)\) tends to 3/2.
In the definition of $\DC(X)$, take $r=1/2$. Then
\[
 \frac32\frac{M(u_n,v_n)}{M(u_n,v_n/2)}
 \longrightarrow \frac32\cdot\frac{3/2}{1}=\frac94.
\]
Hence $\DC(X)\ge9/4$. The opposite inequality follows from
Theorem~\ref{sharp}, which proves (i).
\end{proof}

\section{Extremal planes, classical geometric constants, and flat discs}\label{sec:planes}
The two functions in \eqref{sandwich} are both norms.
With the change of coordinates $(a,b)\mapsto(a,a/2+b)$,
the lower one is just the norm of $\ell_\infty^2$.
The upper one gives another extremal plane.

\begin{proposition}\label{unsquare}
Let $E=(\C^2,N)$, where $N(a,b)=\max\{|a|,|a|/2+|b|\}$. Then
\[
 \DC(E)=\tfrac94,\qquad \max\{J(E),C_{NJ}(E)\}<2,
\]
whereas $\DC(\ell_\infty^2)=\tfrac94$ and $J(\ell_\infty^2)=C_{NJ}(\ell_\infty^2)=2$.
\end{proposition}
\begin{proof}
Since $|a/2+b|\le |a|/2+|b|$, we have
\[
 \max\{|a|,|a/2+b|\}
 \le N(a,b)=\max\{|a|,|a|/2+|b|\}\qquad(a,b\in\C).
\]
The identity embedding of $E$ into itself has distortion $1$. Thus
$E$ satisfies condition \textup{(iii)} of Theorem~\ref{rigid}, and
$\DC(E)=9/4$.

By the definition of the James constant {\cite[p.~277]{KMT}},
\[
 J(E)=\sup_{x,y\in S_E}\min\{N(x+y),N(x-y)\}.
\]
For $x,y\in S_E$, the triangle inequality gives $N(x\pm y)\le2$,
so $J(E)\le2$. The function $(x,y)\mapsto\min\{N(x+y),N(x-y)\}$
is continuous on the compact set $S_E\times S_E$. Suppose, to the contrary, that $J(E)=2$. Then there
is an attaining pair
$x=(a,b),y=(c,d)\in S_E$ such that
\[
 N(x+y)=N(x-y)=2.
\]
We examine the two branches of the maximum defining $N$.

\proofheading{Case 1.}
Suppose $|a+\sigma c|=2$ for some $\sigma\in\{1,-1\}$. Since
$|a|,|c|\le1$, equality holds throughout
\[
 2=|a+\sigma c|\le |a|+|c|\le2.
\]
Thus $|a|=|c|=1$. Equality in the scalar triangle inequality then gives
$\sigma c=a$. Also $N(x)=N(y)=1$ implies
$|a|/2+|b|\le1$ and $|c|/2+|d|\le1$, so $|b|,|d|\le1/2$. Thus the two signs give
\[
 \begin{aligned}
 |a+c|=2&\ \Longrightarrow\ c=a,\quad
 N(x-y)=N(0,b-d)=|b-d|\le |b|+|d|\le1,\\
 |a-c|=2&\ \Longrightarrow\ c=-a,\quad
 N(x+y)=N(0,b+d)=|b+d|\le |b|+|d|\le1.
 \end{aligned}
\]
Each inequality contradicts the assumed norm $2$ for the indicated vector.

\proofheading{Case 2.}
If $|a+c|<2$ and $|a-c|<2$, the weighted terms must give both values
$N(x\pm y)=2$. Since
\[
 \tfrac12(|a|+|c|)+|b|+|d|\le N(x)+N(y)=2,
\]
the coordinate triangle inequalities give
\[
 \begin{aligned}
 2&=\tfrac12|a+c|+|b+d|
 \le \tfrac12(|a|+|c|)+|b|+|d|\le2,\\
 2&=\tfrac12|a-c|+|b-d|
 \le \tfrac12(|a|+|c|)+|b|+|d|\le2.
 \end{aligned}
\]
All inequalities are equalities. Both coordinate weights are
positive, so equality in the two sums forces
\[
 |a+c|=|a-c|=|a|+|c|,\qquad
 |b+d|=|b-d|=|b|+|d|.
\]
Suppose, for contradiction, that $ac\ne0$. Equality for $a+c$ requires
the same phase, while equality for $a-c$ requires opposite phases.
This is a contradiction, so $ac=0$. The same reasoning gives
$bd=0$. Interchange $x$ and $y$ if necessary so that $a=0$.
Then $1=N(x)=|b|$ and $bd=0$ force $d=0$. Now
$1=N(y)=N(c,0)=|c|$, so
\[
 N(x\pm y)=N(\pm c,b)
 =\max\{1,\tfrac12+1\}=\tfrac32,
\]
contradicting $N(x\pm y)=2$ as well. Hence $J(E)<2$.

For the von Neumann--Jordan constant {\cite{Clarkson1937}}, we have
\[
 C_{NJ}(E)=\sup_{\substack{x,y\in E\\(x,y)\ne(0,0)}}
 \frac{N(x+y)^2+N(x-y)^2}{2\bigl(N(x)^2+N(y)^2\bigr)}.
\]
Set $s=N(x)$ and $t=N(y)$. By the triangle inequality,
\[
 \frac{N(x+y)^2+N(x-y)^2}{2(s^2+t^2)}
 \le\frac{(s+t)^2}{s^2+t^2}\le2.
\]
The quotient is invariant under a common positive scaling of $x,y$,
so the supremum can be taken over the compact set
$\{(x,y)\in E\times E:N(x)^2+N(y)^2=1\}$. On this set the denominator
is $2$, and the quotient is continuous, so it attains its maximum. Suppose, to the contrary, that $C_{NJ}(E)=2$.
Take a maximizing pair with $s^2+t^2=1$. Then
\[
 N(x+y)^2+N(x-y)^2=4,\qquad N(x\pm y)\le s+t\le\sqrt2 .
\]
Consequently $N(x+y)=N(x-y)=\sqrt2$ and $s+t=\sqrt2$. Equality in
$(s+t)^2\le2(s^2+t^2)$ gives $s=t=1/\sqrt2$. Set
$x_0=\sqrt2\,x$ and $y_0=\sqrt2\,y$. Then
\[
 N(x_0)=N(y_0)=1,\qquad
 N(x_0\pm y_0)=\sqrt2\,N(x\pm y)=2.
\]
This contradicts $J(E)<2$. Hence $C_{NJ}(E)<2$.

For $\ell_\infty^2$, take $u=(1,1)$ and $v=(1,-1)$. Then
\[
 \norm{u}_\infty=\norm{v}_\infty=1,\qquad
 u+v=(2,0),\qquad u-v=(0,2).
\]
Both $\norm{u+v}_\infty$ and $\norm{u-v}_\infty$ equal $2$.
Thus $\min\{\norm{u+v}_\infty,\norm{u-v}_\infty\}=2$, and the
von Neumann--Jordan quotient at $(u,v)$ is
\[
 \frac{\norm{u+v}_\infty^2+\norm{u-v}_\infty^2}
      {2\bigl(\norm{u}_\infty^2+\norm{v}_\infty^2\bigr)}
 =\frac{4+4}{2(1+1)}=2.
\]
The upper bounds $J(\ell_\infty^2),C_{NJ}(\ell_\infty^2)\le2$ follow
from the same triangle inequalities. Finally
$\DC(\ell_\infty^2)=9/4$ by Theorem~\ref{sharp}.
\end{proof}

Consider the real section of $E$. For real $a,b$, set $s=a$ and $t=b+a/2$. Then
\[
 \max\{|b+a/2|,|b-a/2|\}=|b|+|a|/2,
 \qquad N(a,b)=\max\{|s|,|t|,|s-t|\}.
\]
Equivalently,
\[
 N(a,b)=
 \begin{cases}
 \max\{|s|,|t|\},& st\ge0,\\
 |s|+|t|,& st<0.
 \end{cases}
\] Intersecting $|s|,|t|,|s-t|\le1$ gives the six vertices $\pm(1,0)$, $\pm(0,1)$ and $\pm(1,1)$. This is the real Radon plane in \cite[Example~2.17]{FXL}. The change of coordinates uses a real scalar identity. At $a=1,b=i$ the maximum of $|b\pm a/2|$ is $\sqrt{5}/2$, whereas $|b|+|a|/2=3/2$. Hence the real hexagonal formula alone does not determine the complex norm of $E$.

\begin{corollary}\label{jar-end}
{Let $X$ be a complex Banach space with $\dim_{\C}X\ge2$. Then
\[
 \lambda(X)=1\quad\Longrightarrow\quad \DC(X)=\tfrac94.
\]
The converse fails. More precisely, there exists a two-dimensional
complex Banach space $E$ such that
\[
 \DC(E)=\tfrac94,\qquad \lambda(E)>1.
\]}
\end{corollary}
\begin{proof}
We use the coefficient estimate behind Jarosz's finite-representability
criterion {\cite[p.~297, Section~2(i)]{Jar}}. By the definitions,
\[
 \lambda(X)=1+H_\infty^X(1)=\inf_{u,v\in S_X}M(u,v)\ge1.
\]
Consequently,
\[
 \lambda(X)=1\quad\Longleftrightarrow\quad
 (\forall\,\delta>0)\,(\exists\,u,v\in S_X)\quad M(u,v)\le1+\delta .
\]
Indeed the infimum gives the forward implication. Conversely, the
stated property implies $\lambda(X)\le1+\delta$ for every $\delta>0$,
and $\lambda(X)\ge1$ gives equality.

We first derive an estimate valid whenever $0\le\delta<1$ and
$u,v\in S_X$ satisfy $M(u,v)\le1+\delta$. By the complex Hahn--Banach theorem {\cite[Corollary to Theorem~3.3, p.~59]{RudinFA}},
choose $g,h\in S_{X^*}$ with $g(u)=h(v)=1$. By \eqref{dual},
\[
 1+|g(v)|\le M(u,v)\le1+\delta,\qquad
 1+|h(u)|\le M(u,v)\le1+\delta.
\]
In particular, $|g(v)|,|h(u)|\le\delta$. Fix $a,b\in\C$. If
$|a|\ge|b|$, evaluation at $g$ gives
\[
 \begin{aligned}
 \norm{au+bv}&\ge |g(au+bv)|=|a+b g(v)|\\
 &\ge |a|-\delta|b|\ge(1-\delta)\max\{|a|,|b|\}.
 \end{aligned}
\]
If $|a|<|b|$, evaluation at $h$ gives
\[
 \begin{aligned}
 \norm{au+bv}&\ge |h(au+bv)|=|a h(u)+b|\\
 &\ge |b|-\delta|a|\ge(1-\delta)\max\{|a|,|b|\}.
 \end{aligned}
\]
For the upper bound, \eqref{dual} gives
$|f(u)|+|f(v)|\le1+\delta$ for $f\in B_{X^*}$. Hence
\[
 \begin{aligned}
 |f(au+bv)|
 &\le |a|\,|f(u)|+|b|\,|f(v)|\\
 &\le \max\{|a|,|b|\}\bigl(|f(u)|+|f(v)|\bigr)
 \le (1+\delta)\max\{|a|,|b|\}.
 \end{aligned}
\]
Since $\norm{au+bv}=\sup_{f\in B_{X^*}}|f(au+bv)|$, taking this
supremum gives the upper bound. Combining the two bounds yields
\[
 (1-\delta)\max\{|a|,|b|\}\le\norm{au+bv}
 \le(1+\delta)\max\{|a|,|b|\}.
\]
Thus $T(a,b)=au+bv$ is a complex linear embedding of $\ell_\infty^2$
onto $\operatorname{span}_{\C}\{u,v\}$, taking the inverse on this
span. The two bounds give
\[
 \norm{T}\le1+\delta,\qquad \norm{T^{-1}}\le(1-\delta)^{-1},
 \qquad \norm{T}\,\norm{T^{-1}}\le\frac{1+\delta}{1-\delta}.
\]

If $\lambda(X)=1$, such pairs exist for arbitrarily small $\delta>0$.
Given $\varepsilon>0$, choosing $0<\delta<\varepsilon/(2+\varepsilon)$
makes the last bound strictly less than $1+\varepsilon$. Hence
$\ell_\infty^2$ is finitely representable in $X$. The lower norm in
\eqref{sandwich} is linearly isometric to the norm of $\ell_\infty^2$
via $(a,b)\mapsto(a,a/2+b)$ and is bounded above by the upper norm in
\eqref{sandwich} by the scalar triangle inequality. Thus condition
\textup{(iii)} of Theorem~\ref{rigid} holds, giving $\DC(X)=9/4$.
{The counterexample is given in Example~\ref{jar-counterexample} below.}
\end{proof}

\begingroup
\begin{example}\label{jar-counterexample}
Let $E=\C^2$ with the norm
\[
 N(a,b)=\max\{|a|,|a|/2+|b|\}.
\]
Then $\DC(E)=9/4$ and $\lambda(E)>1$.
\end{example}
\begin{proof}
By Proposition~\ref{unsquare}, $\DC(E)=9/4$ and $J(E)<2$.
Suppose, to the contrary, that $\lambda(E)=1$. The phasewise reverse
triangle estimate from the proof of Theorem~\ref{rigid} gives
\[
 |M(u,v)-M(u',v')|\le N(u-u')+N(v-v')\qquad(u,v,u',v'\in E).
\]
Thus $M$ is continuous on $S_E\times S_E$, which is compact.
Consequently $M(u,v)=\lambda(E)=1$ for some $u,v\in S_E$, and the
coefficient estimate in the proof of Corollary~\ref{jar-end}, with
$\delta=0$, gives
\[
 N(au+bv)=\max\{|a|,|b|\}\qquad(a,b\in\C).
\]
The resulting isometric embedding $\ell_\infty^2\to E$ is onto
because both spaces have complex dimension two. It follows that
$J(E)=J(\ell_\infty^2)=2$. This contradicts Proposition~\ref{unsquare}.
Since $\lambda(E)\ge1$, we conclude that $\lambda(E)>1$.
\end{proof}

Consequently, the converse of Corollary~\ref{jar-end} does not hold.
\endgroup

\needspace{5\baselineskip}
\begingroup
\begin{example}\label{flat}
There is a complex plane $F$ with $H_\infty^F(1/2)=0$ and $\DC(F)<9/4$.
\end{example}
\endgroup
\begin{proof}
Let $F=\C^2$ with the norm
\[
 \norm{(a,b)}=\max\{|a|,h(a,b)\},\qquad
 h(a,b)=\left(\tfrac34|a|^2+|b|^2\right)^{1/2}.
\]
Here $h$ is a Hilbert norm, and the maximum of $h$ and the seminorm
$(a,b)\mapsto|a|$ is a norm. The vectors $e_1=(1,0)$ and $e_2=(0,1)$
satisfy $\norm{e_1}=\norm{e_2}=1$ and
\[
 M(e_1,e_2/2)
 =\max_{\zeta\in\T}\max\left\{1,
 \left(\tfrac34+\tfrac14|\zeta|^2\right)^{1/2}\right\}=1.
\]
Since $M(x,y/2)\ge1$ for $x,y\in S_F$ by \eqref{dual}, we have
\[
 0\le H_\infty^F(1/2)
 =\inf_{x,y\in S_F}M(x,y/2)-1
 \le M(e_1,e_2/2)-1=0.
\]

{Suppose, to the contrary, that $\DC(F)=9/4$.
Since $\dim_{\C}F=2$, the finite-dimensional case of
Theorem~\ref{rigid} gives $u,v\in S_F$ such that}
\[
 M(u,v/2)=1,\qquad M(u,v)=\tfrac32.
\]

Write $u=(u_1,u_2)$ and $v=(v_1,v_2)$. {By the definition of the norm,
\[
 \begin{aligned}
 M(u,v/2)
 &=\max_{\zeta\in\T}\norm{u+\zeta v/2}\\
 &=\max_{\zeta\in\T}
    \max\{|u_1+\zeta v_1/2|,h(u+\zeta v/2)\}=1.
 \end{aligned}
\]
In particular,
\[
 \forall\,\zeta\in\T,\qquad h(u+\zeta v/2)\le1.
\]}
{Let $m$ be normalized arc measure on $\T$, so that
\[
 \int_{\T}1\,dm(\zeta)=\int_{\T}|\zeta|^2\,dm(\zeta)=1,\qquad
 \int_{\T}\zeta\,dm(\zeta)=0.
\]
For $j=1,2$, the expansion at each phase is
\[
 |u_j+\zeta v_j/2|^2
 =|u_j|^2+\tfrac14|\zeta|^2|v_j|^2+
 \operatorname{Re}\bigl(\overline{u_j}\zeta v_j\bigr).
\]
The last term integrates to zero. Thus}
\[
 \int_{\T}|u_j+\zeta v_j/2|^2\,dm(\zeta)
 =|u_j|^2+\tfrac14|v_j|^2\qquad(j=1,2),
\]
and hence
\[
 \begin{aligned}
 1&\ge\int_{\T}h(u+\zeta v/2)^2\,dm(\zeta)\\
  &=\tfrac34\bigl(|u_1|^2+\tfrac14|v_1|^2\bigr)
    +|u_2|^2+\tfrac14|v_2|^2
   =h(u)^2+\tfrac14h(v)^2.
 \end{aligned}
\]
{Since $u\in S_F$,
\[
 1=\norm{u}=\max\{|u_1|,h(u)\}.
\]
Suppose, for contradiction, that $h(u)=1$. The preceding inequality then gives
\[
 1+\tfrac14h(v)^2\le1
 \quad\Longrightarrow\quad h(v)=0
 \quad\Longrightarrow\quad v_1=v_2=0,
\]
which contradicts $v\in S_F$. Hence $h(u)<1$ and $|u_1|=1$.

Again, $M(u,v/2)=1$ implies
\[
 \begin{aligned}
 |u_1+\zeta v_1/2|&\le\norm{u+\zeta v/2}\\
 &=\max\{|u_1+\zeta v_1/2|,h(u+\zeta v/2)\}\le1
 \qquad(\forall\,\zeta\in\T).
 \end{aligned}
\]
Suppose, to the contrary, that $v_1\ne0$. Choose $\zeta_1=u_1\overline{v_1}/|v_1|$.
Since $|u_1|=1$, we have
\[
 |\zeta_1|=\frac{|u_1|\,|\overline{v_1}|}{|v_1|}=1,
 \qquad \zeta_1\in\T.
\]
Then
\[
 u_1+\frac{\zeta_1v_1}{2}
 =u_1+\frac{u_1\overline{v_1}v_1}{2|v_1|}
 =u_1\left(1+\frac{|v_1|}{2}\right).
\]
It follows that
\[
 1\ge|u_1+\zeta_1 v_1/2|
 =|u_1|\left(1+\frac{|v_1|}{2}\right)
 =1+\frac{|v_1|}{2}>1,
\]
a contradiction. Hence $v_1=0$ and $v=(0,v_2)$. Since $v\in S_F$,
\[
 1=\norm{v}=\max\{0,h(0,v_2)\}=|v_2|=h(v).
\]
Thus
\[
 |u_1|=1,\quad h(u)<1,\quad v_1=0,\quad |v_2|=1.
\]}

{We now consider the outer circle, on which
\[
 M(u,v)=\max_{\zeta\in\T}\norm{u+\zeta v}=\tfrac32.
\]
Since $|u_1|=1$ and $v_1=0$, we have
\[
 \begin{aligned}
 \norm{u+\zeta v}
 &=\max\{|u_1|,h(u+\zeta v)\}\\
 &=\max\left\{1,\left(\tfrac34+|u_2+\zeta v_2|^2\right)^{1/2}\right\}
 \qquad(\forall\,\zeta\in\T).
 \end{aligned}
\]
By compactness of $\T$ and continuity, there exists $\zeta_0\in\T$
such that $\norm{u+\zeta_0v}=3/2$. Since $3/2>1$, it follows that
\[
 \begin{aligned}
 h(u+\zeta_0v)
 &=\left(\tfrac34+|u_2+\zeta_0v_2|^2\right)^{1/2}=\tfrac32,\\
 |u_2+\zeta_0v_2|^2&=\bigl(\tfrac32\bigr)^2-\tfrac34=\tfrac32.
 \end{aligned}
\]
By the triangle inequality,
\[
 |u_2+\zeta_0v_2|\le |u_2|+|v_2|=|u_2|+1.
\]
Since $h(u)<1$,
\[
 \begin{aligned}
 h(u)^2&=\tfrac34|u_1|^2+|u_2|^2=\tfrac34+|u_2|^2<1
 \quad\Longrightarrow\quad |u_2|<\tfrac12,\\
 |u_2+\zeta_0v_2|&\le|u_2|+1<\tfrac32.
 \end{aligned}
\]} On the other hand, the vectors
$u+\zeta_0v/2$ and $\zeta_0v/2$ are linearly independent. The first
has nonzero first coordinate, whereas the second is nonzero and has
first coordinate zero. The strict triangle inequality for the
Hilbert norm $h$ therefore gives
\[
 \begin{aligned}
 h(u+\zeta_0v)
 &< h(u+\zeta_0v/2)+h(\zeta_0v/2)\\
 &\le \norm{u+\zeta_0v/2}+\tfrac12h(v)
 \le 1+\tfrac12=\tfrac32,
 \end{aligned}
\]
{so $\norm{u+\zeta_0v}=\max\{1,h(u+\zeta_0v)\}<3/2$. This contradicts
the choice of $\zeta_0$. Hence $\DC(F)\ne9/4$, and the upper bound in
Theorem~\ref{sharp} yields $\DC(F)<9/4$.}
\end{proof}

Every complex Banach space $X$ containing a complex linear isometric copy of $\ell_\infty^2$ satisfies $\DC(X)=9/4$ by restriction and Theorem~\ref{sharp}. This applies to $c_0$, $\ell_\infty^n$ for $n\ge2$, and $C(K)$ for every compact Hausdorff space $K$ with at least two points. { Compact Hausdorff spaces are normal and singletons are closed, so Urysohn's lemma gives a continuous $h:K\to[0,1]$ taking the values $0,1$ at two prescribed distinct points \cite[Theorems~32.3 and~33.1]{Munkres}.} The map $(a,b)\mapsto a(1-h)+bh$ has norm exactly $\max\{|a|,|b|\}$ by the triangle inequality and evaluation at the two points.

\section{The lower endpoint of the circular Dunkl--Williams constant and the characterization of Hilbert spaces}
There is a test for the value $2$ which uses only the functionals attaining the maximum at radius one.
\begin{proposition}\label{balance}
Let $X$ be a nonzero complex Banach space. For $u,v\in S_X$, put
\[
 \mathcal A(u,v)=\{f\in B_{X^*}: |f(u)|+|f(v)|=M(u,v)\}.
\]
Then $\DC(X)=2$ if and only if
\[
 \forall\,u,v\in S_X\quad\exists\, f_-,f_+\in\mathcal A(u,v):
 \quad |f_-(v)|\le|f_-(u)|,\quad |f_+(u)|\le|f_+(v)|.
\]
The functionals $f_-$ and $f_+$ need not be distinct. In particular, $\DC(H)=2$ for every nonzero complex Hilbert space $H$.
\end{proposition}
\begin{proof}
Fix $u,v\in S_X$ and write
\[
 F_{u,v}(t)=M((1-t)u,tv)\qquad(t\in[0,1]).
\]
{Use the change of variables
\[
 \left(t=\frac{r}{1+r},\quad r\in[0,1]\right)
 \quad\Longleftrightarrow\quad
 \left(r=\frac{t}{1-t},\quad t\in[0,\tfrac12]\right).
\]
By homogeneity,
\[
 F_{u,v}(t)=\frac{M(u,rv)}{1+r},\qquad
 F_{u,v}(1/2)=\tfrac12 M(u,v).
\]
Thus
\[
 (1+r)\frac{M(u,v)}{M(u,rv)}
 =\frac{M(u,v)}{F_{u,v}(t)}
 =2\,\frac{F_{u,v}(1/2)}{F_{u,v}(t)}.
\]
By \eqref{dual},
\[
 F_{u,v}(t)\ge\max\{1-t,t\}>0,\qquad
 F_{u,v}(t)=F_{v,u}(1-t)\qquad(t\in[0,1]).
\]
Interchanging $u$ and $v$ covers $t\in[1/2,1]$. Hence
\[
 \DC(X)=\sup_{\substack{u,v\in S_X\\t\in[0,1]}}
 \frac{M(u,v)}{F_{u,v}(t)}
 =\sup_{\substack{u,v\in S_X\\t\in[0,1]}}
 2\,\frac{F_{u,v}(1/2)}{F_{u,v}(t)}\ge2.
\]
The quotient equals $2$ at $t=1/2$. Consequently,
\[
 \DC(X)=2\quad\Longleftrightarrow\quad
 F_{u,v}(t)\ge F_{u,v}(1/2)
 \quad(\forall\,u,v\in S_X,\ \forall\,t\in[0,1]).
\]}

{For fixed $u,v\in S_X$, set
\[
 F=F_{u,v},\qquad c=\tfrac12,\qquad
 E=\operatorname{span}_{\C}\{u,v\},\qquad K=B_{E^*}.
\]
Since $\dim_{\C}E\le2$, $K$ is compact. By the complex Hahn--Banach
theorem \cite[Theorem~3.3]{RudinFA}, restriction maps $B_{X^*}$
onto $K$. Equation~\eqref{dual} gives
\[
 \begin{aligned}
 F(t)&=\max_{f\in B_{X^*}}\bigl((1-t)|f(u)|+t|f(v)|\bigr)
 =\max_{f\in K}\ell_f(t),\\
 \ell_f(t)&=(1-t)|f(u)|+t|f(v)|,\qquad
 s_f=\ell_f'(t)=|f(v)|-|f(u)|.
 \end{aligned}
\]
Thus $F$ is convex, and $|s_f|\le1$ $(f\in K)$ implies that $F$
is $1$-Lipschitz. Put
\[
 \begin{aligned}
 K_0&=\{f\in K:\ell_f(c)=F(c)\}\\
 &=\{f\in K:|f(u)|+|f(v)|=M(u,v)\}\\
 &=\{f|_E:f\in\mathcal A(u,v)\}.
 \end{aligned}
\]
Since $K_0$ is nonempty and compact and $f\mapsto s_f$ is continuous, let
\[
 s_-=\min_{f\in K_0}s_f,\qquad s_+=\max_{f\in K_0}s_f.
\]
We show that $F'_-(c)=s_-$ and $F'_+(c)=s_+$
(cf.\ Danskin's theorem {\cite[Proposition~4.5.1(a)]{BertsekasNedicOzdaglar}}).
For $0<|h|<1/2$, choose $f_h\in K$ such that
$\ell_{f_h}(c+h)=F(c+h)$. Then $\forall\,f\in K_0$,
\[
 \begin{aligned}
 h s_f
 &=\ell_f(c+h)-\ell_f(c)\\
 &\le F(c+h)-F(c)\\
 &\le\ell_{f_h}(c+h)-\ell_{f_h}(c)=h s_{f_h}.
 \end{aligned}
\]
Dividing by $h$ gives
\[
 \begin{cases}
 \displaystyle s_+\le\frac{F(c+h)-F(c)}{h}\le s_{f_h},
   & h>0,\\[6pt]
 \displaystyle s_{f_h}\le\frac{F(c+h)-F(c)}{h}\le s_-,
   & h<0.
 \end{cases}
\]
Moreover,
\[
 \ell_{f_h}(c)=F(c+h)-h s_{f_h}\longrightarrow F(c)
 \qquad(h\to0).
\]
By compactness of $K$ and continuity of $f\mapsto\ell_f(c)$, every
cluster point of $f_h$ as $h\to0$ belongs to $K_0$. Taking sequences
realizing the upper and lower limits of $s_{f_h}$ and then convergent
subsequences in $K$, continuity of $f\mapsto s_f$ gives
\[
 \limsup_{h\downarrow0}s_{f_h}\le s_+,\qquad
 \liminf_{h\uparrow0}s_{f_h}\ge s_-.
\]
The difference-quotient bounds therefore yield
$F'_-(c)=s_-$ and $F'_+(c)=s_+$. Since $K_0=\{f|_E:f\in\mathcal A(u,v)\}$,}
\[
 \begin{aligned}
 F'_-(1/2)&=\min_{f\in\mathcal A(u,v)}\bigl(|f(v)|-|f(u)|\bigr),\\
 F'_+(1/2)&=\max_{f\in\mathcal A(u,v)}\bigl(|f(v)|-|f(u)|\bigr).
 \end{aligned}
\]

{For the fixed pair $u,v$, the minimum condition implies
\[
 \begin{aligned}
 F(c)=\min_{t\in[0,1]}F(t)
 &\ \Longrightarrow\ F'_-(c)\le0\le F'_+(c)\\
 &\ \Longleftrightarrow\ s_-\le0\le s_+\\
 &\ \Longleftrightarrow\
 \left\{
 \begin{aligned}
 &\exists\,f_-,f_+\in\mathcal A(u,v),\\
 &|f_-(v)|\le|f_-(u)|,\quad |f_+(u)|\le|f_+(v)|.
 \end{aligned}
 \right.
 \end{aligned}
\]
The last equivalence follows from attainment of the two extrema on
$K_0$. If $f\in\mathcal A(u,v)$ satisfies $|f(u)|=|f(v)|$, one may take
$f_-=f_+=f$.

Conversely, suppose the two functional inequalities hold.
Identifying $f_\pm$ with their restrictions to $E$, we have
$s_{f_-}\le0\le s_{f_+}$ and $\ell_{f_-}(c)=\ell_{f_+}(c)=F(c)$.
Hence
\[
 \begin{cases}
 F(t)\ge F(c)+(t-c)s_{f_-}\ge F(c),&0\le t\le c,\\
 F(t)\ge F(c)+(t-c)s_{f_+}\ge F(c),&c\le t\le1.
 \end{cases}
\]
Thus the midpoint is a global minimizer. Since these arguments hold
for every $u,v\in S_X$, the midpoint criterion proves the equivalence
in the proposition.}

{Finally, let $H$ be a nonzero complex Hilbert space. For
$u,w\in S_H$ and $r\in[0,1]$, the inner product gives
\[
 \begin{aligned}
 4\norm{u+rw}^2-(1+r)^2\norm{u+w}^2
 &=(1-r)^2\bigl(2-2\operatorname{Re}\langle u,w\rangle\bigr)\\
 &=(1-r)^2\norm{u-w}^2\ge0.
 \end{aligned}
\]
For $u,v\in S_H$, setting $w=\zeta v$ and taking square roots gives
\[
 (1+r)\norm{u+\zeta v}\le2\norm{u+r\zeta v}
 \qquad(\forall\,\zeta\in\T,\ r\in[0,1]).
\]
Taking the maxima over $\T$,
\[
 (1+r)M(u,v)\le2M(u,rv)
 \quad\Longrightarrow\quad
 (1+r)\frac{M(u,v)}{M(u,rv)}\le2.
\]
Since equality holds at $r=1$, we conclude that $\DC(H)=2$.}
\end{proof}

\subsection{Characterization of complex Hilbert spaces without regularity assumptions}
{To prove that $\DC(X)=2$ forces the norm of $X$ to be induced by a complex inner product, we begin with the case of a complex plane.}

Throughout the next three lemmas let $N$ be a norm on $\C^2$ with $\DC((\C^2,N))=2$, and put $P=N^2$. We call $Q$ a Hermitian majorant if it is a positive definite Hermitian quadratic form with $P\le Q$. {Here $Q(z)=z^*Az$, where $A$ is Hermitian positive definite \cite[Appendix~B.4, p.~323]{HighamMatrix}.} Its inner product is taken linear in the first variable. We work with $p(z)=P(1,z)$ in one affine coordinate. This is a positive real convex function, locally Lipschitz, with $p(z)\le C(1+|z|^2)$.

\begingroup
\begin{lemma}\label{cap-lemma}
Suppose $Q$ is a Hermitian majorant and $x\in\C^2$ satisfies $Q(x)=P(x)>0$. For $y\in\C^2$, set $f(y)=\langle y,x\rangle_Q/Q(x)$ and $Ry=2f(y)x-y$. Then
\begin{equation}\label{cap}
 Q(y-f(y)x)\le |f(y)|^2 P(x)\quad\Longrightarrow\quad P(Ry)=P(y).
\end{equation}
\end{lemma}
\endgroup
\begin{proof}
{By definition,
\[
 \begin{gathered}
 Q(y)=\langle y,y\rangle_Q,\qquad f(x)=1,\qquad
 \langle y-f(y)x,x\rangle_Q=0,\\
 y=f(y)x+(y-f(y)x),\qquad
 Ry=f(y)x-(y-f(y)x).
 \end{gathered}
\]
Thus $R$ is the $Q$-orthogonal reflection in $\C x$.

By the complex Hahn--Banach theorem
\cite[Corollary to Theorem~3.3]{RudinFA}, choose $\phi$ with
$\phi(x)=N(x)$ and $\norm{\phi}_{N^*}=1$. Denote the dual norm of
$Q^{1/2}$ by $\norm{\cdot}_{Q^*}$. Since $P=N^2\le Q$,
\[
 \{y:Q(y)\le1\}\subseteq\{y:N(y)\le1\}
 \quad\Longrightarrow\quad
 \norm{\phi}_{Q^*}\le\norm{\phi}_{N^*}=1.
\]
As $Q(x)=P(x)=N(x)^2>0$,
\[
 Q\left(\frac{x}{\sqrt{Q(x)}}\right)=1,\qquad
 \phi\left(\frac{x}{\sqrt{Q(x)}}\right)
 =\frac{N(x)}{\sqrt{Q(x)}}=1
 \quad\Longrightarrow\quad\norm{\phi}_{Q^*}=1.
\]
By Cauchy--Schwarz,
\[
 |\langle y,x\rangle_Q|\le\sqrt{Q(y)}\sqrt{Q(x)}
 \qquad(\forall\,y\in\C^2).
\]
Putting
\[
 \psi(y)=\frac{\langle y,x\rangle_Q}{\sqrt{Q(x)}}
 =N(x)f(y),
\]
we obtain $\norm{\psi}_{Q^*}=1$ and $\psi(x)=\sqrt{Q(x)}$.
By the Riesz representation theorem
{\cite[Theorem~12.5]{RudinFA}},
\[
 \exists\,z\in\C^2:\quad \phi(y)=\langle y,z\rangle_Q
 \quad(\forall\,y\in\C^2),\qquad Q(z)=\norm{\phi}_{Q^*}^2=1.
\]
The equality case of Cauchy--Schwarz gives
\[
 \langle x,z\rangle_Q=N(x)=\sqrt{Q(x)}\sqrt{Q(z)}
 \quad\Longrightarrow\quad
 z=\frac{x}{\sqrt{Q(x)}}\quad\Longrightarrow\quad
 \phi=\psi=N(x)f.
\]
Thus
\[
 N(y)\ge|\phi(y)|=N(x)|f(y)|
 \qquad(\forall\,y\in\C^2).
\]

Let $w\in\C^2$, $f(w)=0$ and $Q(w)\le Q(x)$. Since $f(x)=1$,
\[
 \langle w,x\rangle_Q=0,\qquad
 f(x\pm w)=1\quad\Longrightarrow\quad x\pm w\ne0.
\]
Set
\[
 A=N(x+w)>0,\qquad B=N(x-w)>0,\qquad
 U=\frac{x+w}{A},\qquad V=\frac{x-w}{B}.
\]
Then $N(U)=N(V)=1$. Using $M$ for the norm $N$, set
\[
 F(s)=M((1-s)U,sV)\qquad(s\in[0,1]).
\]
By \eqref{dual},
\[
 \begin{aligned}
 M(a,b)&=\max_{\zeta\in\T}N(a+\zeta b)\\
 &=\max_{\eta\in B_{N^*}}\max_{\zeta\in\T}
 |\eta(a)+\zeta\eta(b)|\\
 &=\max_{\eta\in B_{N^*}}\bigl(|\eta(a)|+|\eta(b)|\bigr),
 \end{aligned}
\]
where $B_{N^*}=\{\eta:\norm{\eta}_{N^*}\le1\}$. Take
$a=(1-s)U$, $b=sV$. Since $\phi=N(x)f$ and $f(w)=0$,
\[
 \phi(x+w)=\phi(x-w)=N(x),\qquad
 |\phi(a)|=\frac{1-s}{A}N(x),\quad
 |\phi(b)|=\frac{s}{B}N(x).
\]
Consequently,
\[
 F(s)\ge|\phi(a)|+|\phi(b)|
 =N(x)\left(\frac{1-s}{A}+\frac{s}{B}\right).
\]
Take
\[
 s_0=\frac{B}{A+B}\in(0,1),\qquad
 \frac{1-s_0}{A}=\frac{s_0}{B}=\frac1{A+B}.
\]
Then
\[
 F(s_0)=\frac{M(x+w,x-w)}{A+B}
 \ge\frac{2N(x)}{A+B}.
\]
Since $\langle w,x\rangle_Q=0$ and $\zeta\in\T$,
\[
 \begin{aligned}
 Q\bigl((x+w)+\zeta(x-w)\bigr)
 &=Q\bigl((1+\zeta)x+(1-\zeta)w\bigr)\\
 &=|1+\zeta|^2Q(x)+|1-\zeta|^2Q(w)\\
 &\le\bigl(|1+\zeta|^2+|1-\zeta|^2\bigr)Q(x)=4Q(x).
 \end{aligned}
\]
Equality holds at $\zeta=1$. Thus
\[
 \max_{\zeta\in\T}Q\bigl((x+w)+\zeta(x-w)\bigr)=4Q(x).
\]
Using $N^2\le Q$,
\[
 M(x+w,x-w)\le2\sqrt{Q(x)}=2N(x).
\]
On the other hand, $\zeta=1$ gives
\[
 M(x+w,x-w)\ge N(2x)=2N(x).
\]
Hence
\[
 M(x+w,x-w)=2N(x),\qquad F(s_0)=\frac{2N(x)}{A+B}.
\]

By $\DC((\C^2,N))=2$ and the midpoint criterion in the proof of
Proposition~\ref{balance},
\[
 F(1/2)=\min_{s\in[0,1]}F(s).
\]
Suppose, to the contrary, that $A\ne B$. Then
\[
 \begin{aligned}
 F(1/2)-F(s_0)
 &\ge N(x)\left[\frac1{2A}+\frac1{2B}
                 -\frac{1-s_0}{A}-\frac{s_0}{B}\right]\\
 &=N(x)\left(\tfrac12-s_0\right)
           \left(\frac1B-\frac1A\right)\\
 &=N(x)\frac{(A-B)^2}{2AB(A+B)}>0,
 \end{aligned}
\]
contradicting the minimality condition $F(1/2)\le F(s_0)$. Hence
\[
 A=B\quad\Longleftrightarrow\quad N(x+w)=N(x-w).
\]

Let $y$ satisfy $Q(y-f(y)x)\le|f(y)|^2P(x)$.
For $f(y)\ne0$, set
\[
 w=\frac{y-f(y)x}{f(y)}.
\]
Then
\[
 \begin{aligned}
 f(w)&=\frac{f(y)-f(y)f(x)}{f(y)}=0,\\
 Q(w)&=\frac{Q(y-f(y)x)}{|f(y)|^2}\le P(x)=Q(x).
 \end{aligned}
\]
Hence $N(x+w)=N(x-w)$. Since
\[
 x+w=\frac{y}{f(y)},\qquad
 x-w=\frac{2f(y)x-y}{f(y)}=\frac{Ry}{f(y)},
\]
homogeneity gives
\[
 \frac{N(y)}{|f(y)|}=\frac{N(Ry)}{|f(y)|}
 \quad\Longrightarrow\quad P(Ry)=N(Ry)^2=N(y)^2=P(y).
\]
If $f(y)=0$, the positive definiteness of $Q$ gives
\[
 Q(y)\le0\quad\Longrightarrow\quad y=0
 \quad\Longrightarrow\quad P(Ry)=P(y)=0.
\]}
\end{proof}

Here are the coordinate formulas used in both subsequent lemmas. At $x=(1,m)$ write the majorant as
\[
 Q(1,z)=p(m)+2\operatorname{Re}(d(z-m))+K|z-m|^2,\qquad c_m=d/p(m).
\]
Then $f(a,b)=a+c_m(b-ma)$. For $y=(1,z)$,
\[
 Q(y-f(y)x)=\big(K-|d|^2/p(m)\big)|z-m|^2.
\]
In particular \eqref{cap} applies whenever
\begin{equation}\label{cap-size}
 |c_m(z-m)|\le1/2,\qquad K|z-m|^2\le p(m)/4 .
\end{equation}
Indeed, under \eqref{cap-size},
\[
 Q(y-f(y)x)\le K|z-m|^2\le p(m)/4
 \le |f(y)|^2p(m),
\]
since $|f(y)|=|1+c_m(z-m)|\ge1/2$. Positive definiteness of $Q$ also gives $K>|d|^2/p(m)$. For $z\ne m$, this yields
\[
 |c_m(z-m)|^2<\frac{K|z-m|^2}{p(m)}\le\frac14.
\]
The inequality $|c_m(z-m)|<1/2$ also holds at $z=m$. Hence $|1+2c_m(z-m)|>0$.
We write $R_m$ for this reflection. Its first coordinate on $(1,z)$ and the ratio of its second to first coordinate are
\begin{equation}\label{mirror-map}
 L_m(z)=1+2c_m(z-m),\qquad w_m(z)=m-\frac{z-m}{L_m(z)} .
\end{equation}
Under \eqref{cap-size}, $L_m(z)\ne0$, and \eqref{cap} gives
\[
 p(z)=P(R_m(1,z))=|L_m(z)|^2p(w_m(z)).
\]

\needspace{4\baselineskip}
\begingroup
\begin{lemma}\label{analytic-disc}
Let $N$ be a norm on $\C^2$ with $\DC((\C^2,N))=2$.
Put $P=N^2$ and $p(z)=P(1,z)$. Then $p$ is real analytic on some
nonempty open disc in $\C$.
\end{lemma}
\endgroup
\begin{proof}
{\leavevmode\par\nopagebreak[4]\proofheading{Step 1. Construction of the contact set $E$.}
Since $p(z)\le C(1+|z|^2)$, choose $K>C$. Set
$\overline{\mathbb D}=\{a\in\C:|a|\le1\}$. For $|z|\ge1$,
\[
 \sup_{a\in\overline{\mathbb D}}\bigl(p(z)-K|z-a|^2\bigr)
 \le C(1+|z|^2)-K(|z|-1)^2\longrightarrow-\infty
 \quad(|z|\to\infty).
\]
Define
\[
 \begin{aligned}
 \mathcal C&=\left\{(a,m):a\in\overline{\mathbb D},\
 m\in\operatorname*{arg\,max}_{z\in\C}
             \bigl(p(z)-K|z-a|^2\bigr)\right\},\\
 E&=\{m\in\C:\exists\,a\in\overline{\mathbb D},\ (a,m)\in\mathcal C\}.
 \end{aligned}
\]
By continuity and uniform decay,
\[
 \begin{gathered}
 \forall\,a\in\overline{\mathbb D}\quad
 \exists\,m\in\C:\ (a,m)\in\mathcal C,\\
 (a,m)\in\mathcal C\quad\Longrightarrow\quad
 p(m)-K|m-a|^2\ge p(a)>0 .
 \end{gathered}
\]
Uniform decay bounds $|m|$ independently of $a$. As the maximizing
inequalities are closed, $\mathcal C$ and its projection $E$ are
nonempty and compact.

For $(a,m)\in\mathcal C$ and $z\in\C$,
\begin{equation}\label{upper-tangent}
 \begin{aligned}
 p(z)-K|z-a|^2&\le p(m)-K|m-a|^2\\
 \Longrightarrow\qquad p(z)&\le p(m)+2K\operatorname{Re}\bigl(\overline{m-a}(z-m)\bigr)
         +K|z-m|^2.
 \end{aligned}
\end{equation}
Homogenize the right-hand side to obtain
\[
 \begin{aligned}
 Q_m(\alpha,\beta)&=p(m)|\alpha|^2
  +2K\operatorname{Re}\bigl(\overline{m-a}\,\bar\alpha(\beta-m\alpha)\bigr)\\
 &\quad+K|\beta-m\alpha|^2 .
 \end{aligned}
\]
For $\alpha\ne0$, \eqref{upper-tangent} gives
\[
 P(\alpha,\beta)=|\alpha|^2p(\beta/\alpha)
 \le|\alpha|^2Q_m(1,\beta/\alpha)=Q_m(\alpha,\beta).
\]
By continuity at $\alpha=0$,
\[
 Q_m\ge P=N^2,\qquad
 Q_m(1,m)=P(1,m)=p(m)>0.
\]
Hence $Q_m$ is positive definite.

Identify $\C\simeq\mathbb R^2$ and
$g\mathbin{\cdot}h=\operatorname{Re}(\bar g h)$. Since $p$ is finite
and convex, $\partial p(m)\ne\varnothing$
\cite[Theorem~23.4]{Rockafellar}. Take $g\in\partial p(m)$. Then
\[
 0\le p(m+h)-p(m)-g\mathbin{\cdot}h
 \le(2K(m-a)-g)\mathbin{\cdot}h+K|h|^2.
\]
Taking $h=\pm\tau e$ $(|e|=1,\ \tau>0)$ gives
\[
 |(2K(m-a)-g)\mathbin{\cdot}e|\le K\tau
 \quad\Longrightarrow\quad g=2K(m-a)=:g_m
 \quad(\tau\downarrow0).
\]
Consequently,
\[
 0\le p(m+h)-p(m)-g_m\mathbin{\cdot}h\le K|h|^2
 \quad\Longrightarrow\quad \nabla p(m)=g_m.
\]
For $\partial_z=\tfrac12(\partial_s-i\partial_t)$, $z=s+it$, we obtain
\[
 d=p_z(m)=K\overline{m-a},\qquad
 c_m=\frac{p_z(m)}{p(m)},\qquad a=m-\frac{g_m}{2K}.
\]

\smallskip
\proofheading{Step 2. Positive planar Lebesgue measure of $E$.}
Let $m,n\in E$, $m\ne n$, $t=|n-m|>0$, $|e|=1$, $z=n+te$.
By the subgradient inequalities and \eqref{upper-tangent},
\[
 \begin{aligned}
 p(z)&\ge p(n)+t g_n\mathbin{\cdot}e
       \ge p(m)+g_m\mathbin{\cdot}(n-m)+t g_n\mathbin{\cdot}e,\\
 p(z)&\le p(m)+g_m\mathbin{\cdot}(z-m)+K|z-m|^2\\
     &=p(m)+g_m\mathbin{\cdot}(n-m)+t g_m\mathbin{\cdot}e
        +K|n-m+te|^2.
 \end{aligned}
\]
Thus
\[
 t(g_n-g_m)\mathbin{\cdot}e\le K|n-m+te|^2\le4Kt^2
 \quad\Longrightarrow\quad (g_n-g_m)\mathbin{\cdot}e\le4Kt.
\]
Hence
\[
 |g_n-g_m|=\sup_{|e|=1}(g_n-g_m)\mathbin{\cdot}e
 \le4K|n-m|\qquad(\forall\,m,n\in E).
\]
Define $\Phi:E\to\overline{\mathbb D}$ by
\[
 \Phi(m)=m-\frac{g_m}{2K}=a\qquad((a,m)\in\mathcal C).
\]
Since $\forall\,a\in\overline{\mathbb D}\ \exists\,m\in E$ with
$(a,m)\in\mathcal C$,
\[
 \Phi(E)=\overline{\mathbb D},\qquad
 |\Phi(m)-\Phi(n)|\le|m-n|+\frac{|g_m-g_n|}{2K}\le3|m-n|.
\]
Let $\mathcal L^2$ be planar Lebesgue measure.
Suppose, to the contrary, that $\mathcal L^2(E)=0$. By the null-set
property of Lipschitz maps
\cite[Chapter~7, Property~7 and Lemma~2.2]{SteinShakarchiReal},
\[
 0=\mathcal L^2(\Phi(E))=\mathcal L^2(\overline{\mathbb D})=\pi.
\]
This is a contradiction. Hence $\mathcal L^2(E)>0$.

Since $p>0$ and $E$ is compact, put
\[
 p_*=\min_E p>0,\qquad C_*=\sup_{m\in E}|c_m|<\infty.
\]
By \cite[Theorem~10.4]{Rockafellar}, $p|_E$ is Lipschitz.
Thus $p_z(m)=\overline{g_m}/2$ and $p_*>0$ give Lipschitz continuity
of $c_m=p_z(m)/p(m)$ on $E$. Choose $\rho>0$ with
\[
 C_*\rho\le\tfrac14,\qquad K\rho^2\le\tfrac14p_*.
\]
For $m\in E$, $|z-m|<\rho$,
\[
 \begin{gathered}
 |c_m(z-m)|\le\tfrac14,\qquad
 K|z-m|^2\le\tfrac14p(m),\\
 |L_m(z)|\ge1-2|c_m(z-m)|\ge\tfrac12.
 \end{gathered}
\]
By Lemma~\ref{cap-lemma}, \eqref{cap-size} and \eqref{mirror-map},
\[
 p(z)=P(R_m(1,z))=|L_m(z)|^2p(w_m(z)).
\]
By homogeneity,
\[
 P(R_m(\alpha,\beta))=P(\alpha,\beta)
 \qquad(m\in E,\ \alpha\ne0,\ |\beta/\alpha-m|<\rho).
\]
Since
\[
 R_m(\alpha,\beta)
 =2\bigl(\alpha+c_m(\beta-m\alpha)\bigr)(1,m)-(\alpha,\beta),
\]
the boundedness and Lipschitz continuity of $c_m$ on $E$ give
\[
 \exists\,C_R>0:\qquad
 \|R_m-R_n\|\le C_R|m-n|\qquad(\forall\,m,n\in E).
\]

\smallskip
\proofheading{Step 3. Local one-parameter groups from a density point.}
By the Lebesgue density theorem
\cite[Chapter~3, Corollary~1.5]{SteinShakarchiReal},
\[
 \exists\,m_0\in E:\qquad
 \lim_{r\downarrow0}\frac{\mathcal L^2(E\cap D(m_0,r))}{\pi r^2}=1,
\]
where $D(m,r)=\{z:|z-m|<r\}$. By density, each sector of fixed
positive aperture at $m_0$ meets $E$ arbitrarily near $m_0$.
Taking shrinking sectors, for each $e\in\{1,i\}$,
\[
 \exists\,(m_n)\subset E:\qquad
 t_n=|m_n-m_0|\downarrow0,\quad \frac{m_n-m_0}{t_n}\longrightarrow e.
\]
Set $T_n=R_{m_n}R_{m_0}$. In a submultiplicative matrix norm,
\[
 R_m^2=I,\qquad
 T_n-I=(R_{m_n}-R_{m_0})R_{m_0}=O(t_n)
 \quad\Longrightarrow\quad T_n\to I.
\]
By boundedness in $\C^{2\times2}$, after passing to a subsequence,
\[
 \begin{aligned}
 \frac{T_n-I}{t_n}&\longrightarrow A_e\in\C^{2\times2},
 \qquad T_n=I+t_nA_e+o(t_n),\\
 T_n^{-1}&=R_{m_0}R_{m_n}=I-t_nA_e+o(t_n).
 \end{aligned}
\]

Write $\pi(\alpha,\beta)=\beta/\alpha$ for $\alpha\ne0$ and put
$U=D(m_0,\rho/8)$. For large $n$, $|m_n-m_0|<\rho/8$. Since
\[
 |w_m(z)-m|=\frac{|z-m|}{|L_m(z)|}\le2|z-m|
 \qquad(m\in E,\ |z-m|<\rho),
\]
we have, for $z\in U$,
\[
 \begin{aligned}
 |z-m_0|&<\rho/8,\qquad |z-m_n|<\rho/4,\\
 |w_{m_0}(z)-m_n|&\le 2|z-m_0|+|m_n-m_0|<3\rho/8<\rho,\\
 |w_{m_n}(z)-m_0|&\le 2|z-m_n|+|m_n-m_0|<5\rho/8<\rho.
 \end{aligned}
\]
Applying the reflections in either order,
\[
 P(T_nv)=P(R_{m_0}v)=P(v)=P(R_{m_n}v)=P(T_n^{-1}v)
 \qquad(\pi(v)\in U).
\]

For $s\ge0$, set $k_n=\lfloor s/t_n\rfloor$. By the matrix logarithm
series \cite[Section~11.3, formula~(11.15)]{HighamMatrix},
\[
 \begin{aligned}
 k_nt_n&\longrightarrow s,\qquad \log T_n=t_nA_e+o(t_n),\\
 k_n\log T_n&\longrightarrow sA_e,\qquad
 T_n^{k_n}=\exp(k_n\log T_n)\longrightarrow\exp(sA_e).
 \end{aligned}
\]
Choose a disc $U'$ centered at $m_0$, $\overline{U'}\subset U$.
By compactness and continuity of $\pi$,
\[
 \exists\,\eta>0:\quad
 \|B-I\|<\eta,\ z\in\overline{U'}
 \quad\Longrightarrow\quad \pi(B(1,z))\in U
\]
(with nonzero first coordinate). Since $\|T_n-I\|\le C_1t_n$ for
some $C_1>0$, for small $s\ge0$,
\[
 \max_{0\le j\le k_n}\|T_n^j-I\|
 \le(1+C_1t_n)^{k_n}-1\le e^{C_1s}-1<\eta.
\]
Thus, for $z\in U'$,
\[
 \begin{gathered}
 \pi(T_n^j(1,z))\in U\quad(0\le j\le k_n),\\
 p(z)=P(1,z)=P(T_n^{k_n}(1,z))
 \xrightarrow{n\to\infty} P(\exp(sA_e)(1,z)).
 \end{gathered}
\]
For $s<0$, use $T_n^{-1}=I-t_nA_e+o(t_n)$ and
$k_n=\lfloor|s|/t_n\rfloor$ in the same argument. By homogeneity
and shrinking $U'$,
\[
 P(\exp(sA_e)v)=P(v)
 \qquad(e\in\{1,i\},\ \pi(v)\in U',\ |s|\text{ sufficiently small}).
\]

\smallskip
\proofheading{Step 4. Real analyticity of $p$.}
Set $v_0=(1,m_0)$. Since $R_{m_0}v_0=v_0$, by \eqref{mirror-map},
\[
 \begin{aligned}
 \pi(T_nv_0)&=w_{m_n}(m_0)
 =m_n-\frac{m_0-m_n}{1+2c_{m_n}(m_0-m_n)}\\
 &=m_0+2(m_n-m_0)+O(t_n^2)=m_0+2t_ne+o(t_n).
 \end{aligned}
\]
Writing $A_ev_0=(\alpha_e,\beta_e)$, we also have
\[
 \pi(T_nv_0)
 =\frac{m_0+t_n\beta_e+o(t_n)}{1+t_n\alpha_e+o(t_n)}
 =m_0+t_n(\beta_e-m_0\alpha_e)+o(t_n).
\]
Therefore $\beta_e-m_0\alpha_e=2e$. By the matrix exponential series
\cite[Section~10.1, formula~(10.1)]{HighamMatrix},
\[
 \exp(sA_e)v_0=v_0+sA_ev_0+o(s)
 \quad\Longrightarrow\quad
 \left.\frac{d}{ds}\pi(\exp(sA_e)v_0)\right|_{s=0}=2e.
\]
Consider
\[
 (a(s,t),b(s,t))=\exp(sA_1)\exp(tA_i)v_0,\qquad
 W(s,t)=\frac{b(s,t)}{a(s,t)}.
\]
Since $a(0,0)=1$, $W$ is real analytic near $(0,0)$ and
\[
 W(0,0)=m_0,\quad W_s(0,0)=2,\quad W_t(0,0)=2i,\qquad
 D_{\mathbb R}W(0,0)=2I_2.
\]
Since $\det D_{\mathbb R}W(0,0)=4\ne0$, the real analytic inverse
function theorem \cite[Section~2.5]{KrantzParks} gives a local real
analytic inverse $z\mapsto(s(z),t(z))$ near $m_0$ with
\[
 z=W(s(z),t(z))=\frac{b(s(z),t(z))}{a(s(z),t(z))}.
\]
For small $(s,t)$, $\pi(\exp(tA_i)v_0)\in U'$. Write
$a=a(s,t)$, $b=b(s,t)$. By Step 3 and homogeneity,
\[
 \begin{aligned}
 p(m_0)&=P(v_0)=P(\exp(tA_i)v_0)=P(a,b)\\
 &=P\left(a\left(1,\tfrac ba\right)\right)
 =|a|^2P(1,b/a)=|a|^2p(W(s,t)),\\
 \Longrightarrow\qquad p(z)&=\frac{p(m_0)}{|a(s(z),t(z))|^2}
 \qquad(z\text{ near }m_0).
 \end{aligned}
\]
Thus $p$ is real analytic on a nonempty disc centered at $m_0$,
since $a(s(z),t(z))$ is real analytic and nonzero.}
\end{proof}

\begingroup
\begin{lemma}\label{quadratic-disc}
Let $N$ be a norm on $\C^2$ with $\DC((\C^2,N))=2$.
Put $P=N^2$ and $p(z)=P(1,z)$. Then there exist a nonempty open
disc $\Omega\subset\C$ and constants $A,D\in\mathbb R$, $B\in\C$ such that
\[
 p(z)=A|z|^2+2\operatorname{Re}(Bz)+D
 \qquad(\forall\,z\in\Omega).
\]
\end{lemma}
\endgroup
\begin{proof}
{
By Lemma~{\ref{analytic-disc}}, choose a nonempty
open disc $\Omega\subset\C$ on which $p$ is real analytic. For $z=s+it$,
use the Wirtinger derivatives {\cite[Chapter~1, \S2.2]{SteinShakarchiComplex}}
\[
 \partial_z=\tfrac12(\partial_s-i\partial_t),\qquad
 \partial_{\bar z}=\tfrac12(\partial_s+i\partial_t),\qquad p_{zz}=\partial_z^2p.
\]
Fix $m\in\Omega$. By the local Taylor estimate, continuity off $m$ and quadratic growth at infinity,
\[
 \begin{gathered}
 \sup_{z\ne m}
 \frac{p(z)-p(m)-2\operatorname{Re}(p_z(m)(z-m))}{|z-m|^2}<\infty,\\
 \Longrightarrow\quad \exists\,K>0\quad\forall\,z\in\C,\\
 p(z)\le p(m)+2\operatorname{Re}(p_z(m)(z-m))+K|z-m|^2.
 \end{gathered}
\]
Homogenizing gives
\[
 Q_m(a,b)=p(m)|a|^2
   +2\operatorname{Re}\bigl(p_z(m)\bar a(b-ma)\bigr)+K|b-ma|^2.
\]
For $a\ne0$,
\[
 P(a,b)=|a|^2p(b/a)\le |a|^2Q_m(1,b/a)=Q_m(a,b).
\]
By continuity, $P\le Q_m$ on $\C^2$. Since $P=N^2$ and
$Q_m(1,m)=P(1,m)=p(m)>0$, $Q_m$ is a Hermitian majorant.

Set
\[
 c_m=\frac{p_z(m)}{p(m)},\quad L_m(z)=1+2c_m(z-m),\quad
 w_m(z)=m-\frac{z-m}{L_m(z)}.
\]
For $z$ sufficiently close to $m$,
\[
 \begin{gathered}
 |c_m(z-m)|<\tfrac12,\qquad K|z-m|^2\le\tfrac14p(m),\\
 |L_m(z)|\ge1-2|c_m(z-m)|>0,\qquad w_m(z)\in\Omega.
 \end{gathered}
\]
By Lemma~{\ref{cap-lemma}} and
{\eqref{cap-size}--\eqref{mirror-map}},
\[
 p(z)=|L_m(z)|^2p(w_m(z)).
\]
Since $p>0$ on $\Omega$, define $\phi(z)=p_{zz}(z)/p(z)$ on $\Omega$.
For fixed $m$, write $L=L_m(z)$ and $w=w_m(z)$. Then
\[
 \begin{gathered}
 L'=2c_m,\qquad L''=0,\qquad \partial_z\bar L=0,\qquad
 \partial_{\bar z}w=\partial_z\bar w=0,\\
 w'=-\frac{L-(z-m)L'}{L^2}=-\frac1{L^2},\qquad
 w''=\frac{2L'}{L^3}.
 \end{gathered}
\]
Differentiating the reflection identity with respect to $z$,
\[
 \begin{aligned}
 p_z(z)&=\bar L L'p(w)+|L|^2p_z(w)w',\\
 p_{zz}(z)&=\bar L L''p(w)
   +\bar L(2L'w'+Lw'')p_z(w)\\
 &\quad+|L|^2(w')^2p_{zz}(w),\\
 2L'w'+Lw''&=-\frac{2L'}{L^2}+\frac{2L'}{L^2}=0.
 \end{aligned}
\]
Since $L''=0$,
\[
 \begin{aligned}
 p_{zz}(z)&=|L|^2(w')^2p_{zz}(w),\\
 \phi(z)&=\frac{|L|^2(w')^2p_{zz}(w)}{|L|^2p(w)}
         =(w')^2\phi(w)=\frac{\phi(w)}{L^4}.
 \end{aligned}
\]
At $z=m$,
\[
 L_m(m)=1,\qquad w_m(m)=m,\qquad
 w_m'(m)=-1,\qquad w_m''(m)=4c_m.
\]
Applying $\partial_{\bar z}$ and $\partial_z$ to $\phi(z)=(w')^2\phi(w)$,
\[
 \begin{aligned}
 \phi_{\bar z}(z)&=(w')^2\overline{w'}\,\phi_{\bar z}(w),\\
 \phi_z(z)&=2w'w''\phi(w)+(w')^3\phi_z(w).
 \end{aligned}
\]
At $z=m$ this gives
\[
 \begin{aligned}
 \phi_{\bar z}(m)&=-\phi_{\bar z}(m)
       &&\Longrightarrow\quad \phi_{\bar z}(m)=0,\\
 \phi_z(m)&=-8c_m\phi(m)-\phi_z(m)
       &&\Longrightarrow\quad \phi_z(m)=-4c_m\phi(m).
 \end{aligned}
\]
Thus $\phi_{\bar z}=0$ and $\phi_z=-4(p_z/p)\phi$ on $\Omega$.
Since $\phi\in C^1(\Omega)$, $\phi$ is holomorphic by the Cauchy--Riemann
equations {\cite[Chapter~1, Theorem~2.4]{SteinShakarchiComplex}}.

\smallskip
We claim that $\phi\equiv0$ on $\Omega$. Suppose, to the contrary, that $\phi\not\equiv0$ on $\Omega$.
Choose $m_1\in\Omega$ with $\phi(m_1)\ne0$ and a disc $V\subset\Omega$
centered at $m_1$ on which $\phi\ne0$. Then
\[
 \begin{aligned}
 (\log p)_z&=\frac{p_z}{p}=-\frac{\phi_z}{4\phi},\\
 (\log p)_{zz}&=\frac{p_{zz}}p-\left(\frac{p_z}{p}\right)^2
           =\phi-\bigl((\log p)_z\bigr)^2 .
 \end{aligned}
\]
Since $\phi_z/\phi$ is holomorphic on $V$,
\[
 (\log p)_{z\bar z}=0
 \quad\Longrightarrow\quad
 \Delta\log p=4(\log p)_{z\bar z}=0.
\]
By the complex Hahn--Banach theorem
{\cite[Corollary to Theorem~3.3]{RudinFA}},
choose $g\in(\C^2)^*$ such that
\[
 \begin{gathered}
 \norm{g}_{N^*}=1,\qquad g(1,m_1)=N(1,m_1)=\sqrt{p(m_1)},\\
 |g(1,z)|^2\le p(z)\qquad(z\in\C).
 \end{gathered}
\]
Write $g(1,z)=\alpha+\beta z$. Since $g(1,m_1)\ne0$, shrink $V$
so that $g(1,z)\ne0$ on $V$. Thus
\[
 \partial_z\log|g(1,z)|^2=\frac{\beta}{\alpha+\beta z}
 \quad\Longrightarrow\quad \Delta\log|g(1,z)|^2=0 .
\]
Set $u(z)=\log p(z)-\log|g(1,z)|^2$. On $V$,
\[
 \Delta u=0,\qquad u\ge0,\qquad u(m_1)=0.
\]
By the minimum principle
{\cite[Theorem~1.8]{AxlerBourdonRamey}},
$u\equiv0$ on $V$, i.e., $\log p(z)=\log|g(1,z)|^2$. Hence
\[
 \begin{aligned}
 p(z)&=|g(1,z)|^2=(\alpha+\beta z)(\bar\alpha+\bar\beta\bar z),\\
 p_z(z)&=\beta(\bar\alpha+\bar\beta\bar z),\\
 p_{zz}(z)&=0\qquad(z\in V).
 \end{aligned}
\]
This contradicts $\phi\ne0$ on $V$. Hence $\phi\equiv0$ on $\Omega$.

Consequently $p_{zz}\equiv0$ on $\Omega$, so $p_z$ is antiholomorphic. Moreover,
\[
 \begin{gathered}
 p_{z\bar z}=\tfrac14\Delta p\in\mathbb R,\qquad
 \partial_z p_{z\bar z}=\partial_{\bar z}p_{zz}=0,\\
 \partial_{\bar z}p_{z\bar z}=\overline{\partial_z p_{z\bar z}}=0.
 \end{gathered}
\]
Thus $p_{z\bar z}=A$ for some $A\in\mathbb R$, and
\[
 \partial_z(p_z-A\bar z)=\partial_{\bar z}(p_z-A\bar z)=0.
\]
Hence $p_z=A\bar z+B$ for some $B\in\C$. Since $p$ is real-valued,
\[
 \begin{gathered}
 \partial_z\bigl(p(z)-A|z|^2-2\operatorname{Re}(Bz)\bigr)=0\\
 \Longrightarrow\quad
 \nabla\bigl(p(z)-A|z|^2-2\operatorname{Re}(Bz)\bigr)=0.
 \end{gathered}
\]
Consequently, for a constant $D\in\mathbb R$,
\[
 \begin{aligned}
 p(z)&=Az\bar z+Bz+\bar B\bar z+D\\
     &=A|z|^2+2\operatorname{Re}(Bz)+D\qquad(z\in\Omega).
 \end{aligned}
 \qedhere
\]
}
\end{proof}

\needspace{4\baselineskip}
\begingroup
\begin{theorem}\label{hilb-rigid}
For every nonzero complex Banach space $X$,
\[
 \DC(X)=2\quad\Longleftrightarrow\quad
 \text{the norm of $X$ is induced by a complex inner product}.
\]
\end{theorem}
\endgroup
\begin{proof}
{
Suppose the norm of $X$ is induced by a complex inner product. Then $X$
is a complex Hilbert space. Fix $u,v\in S_X$, $r\in[0,1]$ and
$\zeta\in\T$. By the inner product,
\[
 \begin{gathered}
 4\norm{u+r\zeta v}^2-(1+r)^2\norm{u+\zeta v}^2
 =(1-r)^2\norm{u-\zeta v}^2\ge0,\\
 \Longrightarrow\quad (1+r)\norm{u+\zeta v}\le2\norm{u+r\zeta v}
 \qquad(\forall\,\zeta\in\T).
 \end{gathered}
\]
Taking the maxima over $\T$ gives
\[
 \begin{aligned}
 (1+r)M(u,v)&=(1+r)\max_{\zeta\in\T}\norm{u+\zeta v}\\
 &\le2\max_{\zeta\in\T}\norm{u+r\zeta v}=2M(u,rv).
 \end{aligned}
\]
Consequently,
\[
 (1+r)\frac{M(u,v)}{M(u,rv)}\le2
 \qquad(u,v\in S_X,\ r\in[0,1]).
\]
Equality holds at $r=1$, so
\[
 \DC(X)=\sup_{\substack{u,v\in S_X\\0\le r\le1}}
 (1+r)\frac{M(u,v)}{M(u,rv)}=2.
\]}

\smallskip
{
Conversely, suppose $\DC(X)=2$. For $x,y\in X$, put
\[
 E=\operatorname{span}_{\C}\{x,y\},\qquad \dim_{\C}E\le2.
\]
For $E\ne\{0\}$, restriction and Theorem~{\ref{sharp}} yield
\[
 2\le\DC(E)\le\DC(X)=2
 \quad\Longrightarrow\quad \DC(E)=2.
\]}
{
\proofheading{Case 1. $\dim_{\C}E\le1$.}
The parallelogram identity is immediate when $E=\{0\}$. If $\dim_{\C}E=1$,
take $u\in S_E$ and write $x=au$, $y=bu$. Then
\[
 \begin{aligned}
 \norm{x+y}^2+\norm{x-y}^2
 &=|a+b|^2+|a-b|^2\\
 &=2(|a|^2+|b|^2)=2\norm{x}^2+2\norm{y}^2 .
 \end{aligned}
\]}
{
\proofheading{Case 2. $\dim_{\C}E=2$.}
It suffices to show that the norm of $E$ with $\DC(E)=2$ is induced by a complex inner product.

Identify $E$ with $(\C^2,N)$ and put
\[
 P=N^2,\qquad p(z)=P(1,z).
\]
The function $p$ is positive, real-valued, convex and locally Lipschitz.}
{ Moreover, $p(z)=O(1+|z|^2)$ as $|z|\to\infty$.}

{
Let $Q$ be a Hermitian majorant of $P$ with $Q(x)=P(x)$ at $x=(1,m)$.
Write
\[
 Q(1,z)=p(m)+2\operatorname{Re}\bigl(d_m(z-m)\bigr)
           +K|z-m|^2,\qquad c_m=\frac{d_m}{p(m)}.
\]
For the reflection $R_m$ from Lemma~{\ref{cap-lemma}},
recall {\eqref{mirror-map}}
\[
 L_m(z)=1+2c_m(z-m),\qquad w_m(z)=m-\frac{z-m}{L_m(z)}.
\]
By Lemma~{\ref{cap-lemma}} and
{\eqref{cap-size}},
\[
 \begin{gathered}
 |c_m(z-m)|\le\frac12,\qquad K|z-m|^2\le\frac{p(m)}4,
 \qquad {L_m(z)\ne0},\\
 \Longrightarrow\quad p(z)=P(R_m(1,z))=|L_m(z)|^2p(w_m(z)).
 \end{gathered}
\]

By Lemma~{\ref{quadratic-disc}}, $p$ agrees with a polynomial $h$
on a nonempty open disc $\Omega\subset\C$. Let $H$ be the Hermitian
homogenization of $h$, so $H(1,z)=h(z)$.}
{
Explicitly,
\[
 \begin{aligned}
 h(z)&=A|z|^2+2\operatorname{Re}(Bz)+D
       \qquad(A,D\in\mathbb R,\ B\in\C),\\
 H(a,b)&=A|b|^2+2\operatorname{Re}(B\bar a b)+D|a|^2.
 \end{aligned}
\]
At this stage $H$ need not be positive definite.}

{
Put
\[
 U=\operatorname{int}\{z\in\C:p(z)=h(z)\}\supseteq\Omega.
\]
Suppose, to the contrary, that $U\ne\C$. Fix $z_c\in U$ and choose $z_*\in\C\setminus U$ such that
\[
 0<d=\min_{z\in\C\setminus U}|z-z_c|=|z_*-z_c|<\infty.
\]
Set
\[
 e=\frac{z_*-z_c}{d},\qquad m=z_*-te,\qquad
 0<t<\min\{d/3,1\}.
\]}
{
Since $|m-z_c|=d-t$,
\[
 |z-m|<t
 \quad\Longrightarrow\quad |z-z_c|<d
 \quad\Longrightarrow\quad p(z)=h(z).
\]
In particular, $p(m)=h(m)>0$.

As $m$ remains bounded, $p-h$ has a common Lipschitz bound on a fixed
disc containing all $z$ with $|z-m|\le1$. By $(p-h)(m)=0$ and quadratic
growth at infinity, there exist $C_1,C_2,C_3>0$ independent of $t$ such that
\[
 \begin{aligned}
 |z-m|<t\quad&\Longrightarrow\quad p(z)-h(z)=0,\\
 t\le|z-m|\le1\quad&\Longrightarrow\quad
 p(z)-h(z)\le C_1|z-m|
      \le\frac{C_1}{t}|z-m|^2,\\
 |z-m|\ge1\quad&\Longrightarrow\quad
 p(z)-h(z)\le C_2(1+|z|^2)\le C_3|z-m|^2 .
 \end{aligned}
\]
With $C=\max\{C_1,C_3\}$ and $t<1$,
\begin{equation}\label{propagate}
 p(z)\le h(z)+\frac Ct|z-m|^2\qquad(z\in\C).
\end{equation}
Set
\[
 Q_t(a,b)=H(a,b)+\frac Ct|b-ma|^2.
\]
For $a\ne0$, {\eqref{propagate}} gives
\[
 P(a,b)=|a|^2p(b/a)
 \le|a|^2Q_t(1,b/a)=Q_t(a,b).
\]
By continuity,
\[
 P\le Q_t\quad\text{on }\C^2,\qquad
 Q_t(1,m)=H(1,m)=P(1,m)=p(m)>0.
\]
Thus $Q_t$ is a positive definite Hermitian majorant. Moreover,
\[
 \begin{gathered}
 Q_t(1,z)=p(m)+2\operatorname{Re}\bigl(h_z(m)(z-m)\bigr)+K_t|z-m|^2,\\
 K_t=A+\frac Ct,\qquad d_m=h_z(m)=A\bar m+B,\qquad
 c_m=\frac{d_m}{p(m)}.
 \end{gathered}
\]
As $m\to z_*$, there exist constants $C_4,\delta>0$, independent of small
$t$, with $|c_m|\le C_4$ and $p(m)\ge\delta$. For sufficiently small $t$,
$K_t>0$ and, whenever $|z-m|<2t$,
\[
 \begin{aligned}
 |c_m(z-m)|&\le2C_4t<\tfrac12,\\
 K_t|z-m|^2&\le4|A|t^2+4Ct<\tfrac{\delta}{4}\le\tfrac{p(m)}4.
 \end{aligned}
\]
Hence {\eqref{cap-size}} holds for $Q_t$ and,
for $|z-m|<2t$, $|L_m(z)|\ge1-2|c_m(z-m)|>0$. Take $x=(1,m)$ and the
reflection $R_m$ associated with $Q_t$.}
{
Thus
\[
 p(z)=|L_m(z)|^2p(w_m(z))\qquad(|z-m|<2t).
\]}

{
Write $R_my=2f(y)x-y$ and denote the polarized form of $H$ by $H(y,x)$.
For $y=(a,b)$,
\[
 \begin{aligned}
 \langle y,x\rangle_{Q_t}&=H(y,x)+\frac Ct(b-ma)\overline{(x_2-mx_1)}
                         =H(y,x),\\
 f(y)&=\frac{\langle y,x\rangle_{Q_t}}{Q_t(x)}
     =\frac{H(y,x)}{H(x)}.
 \end{aligned}
\]
Consequently,
\[
 \begin{gathered}
 H(y-f(y)x,x)=0,\qquad R_my=f(y)x-(y-f(y)x),\\
 H(R_my)=|f(y)|^2H(x)+H(y-f(y)x)=H(y)
 \qquad(y\in\C^2).
 \end{gathered}
\]
By {\eqref{mirror-map}},
\[
 \begin{aligned}
 w_m(z_*)&=z_*-te-\frac{te}{1+2c_mte}\\
 &=z_*-2te+\frac{2c_mt^2e^2}{1+2c_mte}
 \end{aligned}
\]
and $c_m$ is bounded.}
{ Thus
\[
 w_m(z_*)=z_*-2te+O(t^2),
 \qquad |w_m(z_*)-z_c|\le d-2t+O(t^2)<d
\]
for small $t$.}
{
As $|z_*-m|=t<2t$, continuity of $w_m$ gives a neighborhood $V$ of $z_*$ such that
\[
 |z-m|<2t,\qquad |w_m(z)-z_c|<d\qquad(z\in V).
\]
In particular, $p(w_m(z))=h(w_m(z))$ for $z\in V$. Consequently,
\[
 \begin{aligned}
 p(z)&=P(R_m(1,z))=|L_m(z)|^2p(w_m(z))\\
     &=|L_m(z)|^2h(w_m(z))=H(R_m(1,z))\\
     &=H(1,z)=h(z)\qquad(z\in V).
 \end{aligned}
\]}
{
Thus $z_*\in U$, contradicting the choice $z_*\notin U$. Hence
\[
 U=\C,\qquad p(z)=h(z)\qquad(\forall\,z\in\C).
\]}
{
For $a\ne0$, homogeneity gives
\[
 P(a,b)=|a|^2p(b/a)=|a|^2h(b/a)=H(a,b).
\]
Continuity gives equality also for $a=0$.}
{ Therefore
\[
 P(a,b)=H(a,b)\qquad(\forall\,(a,b)\in\C^2).
\]
Since $P=N^2$, $H$ is positive definite. Thus $E$ satisfies the
parallelogram identity.

For arbitrary $x,y\in X$, $\dim_{\C}\operatorname{span}_{\C}\{x,y\}\le2$.
It follows that
\[
 \norm{x+y}^2+\norm{x-y}^2
 =2\norm{x}^2+2\norm{y}^2.
\]}
{ By the Jordan--von Neumann theorem {\cite{JvN}},
the norm of $X$ is induced by a complex inner product.}
{
The complex polarization identity gives
\[
 \langle x,y\rangle
 =\tfrac14\bigl(\norm{x+y}^2-\norm{x-y}^2
      +i\norm{x+iy}^2-i\norm{x-iy}^2\bigr).
\]
Since $X$ is complete, it is a complex Hilbert space.
}
\end{proof}

\begin{corollary}\label{nj-stability}
{Let $(X_n)_{n\ge1}$ be a sequence of nonzero complex Banach spaces of arbitrary dimensions. Then}
\[
 \DC(X_n)\longrightarrow2\quad\Longleftrightarrow\quad C_{NJ}(X_n)\longrightarrow1.
\]
\end{corollary}
\begin{proof}
{
By definition {\cite[p.~282]{KMT}},
\[
 C_{NJ}(X)=\sup_{\substack{x,y\in X\\(x,y)\ne(0,0)}}
 \frac{\norm{x+y}^2+\norm{x-y}^2}{2(\norm{x}^2+\norm{y}^2)}.
\]
Taking $y=0$ gives $C_{NJ}(X)\ge1$.
If $\dim_{\C}X=1$, then $X$ is complex linearly isometric to $\C$, so
$C_{NJ}(X)=1$ by the parallelogram identity and $\DC(X)=2$ by Proposition~\ref{balance}.
Hence each subsequence selected below satisfies $\dim_{\C}X_n\ge2$.

\smallskip
Suppose $\DC(X_n)\to2$. Assume, for contradiction, that $C_{NJ}(X_n)\not\to1$.
Since $C_{NJ}(X_n)\ge1$, pass to a subsequence (still denoted by $X_n$)
and choose $\varepsilon>0$ such that
\[
 C_{NJ}(X_n)>1+\varepsilon\qquad(\forall\,n).
\]
By homogeneity, choose $x_n,y_n\in X_n$ such that
\[
 \norm{x_n}^2+\norm{y_n}^2=1,\qquad
 \frac{\norm{x_n+y_n}^2+\norm{x_n-y_n}^2}{2}>1+\varepsilon .
\]
Define the seminorm
\[
 N_n(a,b)=\norm{ax_n+by_n}\qquad((a,b)\in\C^2).
\]
Then
\[
 \begin{aligned}
 |N_n(a,b)-N_n(a',b')|
 &\le\norm{(a-a')x_n+(b-b')y_n}\\
 &\le |a-a'|\norm{x_n}+|b-b'|\norm{y_n}\\
 &\le |a-a'|+|b-b'|,
 \end{aligned}
\]
and
\[
 0\le N_n(a,b)\le |a|\norm{x_n}+|b|\norm{y_n}\le |a|+|b|.
\]
Thus $\{N_n\}$ is equicontinuous and uniformly bounded on
\[
 K=\{(a,b)\in\C^2:|a|+|b|=1\},
 \qquad\sup_{n\ge1,\ z\in K}N_n(z)\le1.
\]
By the Arzel\`a--Ascoli theorem
{\cite[Theorem~7.25]{Rudin}}, as in Theorem~{\ref{rigid}},
$N_n\to N$ uniformly on $K$ along a subsequence. Extend $N$ to $\C^2$ by
\[
 N(a,b)=(|a|+|b|)N\left(\frac{(a,b)}{|a|+|b|}\right)
 \quad((a,b)\ne(0,0)),\qquad N(0,0)=0.
\]
For every $R>0$,
\[
 \sup_{|a|+|b|\le R}|N_n(a,b)-N(a,b)|
 \le R\sup_{z\in K}|N_n(z)-N(z)|\longrightarrow0.
\]
Passing to the limit in the seminorm inequalities gives
\[
 N(\lambda a)=|\lambda|N(a),\qquad N(a+b)\le N(a)+N(b)
 \quad(a,b\in\C^2,\ \lambda\in\C).
\]
Moreover,
\[
 N(1,0)^2+N(0,1)^2
 =\lim_{n\to\infty}\bigl(N_n(1,0)^2+N_n(0,1)^2\bigr)=1.
\]
Put
\[
 Z=\C^2/\ker N,\qquad \norm{\hat a}_Z=N(a)
 \quad(a\in\C^2,\ \hat a=a+\ker N).
\]
Then $Z$ is a nonzero finite-dimensional complex Banach space {\cite[Theorem~1.21 and \S1.43]{RudinFA}}.

Fix $\hat a,\hat b\in S_Z$ and representatives $a,b\in\C^2$ with
$N(a)=N(b)=1$. For sufficiently large $n$, put
\[
 a_n=\frac{a}{N_n(a)},\qquad b_n=\frac{b}{N_n(b)}
 \quad\Longrightarrow\quad
 \begin{cases}
 a_n\to a,\ b_n\to b,\\
 N_n(a_n)=N_n(b_n)=1.
 \end{cases}
\]
Set $T_n(s,t)=sx_n+ty_n$. Then $T_na_n,T_nb_n\in S_{X_n}$.
For $c,d\in\C^2$, define
\[
 M_n(c,d)=\max_{\zeta\in\T}N_n(c+\zeta d)
         =M_{X_n}(T_nc,T_nd),\qquad
 M_Z(\hat c,\hat d)=\max_{\zeta\in\T}N(c+\zeta d).
\]
By the reverse triangle inequality and the estimate for maxima,
\[
 \begin{aligned}
 &|M_n(a_n,rb_n)-M_Z(\hat a,r\hat b)|\\
 &\quad\le\sup_{\zeta\in\T}|N_n(a_n+r\zeta b_n)-N(a+r\zeta b)|\\
 &\quad\le N_n(a_n-a)+rN_n(b_n-b)
      +\sup_{\zeta\in\T}|N_n(a+r\zeta b)-N(a+r\zeta b)|\\
 &\quad\longrightarrow0
 \qquad(0\le r\le1).
 \end{aligned}
\]
Here we used the common Lipschitz bound and uniform convergence on
bounded sets. Since $M_n(a_n,rb_n)\ge1$, the limiting denominator is
also at least one. Thus
\[
 \begin{gathered}
 (1+r)\frac{M_n(a_n,b_n)}{M_n(a_n,rb_n)}\le\DC(X_n)\longrightarrow2\\
 \Longrightarrow\quad
 (1+r)\frac{M_Z(\hat a,\hat b)}{M_Z(\hat a,r\hat b)}\le2
 \qquad(\hat a,\hat b\in S_Z,\ r\in[0,1]).
 \end{gathered}
\]
By Theorem~{\ref{sharp}},
$2\le\DC(Z)\le2$, so $\DC(Z)=2$. Theorem~{\ref{hilb-rigid}}
implies that $Z$ is a complex Hilbert space.

Taking limits in the chosen ratios,
\[
 \frac{N_n(1,1)^2+N_n(1,-1)^2}{2}>1+\varepsilon
 \quad\overset{n\to\infty}{\Longrightarrow}\quad
 \frac{N(1,1)^2+N(1,-1)^2}{2}\ge1+\varepsilon .
\]
For $\hat u=(1,0)+\ker N$, $\hat v=(0,1)+\ker N$,
the parallelogram identity gives
\[
 \begin{aligned}
 \frac{N(1,1)^2+N(1,-1)^2}{2}
 &=\frac{\norm{\hat u+\hat v}_Z^2+\norm{\hat u-\hat v}_Z^2}{2}\\
 &=\norm{\hat u}_Z^2+\norm{\hat v}_Z^2
 =N(1,0)^2+N(0,1)^2=1.
 \end{aligned}
\]
The two estimates give $1\ge1+\varepsilon$, a contradiction. Hence $C_{NJ}(X_n)\to1$.

\smallskip
Conversely, suppose $C_{NJ}(X_n)\to1$. Assume, for contradiction, that $\DC(X_n)\not\to2$.
Since $\DC(X_n)\ge2$, pass to a subsequence with
$\DC(X_n)>2+\varepsilon$ for some $\varepsilon>0$ and all $n$. Choose $u_n,v_n\in S_{X_n}$
and $r_n\in[0,1]$ such that
\[
 (1+r_n)\frac{M_{X_n}(u_n,v_n)}{M_{X_n}(u_n,r_nv_n)}>2+\varepsilon .
\]
Define
\[
 N_n(a,b)=\norm{au_n+bv_n}\qquad((a,b)\in\C^2).
\]
As above, the seminorms are equicontinuous and uniformly bounded on $K$.
By the Arzel\`a--Ascoli theorem and compactness of $[0,1]$, pass to a
subsequence such that
\[
 N_n\longrightarrow N\quad\text{uniformly on bounded sets of }\C^2,
 \qquad r_n\longrightarrow r_0\in[0,1].
\]
\begingroup
\addtolength{\abovedisplayskip}{-2pt}
\addtolength{\belowdisplayskip}{-2pt}
\addtolength{\belowdisplayshortskip}{-2pt}
Here $N$ is a seminorm. Put $Z=\C^2/\ker N$ as before. Since
\[
 N_n(1,0)=N_n(0,1)=1
 \quad\Longrightarrow\quad
 N(1,0)=N(0,1)=1,
\]
$Z\ne\{0\}$.

By the definition of $C_{NJ}$,
\[
 N_n(a+b)^2+N_n(a-b)^2
 \le2C_{NJ}(X_n)\bigl(N_n(a)^2+N_n(b)^2\bigr)
 \qquad(a,b\in\C^2).
\]
Taking limits gives
\[
 N(a+b)^2+N(a-b)^2\le2\bigl(N(a)^2+N(b)^2\bigr).
\]
Replacing $(a,b)$ by $\bigl((a+b)/2,(a-b)/2\bigr)$ gives
\[
 N(a)^2+N(b)^2\le\tfrac12\bigl(N(a+b)^2+N(a-b)^2\bigr).
\]
Hence
\[
 N(a+b)^2+N(a-b)^2=2\bigl(N(a)^2+N(b)^2\bigr)
 \qquad(a,b\in\C^2).
\]
The parallelogram identity holds on $Z$. By the Jordan--von Neumann theorem {\cite{JvN}},
$Z$ is a complex Hilbert space.

Write
\[
 e_1=(1,0),\qquad e_2=(0,1),\qquad
 \hat u=e_1+\ker N,\quad\hat v=e_2+\ker N.
\]
Then $\hat u,\hat v\in S_Z$, and
\[
 \begin{aligned}
 M_{X_n}(u_n,v_n)
 &=\max_{\zeta\in\T}N_n(e_1+\zeta e_2)\\
 &\longrightarrow\max_{\zeta\in\T}N(e_1+\zeta e_2)=M_Z(\hat u,\hat v).
 \end{aligned}
\]
For the varying radii,
\[
 \begin{aligned}
 &|M_{X_n}(u_n,r_nv_n)-M_Z(\hat u,r_0\hat v)|\\
 &\quad\le\sup_{\zeta\in\T}|N_n(e_1+r_n\zeta e_2)-N(e_1+r_0\zeta e_2)|\\
 &\quad\le |r_n-r_0|+\sup_{\zeta\in\T}|N_n(e_1+r_0\zeta e_2)-N(e_1+r_0\zeta e_2)|\\
 &\quad\longrightarrow0,
 \end{aligned}
\]
where $N_n(e_2)=1$. Since $M_{X_n}(u_n,r_nv_n)\ge1$, also
$M_Z(\hat u,r_0\hat v)\ge1$. Taking limits gives
\[
 (1+r_0)\frac{M_Z(\hat u,\hat v)}{M_Z(\hat u,r_0\hat v)}
 \ge2+\varepsilon .
\]
By Proposition~{\ref{balance}}, $\DC(Z)=2$.
Consequently,
\[
 2+\varepsilon\le\DC(Z)=2,
\]
which contradicts $\varepsilon>0$. Hence $\DC(X_n)\to2$.
\par\endgroup
}
\end{proof}

\subsection{Parametrized family of complex sequence planes}
\begin{theorem}\label{pscale}
{For the complex sequence planes $\ell_p^2$,}
\[
 \DC(\ell_p^2)=2\quad\Longleftrightarrow\quad p=2
 \qquad(1\le p\le\infty).
\]
{Moreover, $\DC(\ell_p^2)<9/4$ for $1\le p<\infty$. The function $t\mapsto\DC(\ell_{1/t}^2)$ is continuous on $[0,1]$, with value $\DC(\ell_\infty^2)$ at $t=0$, and}
\[
 \{\DC(\ell_p^2):2\le p\le\infty\}=[2,9/4].
\]
\end{theorem}
\begin{proof}
{
\leavevmode\par\nopagebreak[4]\proofheading{Step 1. The lower endpoint.}
By Proposition~{\ref{balance}},
\[
 \DC(\ell_2^2)=2.
\]
Let $1<p<\infty$, $p\ne2$. For $0<s<1$, take
\[
 u=(1,0),\qquad a=(1-s^p)^{1/p},\qquad v=(a,s).
\]
Then $\norm{u}_p=1$ and
\[
 \norm{v}_p^p=a^p+s^p=(1-s^p)+s^p=1.
\]
For $t\ge0$ and $\zeta\in\T$,
\[
 \norm{u+\zeta tv}_p^p=|1+\zeta ta|^p+t^ps^p
 \le(1+ta)^p+t^ps^p.
\]
Equality holds at $\zeta=1$, so
\[
 M(u,tv)=\norm{u+tv}_p=\bigl((1+ta)^p+t^ps^p\bigr)^{1/p}.
\]
For $0\le t\le1$, set $F_{u,v}(t)=M((1-t)u,tv)$.
Since $|1-t+\zeta ta|\le1-t+ta$ with equality at $\zeta=1$,
\[
 \begin{aligned}
 G(t):=F_{u,v}(t)^p
 &=\max_{\zeta\in\T}\bigl(|1-t+\zeta ta|^p+t^ps^p\bigr)\\
 &=\norm{(1-t)u+tv}_p^p=\bigl(1-t(1-a)\bigr)^p+t^ps^p.
 \end{aligned}
\]
Suppose, to the contrary, that $\DC(\ell_p^2)=2$. By the midpoint criterion in the proof of
Proposition~{\ref{balance}}, $F_{u,v}$, hence $G$, has a global
minimum at $t=1/2$. Thus $G'(1/2)=0$. Differentiating,
\[
 G'(t)=-p(1-a)\bigl(1-t(1-a)\bigr)^{p-1}+pt^{p-1}s^p.
\]
It follows that
\[
 \begin{gathered}
 G'(1/2)=0
 \quad\Longrightarrow\quad
 -(1-a)\left(\frac{1+a}{2}\right)^{p-1}
       +\left(\frac12\right)^{p-1}s^p=0,\\
 \Longrightarrow\quad (1-a)(1+a)^{p-1}=s^p
 \qquad(0<s<1).
 \end{gathered}
\]
As $s\downarrow0$, Taylor's formula {\cite[Theorem~5.15]{Rudin}} gives
\[
 \begin{aligned}
 a&=(1-s^p)^{1/p}=1-\frac{s^p}{p}+O(s^{2p}),\\
 1-a&=\frac{s^p}{p}+O(s^{2p}),\qquad
 \frac{1-a}{s^p}\longrightarrow\frac1p .
 \end{aligned}
\]
Dividing by $s^p$ and using $a\to1$ as $s\downarrow0$,
\[
 \frac{1-a}{s^p}(1+a)^{p-1}=1
 \quad\overset{s\downarrow0}{\Longrightarrow}\quad \frac{2^{p-1}}p=1
 \quad\Longrightarrow\quad 2^{p-1}=p.
\]
The function $\varphi(p)=2^{p-1}-p$ is strictly convex because
$\varphi''(p)=(\log2)^2\,2^{p-1}>0$. Since
$\varphi(1)=\varphi(2)=0$, its only zeros are $1$ and $2$.
This contradicts $1<p<\infty$, $p\ne2$. By Theorem~{\ref{sharp}},
\[
 \DC(\ell_p^2)>2\qquad(1<p<\infty,\ p\ne2).
\]

For $p=1$, take $e_1=(1,0)$ and $e_2=(0,1)$. Then
\[
 \norm{e_1+e_2}_1^2+\norm{e_1-e_2}_1^2=8
 >4=2\norm{e_1}_1^2+2\norm{e_2}_1^2.
\]
Thus the norm of $\ell_1^2$ is not induced by an inner product, and
Theorem~{\ref{hilb-rigid}} gives $\DC(\ell_1^2)>2$.
For $p=\infty$, Theorem~{\ref{sharp}} gives
\[
 \DC(\ell_\infty^2)=\frac94>2.
\]
Consequently,
\[
 \DC(\ell_p^2)=2\quad\Longleftrightarrow\quad p=2
 \qquad(1\le p\le\infty).
\]

\smallskip
\proofheading{Step 2. The strict upper bound for $1\le p<\infty$.}
Let $1<p<\infty$. For distinct $x,y\in S_{\ell_p^2}$,
\[
 \begin{aligned}
 \left\|\frac{x+y}{2}\right\|_p^p
 &=\sum_{j=1}^2\left|\frac{x_j+y_j}{2}\right|^p\\
 &\le\sum_{j=1}^2\left(\frac{|x_j|+|y_j|}{2}\right)^p
 \le\tfrac12\bigl(\norm{x}_p^p+\norm{y}_p^p\bigr)=1.
 \end{aligned}
\]
At least one inequality is strict for $x\ne y$, by the equality
condition in the triangle inequality in $\C$ and strict convexity of
$t\mapsto t^p$ on $[0,\infty)$. Thus $\ell_p^2$ is strictly convex.

Suppose, to the contrary, that $\DC(\ell_p^2)=9/4$. By Theorem~{\ref{rigid}}\textup{(ii)},
there are $u_n,v_n\in S_{\ell_p^2}$ with $M(u_n,v_n/2)\to1$.
Since $S_{\ell_p^2}\times S_{\ell_p^2}$ is compact, pass to a subsequence
with $(u_n,v_n)\to(u,v)\in S_{\ell_p^2}\times S_{\ell_p^2}$. The estimate
\[
 |M(u_n,v_n/2)-M(u,v/2)|
 \le\norm{u_n-u}_p+\tfrac12\norm{v_n-v}_p\longrightarrow0
\]
gives $M(u,v/2)=1$. For any such unit pair,
\[
 \norm{u+v/2}_p\le1,\qquad \norm{u-v/2}_p\le1,
\]
and
\[
 1=\norm{u}_p=\left\|\frac{(u+v/2)+(u-v/2)}2\right\|_p
 \le\frac{\norm{u+v/2}_p+\norm{u-v/2}_p}{2}\le1.
\]
Hence
\[
 \norm{u+v/2}_p=\norm{u-v/2}_p=1.
\]
Strict convexity implies $u+v/2=u-v/2$, so $v=0$. This contradicts
$\norm{v}_p=1$ and rules out $\DC(\ell_p^2)=9/4$.
In fact, the same strict-convexity argument gives
\[
 M(u,v/2)>1\qquad(\forall\,u,v\in S_{\ell_p^2}).
\]
By the same continuity estimate and compactness,
\[
 H_\infty^{\ell_p^2}(1/2)
 =\min_{u,v\in S_{\ell_p^2}}M(u,v/2)-1>0.
\]
The final assertion of Theorem~{\ref{sharp}} implies
$\DC(\ell_p^2)<9/4$ $(1<p<\infty)$.
For $p=1$, Theorem~{\ref{one}} below gives
\[
 \DC(\ell_1^2)<\frac{20}{9}<\frac94.
\]
Thus $\DC(\ell_p^2)<9/4$ for every $1\le p<\infty$.

\smallskip
\proofheading{Step 3. Continuity in $1/p$.}
Suppose two norms on the same nonzero complex vector space satisfy, for
some $k\ge1$,
\[
 \norm{z}_X\le\norm{z}_Y\le k\norm{z}_X
 \qquad(\forall\,z).
\]
For $u,v\in S_Y$, put
\[
 \alpha=\norm{u}_X,\quad \beta=\norm{v}_X,\qquad
 u'=\frac{u}{\alpha},\quad v'=\frac{v}{\beta}.
\]
Then
\[
 \alpha,\beta\in[1/k,1],\qquad u',v'\in S_X.
\]
By coefficient monotonicity in {\eqref{dual}},
for $r\in[0,1]$,
\[
 \begin{aligned}
 M_Y(u,v)
 &\le kM_X(u,v)
 =kM_X(\alpha u',\beta v')
 \le kM_X(u',v'),\\
 M_Y(u,rv)
 &\ge M_X(u,rv)
 =M_X(\alpha u',r\beta v')\\
 &\ge M_X(k^{-1}u',k^{-1}rv')
 =k^{-1}M_X(u',rv').
 \end{aligned}
\]
Since $M_Y(u,rv),M_X(u',rv')\ge1$,
\[
 (1+r)\frac{M_Y(u,v)}{M_Y(u,rv)}
 \le k^2(1+r)\frac{M_X(u',v')}{M_X(u',rv')}
 \le k^2\DC(X).
\]
Taking the supremum gives $\DC(Y)\le k^2\DC(X)$.
For the reverse estimate, apply the same argument to the norms
$k^{-1}\norm{\cdot}_Y$ and $\norm{\cdot}_X$, since
\[
 k^{-1}\norm{z}_Y\le\norm{z}_X\le k(k^{-1}\norm{z}_Y).
\]
Positive scalar multiplication of a norm preserves $\DC$, since
$z\mapsto z/c$ is an isometry from $(X,\norm{\cdot})$ onto
$(X,c\norm{\cdot})$ for $c>0$. Hence $\DC(X)\le k^2\DC(Y)$, and
\[
 k^{-2}\DC(X)\le\DC(Y)\le k^2\DC(X).
\]

On $\C^2$, for $1\le p<q<\infty$ and $z\ne0$,
\[
 \sum_{j=1}^2\left(\frac{|z_j|}{\norm{z}_p}\right)^q
 \le \sum_{j=1}^2\left(\frac{|z_j|}{\norm{z}_p}\right)^p=1
 \quad\Longrightarrow\quad \norm{z}_q\le\norm{z}_p.
\]
H\"older's inequality {\cite[p.~139]{Rudin}} with exponents $q/p$ and $q/(q-p)$ gives
\[
 \sum_{j=1}^2|z_j|^p
 \le \left(\sum_{j=1}^2|z_j|^q\right)^{p/q}2^{1-p/q}.
\]
Consequently,
\[
 \norm{z}_q\le\norm{z}_p\le2^{1/p-1/q}\norm{z}_q
 \qquad(z\in\C^2).
\]
For $q=\infty$,
\[
 \norm{z}_\infty\le\norm{z}_p\le2^{1/p}\norm{z}_\infty.
\]
Consequently, for arbitrary $p,q\in[1,\infty]$, the preceding
norm comparison applies with $k=2^{|1/p-1/q|}$, where $1/\infty=0$.
We obtain
\[
 2^{-2|1/p-1/q|}\DC(\ell_p^2)
 \le\DC(\ell_q^2)
 \le2^{2|1/p-1/q|}\DC(\ell_p^2).
\]
Since $2^{|1/p-1/q|}\to1$ as $1/q\to1/p$,
\[
 \lim_{1/q\to1/p}\DC(\ell_q^2)=\DC(\ell_p^2)
 \qquad(1\le p\le\infty).
\]
Thus $1/p\mapsto\DC(\ell_p^2)$ is continuous on $[0,1]$.

\smallskip
\proofheading{Step 4. The range on $2\le p\le\infty$.}
By Steps~1 and~3,
\[
 \DC(\ell_2^2)=2,\qquad\DC(\ell_\infty^2)=\frac94,
\]
and the map $1/p\mapsto\DC(\ell_p^2)$ is continuous on $[0,1/2]$.
The intermediate value theorem {\cite[Theorem~4.23]{Rudin}} and Theorem~{\ref{sharp}} give
\[
 [2,9/4]\subseteq\{\DC(\ell_p^2):2\le p\le\infty\}
 \subseteq[2,9/4].
\]
Hence
\[
 \{\DC(\ell_p^2):2\le p\le\infty\}=[2,9/4].
 \qedhere
\]
}
\end{proof}

\section{An explicit gap in complex \texorpdfstring{$L_1$}{L1}}
\begin{theorem}\label{one}
{For every nonzero complex $L_1(\mu)$ space, $\DC(L_1(\mu))<20/9$.}
\par\noindent {Put $d=(\sqrt{17}-1)/4$. Then}
\begin{equation}\label{onebound}
 2<(1+d)\sqrt{2-d^2}\ \le\ \DC(\ell_1^2)\ <\ \tfrac{20}{9}.
\end{equation}
{If $L_1(\mu)$ contains two disjointly supported unit vectors, then $\DC(L_1(\mu))\ge(1+d)\sqrt{2-d^2}$.}
\end{theorem}
\begin{proof}
{
\leavevmode\par\nopagebreak[4]\proofheading{Upper bound.}
Let $X=L_1(\mu)$, $u,v\in S_X$, $0\le r\le1$ and let $m$ be
normalized arc measure on $\T$. Restrict $\mu$ to the $\sigma$-finite set
\[
 E=\{|u|+|v|>0\}=\bigcup_{k\ge1}E_k,\qquad
 E_k=\{|u|+|v|>1/k\},\qquad
 \mu(E_k)\le k\int_E(|u|+|v|)\,d\mu=2k.
\]
The jointly measurable integrand $|u(\omega)+r\zeta v(\omega)|$
is dominated by $|u(\omega)|+|v(\omega)|$, whose integral over $E\times\T$ is $2$. For $\alpha,\beta\in\C$, rotation invariance gives
\[
 \int_{\T}|\alpha+r\zeta\beta|\,dm(\zeta)
 =\int_{\T}\bigl|\,|\alpha|+r\zeta|\beta|\,\bigr|\,dm(\zeta).
\]
By Fubini's theorem \cite[Chapter~6, \S3.1]{SteinShakarchiReal}
and the integral triangle inequality,
\begin{align*}
 M(u,rv)
 &\ge \int_{\T}\norm{u+r\zeta v}_1\,dm(\zeta)\\
 &=\int_E\int_{\T}|u+r\zeta v|\,dm(\zeta)\,d\mu\\
 &=\int_E\int_{\T}\bigl|\,|u|+r\zeta|v|\,\bigr|\,dm(\zeta)\,d\mu\\
 &=\int_{\T}\int_E\bigl|\,|u|+r\zeta|v|\,\bigr|\,d\mu\,dm(\zeta)\\
 &\ge\int_{\T}\left|\int_E (|u|+r\zeta|v|)\,d\mu\right|dm(\zeta)
 =\int_{\T}|1+r\zeta|\,dm(\zeta).
\end{align*}
See also \cite[Introduction]{DjordjevicPavlovic} for this first-mean estimate.
For $0\le r<1$, the binomial series
\[
 (1+r\zeta)^{1/2}=\sum_{k=0}^{\infty}\binom{1/2}{k}r^k\zeta^k
\]
converges absolutely and uniformly on $\T$ (with the branch
equal to $1$ at $r=0$). Orthogonality,
$\int_{\T}\zeta^j\overline{\zeta}^{\,k}\,dm(\zeta)=\delta_{jk}$, gives
the scalar mean estimate (see also \cite[Examples]{DjordjevicPavlovic})
\begin{align*}
 \int_{\T}|1+r\zeta|\,dm(\zeta)
 &=\lim_{N\to\infty}\int_{\T}
 \left|\sum_{k=0}^N\binom{1/2}{k}r^k\zeta^k\right|^2dm(\zeta)\\
 &=\sum_{k=0}^{\infty}\binom{1/2}{k}^{\!2}r^{2k}
 \ge1+\frac{r^2}{4}.
\end{align*}
Since $\bigl||1+r\zeta|-|1+\zeta|\bigr|\le1-r$ on $\T$, the
inequality extends to $r=1$. Hence
\[
 1+H_\infty^X(r)=\inf_{u,v\in S_X}M(u,rv)\ge1+\frac{r^2}{4}.
\]
Substitution into \eqref{modbound} of Theorem~\ref{sharp} gives
\[
 \DC(X)\le\max_{0\le r\le1}b(r),\qquad
 b(r)=(1+r)\left(1+\frac{1-r}{1+r^2/4}\right)
 =\frac{(1+r)(8-4r+r^2)}{4+r^2}.
\]
\[
 \frac{20}{9}-b(r)=\frac{P(r)}{9(4+r^2)},\qquad
 P(r)=8-36r+47r^2-9r^3.
\]
For $0\le r\le1/2$,
\[
 P(r)\ge 8-36r+\frac{85}{2}r^2>0,\qquad
 \Delta=36^2-4\cdot8\cdot\frac{85}{2}=-64<0.
\]
For $1/2\le r\le1$,
\begin{align*}
 P'(r)&=-36+94r-27r^2,\qquad P''(r)=94-54r\ge40,\\
 P'(r)&\ge P'(1/2)=17/4>0,\qquad P(r)\ge P(1/2)=5/8>0.
\end{align*}
Thus $b(r)<20/9$ on $[0,1]$, and by continuity,
\[
 \DC(X)\le\max_{0\le r\le1}b(r)<20/9.
\]

\smallskip
\proofheading{Lower bound.}
For $0<d<1$, set
\[
 a=\frac{1+d}{2},\qquad b=\frac{1-d}{2},\qquad
 u=(a,-b),\qquad v=(1/2,1/2).
\]
We have $\norm{u}_1=a+b=1=\norm{v}_1$. For $s>0$ and $c=\operatorname{Re}\zeta$,
$\zeta\in\T$, define
\[
 A_s(c)=a^2+\frac{s^2}{4}+asc,\qquad
 B_s(c)=b^2+\frac{s^2}{4}-bsc.
\]
Since $\norm{u+s\zeta v}_1=|a+s\zeta/2|+|b-s\zeta/2|$, we have
\[
 M(u,sv)=\max_{-1\le c\le1}F_s(c),\qquad
 F_s(c)=\sqrt{A_s(c)}+\sqrt{B_s(c)}.
\]
$F_s$ is continuous on $[-1,1]$ with positive radicands on $(-1,1)$.
For $-1<c<1$,
\begin{align*}
 F_s'(c)&=\frac{s}{2}\left(\frac{a}{\sqrt{A_s(c)}}-
                              \frac{b}{\sqrt{B_s(c)}}\right),\\
 F_s''(c)&=-\frac{a^2s^2}{4A_s(c)^{3/2}}
           -\frac{b^2s^2}{4B_s(c)^{3/2}}<0,\\
 a^2B_s(c)-b^2A_s(c)
 &=\frac{s^2}{4}(a^2-b^2)-abs(a+b)c
 =\frac{s}{4}\bigl(sd-(1-d^2)c\bigr).
\end{align*}
Since $a,b>0$,
\[
 \operatorname{sgn}F_s'(c)
 =\operatorname{sgn}\bigl(sd-(1-d^2)c\bigr).
\]
Hence
\[
 M(u,sv)=F_s(c_s),\qquad c_s=\min\left\{1,\frac{sd}{1-d^2}\right\}.
\]
Taking $s=1-d^2$ gives $c_s=d$. Since $s=2a(1-d)=2b(1+d)$,
\begin{align*}
 \sqrt{A_s(d)}&=a\sqrt{1+(1-d)^2+2d(1-d)}=a\sqrt{2-d^2},\\
 \sqrt{B_s(d)}&=b\sqrt{1+(1+d)^2-2d(1+d)}=b\sqrt{2-d^2}.
\end{align*}
Thus $M(u,sv)=F_s(d)=(a+b)\sqrt{2-d^2}=\sqrt{2-d^2}$.
For $s=1$, $d/(1-d^2)\ge1\iff d\ge(\sqrt5-1)/2$.
Then $c_1=1$ and
\[
 M(u,v)=F_1(1)=\left|a+\tfrac12\right|+\left|b-\tfrac12\right|=1+d.
\]
By \eqref{def} with $s=1-d^2$,
\[
 \DC(\ell_1^2)\ge(1+s)\frac{M(u,v)}{M(u,sv)}
 =\frac{(2-d^2)(1+d)}{\sqrt{2-d^2}}
 =(1+d)\sqrt{2-d^2}=:f(d).
\]
For $0<d<1$,
\[
 f'(d)=\sqrt{2-d^2}-\frac{d(1+d)}{\sqrt{2-d^2}}
 =\frac{2-d-2d^2}{\sqrt{2-d^2}}.
\]
Its sign changes from positive to negative at
$d_*=(\sqrt{17}-1)/4$. Since
\[
 \frac{\sqrt5-1}{2}<\frac34<d_*<1,
\]
the maximum of $f$ on $[(\sqrt5-1)/2,1)$ is attained at $d_*$. Hence
\[
 \DC(\ell_1^2)\ge f(d_*)>f(3/4)=\frac{7\sqrt{23}}{16}>2.
\]
This proves \eqref{onebound}. If $g,h\in S_X$ have disjoint supports,
\[
 \norm{\alpha g+\beta h}_1
 =|\alpha|\norm{g}_1+|\beta|\norm{h}_1=|\alpha|+|\beta|
 \qquad(\alpha,\beta\in\C).
\]
Thus $\ell_1^2$ embeds isometrically into $X$, giving
$\DC(X)\ge\DC(\ell_1^2)$ by \eqref{def}.
\qedhere
}
\end{proof}

\begin{corollary}\label{duality}
{There exists a pair of mutually dual complex Banach spaces with
different values of the circular Dunkl--Williams constant. Hence $\DC$
fails to be duality-invariant. Moreover, the triple
$(\DW(X),J(X),C_{NJ}(X))$ does not determine $\DC(X)$ uniquely.}
\end{corollary}
\begin{proof}
{
Every complex linear functional on $\C^2$ has the form
$\varphi_y(x)=x_1y_1+x_2y_2$ for $y=(y_1,y_2)\in\C^2$.
By the triangle inequality, with equality on a maximizing coordinate vector
or suitable coordinate phases, respectively,
\[
 \|\varphi_y\|_{(\ell_1^2)^*}=\max\{|y_1|,|y_2|\},\qquad
 \|\varphi_y\|_{(\ell_\infty^2)^*}=|y_1|+|y_2|.
\]
Thus the spaces are mutually dual up to linear isometry.
By Theorems~\ref{one} and~\ref{sharp},
\[
 \DC(\ell_1^2)<\frac{20}{9}<\frac94=\DC(\ell_\infty^2).
\]
The definitions of $J$ and $C_{NJ}$ \cite[pp.~277, 282]{KMT}
give, by the triangle inequality,
\[
 J(X)\le2,\qquad
 \frac{\norm{x+y}^2+\norm{x-y}^2}{2(\norm{x}^2+\norm{y}^2)}
 \le\frac{(\norm{x}+\norm{y})^2}{\norm{x}^2+\norm{y}^2}\le2
 \quad((x,y)\ne(0,0)).
\]
Take $u=e_1$, $v=e_2$ in $\ell_1^2$ and $u=(1,1)$, $v=(1,-1)$
in $\ell_\infty^2$. Both pairs satisfy
\[
 \norm u=\norm v=1,\qquad \norm{u+v}=\norm{u-v}=2.
\]
Hence
\[
 J(X)\ge2,\qquad
 C_{NJ}(X)\ge\frac{4+4}{2(1+1)}=2,
 \qquad J(X)=C_{NJ}(X)=2.
\]

For the classical constant, write
\[
 \DW(X)=\sup_{\substack{x,y\in X\setminus\{0\}\\x\ne y}}Q_X(x,y),\qquad
 Q_X(x,y)=\frac{\norm{x}+\norm{y}}{\norm{x-y}}
 \left\|\frac{x}{\norm{x}}-\frac{y}{\norm{y}}\right\|.
\]
For $0<\varepsilon<1$, choose
\[
 \renewcommand{\arraystretch}{1.22}
 \begin{array}{cccccc}
 X & x & y & \norm{x} & \norm{y} & \norm{x-y}\\ \hline
 \ell_1^2 & (1,\varepsilon) & (1,0) & 1+\varepsilon & 1 & \varepsilon\\
 \ell_\infty^2 & (1,1) & (1-\varepsilon,1+\varepsilon) & 1 & 1+\varepsilon & \varepsilon
 \end{array}
\]
Then
\[
 \frac{x}{\norm{x}}-\frac{y}{\norm{y}}
 =\frac{\varepsilon}{1+\varepsilon}
 \begin{cases}
 (-1,1),&X=\ell_1^2,\\
 (2,0),&X=\ell_\infty^2.
 \end{cases}
\]
In both spaces,
\[
 \left\|\frac{x}{\norm{x}}-\frac{y}{\norm{y}}\right\|
 =\frac{2\varepsilon}{1+\varepsilon},\qquad
 Q_X(x,y)=\frac{2+\varepsilon}{\varepsilon}\,
 \frac{2\varepsilon}{1+\varepsilon}
 =\frac{2(2+\varepsilon)}{1+\varepsilon}.
\]
Using $\DW(X)\le4$ \cite{DW},
\[
 4=\lim_{\varepsilon\downarrow0}Q_X(x,y)\le\DW(X)\le4.
\]
Both spaces have $(\DW(X),J(X),C_{NJ}(X))=(4,2,2)$, with distinct
values of $\DC$.
\qedhere
}
\end{proof}

The right shift on complex $\ell_1$ shows that a strict gap below $9/4$ need not give the fixed point property. Indeed the right shift $S(x_1,x_2,\ldots)=(0,x_1,x_2,\ldots)$ preserves
distances and maps the nonempty closed bounded convex set
\[
 K=\left\{x=(x_j)\in\ell_1:x_j\in[0,\infty),\ \sum_{j\ge1}x_j=1\right\}
\]
into itself. Suppose, to the contrary, that $Sx=x$ for some $x\in K$. Induction gives
$x_j=0$ for all $j$, contradicting $\sum_{j\ge1}x_j=1$.
Hence $S$ has no fixed point in $K$. { For comparison, the classical implication from $\DW(X)<4$ to the fixed point property for nonexpansive self-maps of nonempty closed bounded convex sets is \cite[Theorem~11]{JLM}.For a complex Banach space $X$, this conclusion applies to its underlying real space, since quotient spaces, convex sets, and nonexpansive maps all use the same norm.}

\section{Circular means, complex convexity, and the phase-orbit quotient}\label{sec:variants}
Let $m$ denote normalized arc measure on $\T$. For $1\le q<\infty$ replace $M$ in \eqref{def} by the integral mean
\[
 M_q(x,y)=\left(\int_{\T}\norm{x+\zeta y}^{q}\,dm(\zeta)\right)^{1/q},
 \qquad
 \DW_{C,q}(X)=\sup_{\substack{u,v\in S_X\\0\le r\le1}}
 (1+r)\frac{M_q(u,v)}{M_q(u,rv)}.
\]
For $r\ge0$, the complex convexity modulus is $H_q^X(r)=\inf_{u,v\in S_X}M_q(u,rv)-1$ \cite{DGT,BP}. { At $q=2$ this is the quadratic PL-convexity modulus $\delta_{2,X}^{\circ}$ of \cite[Eq.~(5.3)]{LiZhaoLiVNJ}.} For unit vectors Jensen and Minkowski give
\begin{equation}\label{meanbounds}
 M_q(u,rv)\ge 1,\qquad
 M_q(u,v)\le M_q(u,rv)+1-r\qquad(0\le r\le1).
\end{equation}
Indeed,
\[
 \int_\T(u+r\zeta v)\,dm(\zeta)=u,\qquad
 \norm{(u+\zeta v)-(u+r\zeta v)}=1-r\quad(\zeta\in\T).
\]
The reverse triangle inequality for the $L_q$ norm gives
\[
 |M_q(u,rv)-M_q(u,sv)|\le|r-s|
 \quad\Longrightarrow\quad |H_q^X(r)-H_q^X(s)|\le|r-s|
 \qquad(r,s\ge0).
\]
Thus the argument of Theorem~\ref{sharp} gives
\[
 2\le\DW_{C,q}(X)\le
 \max_{r\in[0,1]}(1+r)\left(1+\frac{1-r}{1+H_q^X(r)}\right)
 \le\tfrac94 .
\] Taking $q$-means in the pointwise chord bound from Theorem~\ref{sharp} gives
\[
 (1+r)M_q(u,v)\le\DW(X)M_q(u,rv)
 \quad\Longrightarrow\quad \DW_{C,q}(X)\le\DW(X).
\]
For a nonzero complex Hilbert space $H$, Proposition~\ref{balance} gives the
pointwise inequality with constant $2$. Thus, for $u,v\in S_H$ and $0\le r\le1$,
$(1+r)M_q(u,v)\le 2M_q(u,rv)$, and $\DW_{C,q}(H)=2$ by taking $r=1$.

\begin{theorem}\label{finite-rigidity}
Let $X$ be a nonzero complex Banach space. Fix $1\le q<\infty$ and let $E=(\C^2,\norm{\cdot}_E)$, where
$\norm{(a,b)}_E=\max\{|a|,|a|/2+|b|\}$. Then
\[
 \DW_{C,q}(X)=9/4
 \quad\Longleftrightarrow\quad
 \text{$E$ is finitely representable in $X$}.
\]
For a triple $(u,v,r)\in S_X^2\times[0,1]$,
\[
 \begin{aligned}
 (1+r)\frac{M_q(u,v)}{M_q(u,rv)}=\tfrac94
 \quad\Longleftrightarrow\quad&
 r=\tfrac12,\quad
 \norm{au+bv}=\norm{(a,b)}_E\quad(\forall\,a,b\in\C).
 \end{aligned}
\]
{If $\dim_{\C}X<\infty$, then $\DW_{C,q}(X)=9/4$ if and only if there is a complex linear isometric embedding $E\hookrightarrow X$. If $\DW_{C,q_0}(X)=9/4$ for some $1\le q_0<\infty$, then $\DW_{C,q}(X)=9/4$ for all $1\le q<\infty$.}
\end{theorem}
\begin{proof}
{
\leavevmode\par\nopagebreak[4]\proofheading{Step 1. Equality on the two circles.}
For $u,v\in S_X$ and $0\le r\le1$, \eqref{meanbounds} gives the analogue of \eqref{parabola},
\begin{align*}
 Q_q(u,v,r)&:=(1+r)\frac{M_q(u,v)}{M_q(u,rv)}\\
 &\le (1+r)\left(1+\frac{1-r}{M_q(u,rv)}\right)
 \le (1+r)(2-r)=\frac94-\left(r-\frac12\right)^2.
\end{align*}
Equality $Q_q(u,v,r)=9/4$ forces $r=1/2$ and
\[
 M_q(u,v/2)=1,\qquad M_q(u,v)=\frac32.
\]
By the complex Hahn--Banach theorem \cite[Corollary to Theorem~3.3]{RudinFA},
choose $g\in S_{X^*}$ with $g(u)=1$. Suppose, for contradiction,
that $c=g(v)/2\ne0$. Then $\operatorname{Im}(\zeta c)\ne0$ on some open arc of $\T$.
Since $m(\T)=1$ and $q\ge1$,
\begin{align*}
 1&=\int_{\T}\operatorname{Re}(1+\zeta c)\,dm(\zeta)
 <\int_{\T}|1+\zeta c|\,dm(\zeta)\\
 &\le\int_{\T}\norm{u+\zeta v/2}\,dm(\zeta)
 \le M_q(u,v/2)=1.
\end{align*}
This is a contradiction. Hence $g(v)=0$, and $\norm{u+\zeta v/2}\ge |g(u+\zeta v/2)|=1$. Moreover,
\[
 \int_\T\bigl(\norm{u+\zeta v/2}^q-1\bigr)\,dm(\zeta)=M_q(u,v/2)^q-1=0,
\]
The integrand is continuous and nonnegative, so it vanishes on $\T$. Hence
$\norm{u+\zeta v}\le\norm{u+\zeta v/2}+1/2=3/2$.
Similarly,
\[
 \int_\T\bigl((3/2)^q-\norm{u+\zeta v}^q\bigr)\,dm(\zeta)
 =(3/2)^q-M_q(u,v)^q=0.
\]
Therefore
\begin{equation}\label{allphases}
 \norm{u+\zeta v/2}=1,\qquad \norm{u+\zeta v}=\frac32
 \qquad(\zeta\in\T).
\end{equation}

\smallskip
\proofheading{Step 2. Recovery of the norm.}
By Hahn--Banach, for $\zeta\in\T$ take $f_\zeta\in S_{X^*}$ with
$f_\zeta(u+\zeta v)=3/2$. By~\eqref{allphases},
\[
 \frac32
 =\operatorname{Re} f_\zeta(u+\zeta v/2)
  +\operatorname{Re} f_\zeta(\zeta v/2)
 \le |f_\zeta(u+\zeta v/2)|+|f_\zeta(\zeta v/2)|
 \le 1+\frac12.
\]
Equality throughout gives
\[
 f_\zeta(u+\zeta v/2)=1,\quad f_\zeta(\zeta v/2)=\frac12
 \quad\Longrightarrow\quad
 f_\zeta(u)=\frac12,\quad f_\zeta(v)=\bar\zeta.
\]
For $a,b\in\C$,
\begin{align*}
 \norm{au+bv}
 &\ge\max\left\{|g(au+bv)|,\ \max_{\zeta\in\T}|f_\zeta(au+bv)|\right\}\\
 &=\max\left\{|a|,\ \max_{\zeta\in\T}|a/2+\bar\zeta b|\right\}
 =\max\{|a|,|a|/2+|b|\}.
\end{align*}
For $z=\rho\zeta$ ($0\le\rho\le1/2$, $\zeta\in\T$), convexity and
\eqref{allphases} give
\[
 u+zv=(\tfrac12+\rho)(u+\zeta v/2)+(\tfrac12-\rho)(u-\zeta v/2)\in B_X.
\]
\proofheading{Case 1. $|b|\le|a|/2$.}
If $a\ne0$, then $|b/a|\le1/2$ and
\[
 \norm{au+bv}=|a|\norm{u+(b/a)v}\le |a|.
\]
If $a=0$, then $b=0$ and the same bound holds.

\proofheading{Case 2. $|b|>|a|/2$.}
Put $b_1=|a|b/(2|b|)$ and $b_2=b-b_1$. Since
$|b_1|=|a|/2$ and $|b_2|=|b|-|a|/2$, Case~1 and the triangle inequality give
\[
 \norm{au+bv}\le\norm{au+b_1v}+|b_2|
 \le |a|+|b|-|a|/2=|a|/2+|b|.
\]
Thus $\norm{au+bv}=\norm{(a,b)}_E$ for all $a,b\in\C$.
Conversely, taking $(a,b)=(1,\zeta/2)$ and $(1,\zeta)$ gives
\eqref{allphases}, hence
$Q_q(u,v,1/2)=(3/2)(3/2)/1=9/4$.

\smallskip
\proofheading{Step 3. Finite representability.}
Suppose $\DW_{C,q}(X)=9/4$. Choose $(u_n,v_n,r_n)\in S_X^2\times[0,1]$
with $Q_n:=Q_q(u_n,v_n,r_n)\to9/4$, and put $m_n(t)=M_q(u_n,tv_n)$.
Step~1 gives
\[
 (r_n-1/2)^2\le 9/4-Q_n\longrightarrow0.
\]
We claim that $m_n(r_n)\to1$. Suppose, to the contrary, that this fails.
By \eqref{meanbounds}, pass to a subsequence with $m_n(r_n)\ge1+\delta$
for some $\delta>0$. Along this subsequence,
\[
 Q_n\le(1+r_n)\left(1+\frac{1-r_n}{1+\delta}\right)
 \longrightarrow\frac32\left(1+\frac{1}{2(1+\delta)}\right)<\frac94,
\]
contradicting $Q_n\to9/4$. Hence $m_n(r_n)\to1$. For $s,t\in[0,1]$,
Minkowski's inequality gives
\[
 |m_n(t)-m_n(s)|
 \le\left(\int_\T\norm{(t-s)\zeta v_n}^q\,dm(\zeta)\right)^{1/q}
 =|t-s|.
\]
Consequently,
\[
 |m_n(1/2)-1|\le |1/2-r_n|+|m_n(r_n)-1|\to0,\quad
 m_n(1)=\frac{Q_n m_n(r_n)}{1+r_n}\longrightarrow\frac32.
\]
Define $T_n(a,b)=au_n+bv_n$ and $N_n(a,b)=\norm{T_n(a,b)}$. For
$z,w\in\C^2$,
\[
 N_n(z)\le\norm z_1,\qquad
 |N_n(z)-N_n(w)|\le N_n(z-w)\le\norm{z-w}_1.
\]
By Arzel\`a--Ascoli \cite[Theorem~7.25(b)]{Rudin}, a subsequence
(still indexed by $n$) converges uniformly on the compact set
$K=\{z\in\C^2:\norm z_1=1\}$. By homogeneity,
\[
 N(z):=\lim_n N_n(z)=\norm z_1\lim_n N_n(z/\norm z_1)\quad(z\ne0),
 \qquad N(0)=0.
\]
The limit $N$ is a seminorm by absolute homogeneity and subadditivity, and
\[
 \eta_n:=\sup_{z\in K}|N_n(z)-N(z)|\to0,\qquad
 |N_n(z)-N(z)|\le\eta_n\norm z_1\quad(z\in\C^2).
\]
Since $|N(z)-N(w)|\le N(z-w)$, $\norm{[z]}_Z=N(z)$ defines a norm on
$Z=\C^2/\ker N$, a finite-dimensional Banach space. The vectors
$U=[e_1]$ and $V=[e_2]$ lie in $S_Z$ since
$N(e_j)=\lim_n N_n(e_j)=1$ ($j=1,2$).
For $t\in\{1/2,1\}$,
\begin{align*}
 |m_n(t)-M_q(U,tV)|
 &\le\left(\int_\T|N_n(1,t\zeta)-N(1,t\zeta)|^q\,dm(\zeta)\right)^{1/q}\\
 &\le(1+t)\eta_n\longrightarrow0.
\end{align*}
Thus $M_q(U,V/2)=1$, $M_q(U,V)=3/2$ and $Q_q(U,V,1/2)=9/4$.
By Steps~1--2,
\[
 N(a,b)=\norm{aU+bV}_Z=\norm{(a,b)}_E,\qquad \ker N=\{0\}.
\]
Let $\kappa=\min_{z\in K}N(z)>0$ and $\varepsilon_n=\eta_n/\kappa$.
Since $N(z)\ge\kappa\norm z_1$, we have
\[
 (1-\varepsilon_n)\norm z_E\le\norm{T_nz}
 \le(1+\varepsilon_n)\norm z_E.
\]
For large $n$, $T_n$ is an embedding with
\[
 1\le\norm{T_n}\norm{T_n^{-1}}
 \le\frac{1+\varepsilon_n}{1-\varepsilon_n}\longrightarrow1.
\]
Conversely, finite representability gives embeddings
$S_n:E\hookrightarrow X$ with $\norm{S_n}\norm{S_n^{-1}}\le1+\delta_n$,
where $\delta_n\downarrow0$. For $T_n=\norm{S_n^{-1}}S_n$,
\[
 \norm z_E\le\norm{T_nz}\le(1+\delta_n)\norm z_E
 \qquad(z\in E).
\]
Set $u_n=T_ne_1/\norm{T_ne_1}$ and $v_n=T_ne_2/\norm{T_ne_2}$. Then
\[
 \norm{u_n-T_ne_1}=\norm{T_ne_1}-1\le\delta_n,\qquad
 \norm{v_n-T_ne_2}=\norm{T_ne_2}-1\le\delta_n.
\]
For $t\in\{1/2,1\}$ and $\zeta\in\T$, set
$h(t)=\norm{(1,t\zeta)}_E=\max\{1,1/2+t\}$. Then
\begin{align*}
 \bigl|\norm{u_n+t\zeta v_n}-h(t)\bigr|
 &\le\norm{u_n-T_ne_1}+t\norm{v_n-T_ne_2}
       +\bigl|\norm{T_n(1,t\zeta)}-h(t)\bigr|\\
 &\le (1+t+h(t))\delta_n.
\end{align*}
Uniform convergence in $\zeta$ gives $M_q(u_n,v_n/2)\to1$ and
$M_q(u_n,v_n)\to3/2$. Hence
\[
 \frac94\ge\DW_{C,q}(X)\ge
 \frac32\frac{M_q(u_n,v_n)}{M_q(u_n,v_n/2)}
 \longrightarrow\frac32\frac{h(1)}{h(1/2)}=\frac94.
\]
In finite dimensions, continuity of $Q_q$ (by Minkowski and \eqref{meanbounds})
and compactness of $S_X^2\times[0,1]$ ensure attainment.
Steps~1--2 give the isometry criterion. Finite representability is independent
of $q$, which proves the last assertion.
\qedhere
}
\end{proof}

The two bounding norms in \eqref{sandwich} illustrate the role of phase. In the coordinate basis their values at $(1,e^{it}/2)$ are both one. At $(1,e^{it})$ the lower norm is $\max\{1,\sqrt{5/4+\cos t}\}$, which reaches $3/2$ only at $e^{it}=1$. The upper norm is $3/2$ throughout the circle. Theorem~\ref{finite-rigidity} recovers the upper norm from this latter equality.

\begin{corollary}\label{means}
For $1\le q<\infty$,
\[
 \DW_{C,q}(\ell_\infty^n)<\tfrac94=\DW_{C,q}(c_0)
 \qquad(\forall\,n\in\mathbb N,\ n\ge1).
\]
No triple in $c_0$ attains this value. More precisely,
\[
 \DW_{C,q}(\ell_\infty^{m+1})\ge\tfrac32\sqrt{\tfrac54+\cos(\pi/m)}
 \qquad(m\in\mathbb N,\ m\ge2).
\]
For every nonzero complex $L_4(\mu)$ space, $\DW_{C,4}(L_4(\mu))=2$. In particular $\DW_{C,4}(\ell_4^2)<\DC(\ell_4^2)$.
\end{corollary}
\begin{proof}
{
\leavevmode\par\nopagebreak[4]\proofheading{Nonattainment in $c_0$.}
Suppose, to the contrary, that a triple in $c_0$ attains $9/4$.
Its unit vectors $u,v$ satisfy \eqref{allphases} by Theorem~\ref{finite-rigidity}. For each $j$,
\[
 |u_j|+\tfrac12|v_j|
 =\max_{\xi\in\T}|u_j+\xi v_j/2|
 \le\max_{\xi\in\T}\norm{u+\xi v/2}_\infty=1.
\]
Since $u,v\in c_0$, $|u_j+\zeta v_j|\to0$. By \eqref{allphases},
for each $\zeta\in\T$ some $j=j(\zeta)$ satisfies
\[
 \frac32=|u_j+\zeta v_j|
 \le |u_j|+|v_j|\le 1+\frac12|v_j|\le\frac32.
\]
Equality forces $|v_j|=1$, $|u_j|=1/2$, and $\zeta v_j=2u_j$. Consequently,
\[
 \T\subseteq\{2u_j/v_j:j\in J\},\qquad
 J=\{j:|v_j|=1\}.
\]
Since $v\in c_0$, the set $J$ is finite.
This contradicts the infinitude of $\T$. Hence no triple in $c_0$ attains $9/4$.

Zero extension embeds $\ell_\infty^n$ isometrically into $c_0$ for $n\ge1$.
Suppose, to the contrary, that $\DW_{C,q}(\ell_\infty^n)=9/4$.
By compactness, this would yield an attaining triple in $c_0$,
contradicting the nonattainment proved above.
Hence $\DW_{C,q}(\ell_\infty^n)<9/4$.

\smallskip
\proofheading{The lower bound and the supremum in $c_0$.}
For $m\ge2$, put $\omega=e^{2\pi i/m}$ and take
\[
 u=(1,\tfrac12,\ldots,\tfrac12),\qquad
 v=(0,1,\omega,\ldots,\omega^{m-1})\qquad\text{in }S_{\ell_\infty^{m+1}}.
\]
For each $\zeta\in\T$, choose $0\le j<m$ with
$|\operatorname{Arg}(\zeta\omega^j)|\le\pi/m$ (the phases are equally spaced).
Then
\begin{align*}
 \norm{u+\zeta v/2}_\infty
 &=\max\left\{1,\max_{0\le k<m}\tfrac12|1+\zeta\omega^k|\right\}=1,\\
 \norm{u+\zeta v}_\infty^2
 &\ge \left|\tfrac12+\zeta\omega^j\right|^2
 =\tfrac54+\operatorname{Re}(\zeta\omega^j)
 \ge\tfrac54+\cos(\pi/m).
\end{align*}
Thus $M_q(u,v/2)=1$ and $M_q(u,v)\ge\sqrt{5/4+\cos(\pi/m)}$. At $r=1/2$,
\[
 \frac94\ge\DW_{C,q}(c_0)\ge\DW_{C,q}(\ell_\infty^{m+1})
 \ge\frac32\frac{M_q(u,v)}{M_q(u,v/2)}
 \ge\frac32\sqrt{\frac54+\cos(\pi/m)}.
\]
Letting $m\to\infty$ gives $\DW_{C,q}(c_0)=(3/2)\sqrt{9/4}=9/4$.

\smallskip
\proofheading{The fourth circular mean in $L_4$.}
Let $X=L_4(\mu)\ne\{0\}$, $u,v\in S_X$ and $0\le r\le1$.
For $a,b\in\C$ and $\zeta\in\T$, put $w=\bar a b\zeta$.
Using $4(\operatorname{Re}w)^2=2|w|^2+2\operatorname{Re}(w^2)$, we get
\begin{align*}
 |a+r\zeta b|^4
 &=\bigl(|a|^2+r^2|b|^2+2r\operatorname{Re}w\bigr)^2\\
 &=|a|^4+4r^2|a|^2|b|^2+r^4|b|^4\\
 &\quad+4r(|a|^2+r^2|b|^2)\operatorname{Re}(\bar a b\zeta)
       +2r^2\operatorname{Re}(\bar a^{\,2}b^2\zeta^2).
\end{align*}
Since $\int_{\T}\zeta\,dm(\zeta)=\int_{\T}\zeta^2\,dm(\zeta)=0$,
\[
 \int_{\T}|a+r\zeta b|^4\,dm(\zeta)
 =|a|^4+4r^2|a|^2|b|^2+r^4|b|^4.
\]
Restrict $\mu$ to the $\sigma$-finite set
\[
 A=\bigcup_{k\ge1}A_k,\qquad
 A_k=\{|u|^4+|v|^4>1/k\},\qquad
 \mu(A_k)\le k\int_A(|u|^4+|v|^4)\,d\mu=2k.
\]
For the nonnegative measurable integrand, Tonelli's theorem
\cite[Chapter~6, proof of Theorem~3.3]{SteinShakarchiReal} gives
\begin{align*}
 M_4(u,rv)^4
 &=\int_{\T}\int_A|u+r\zeta v|^4\,d\mu\,dm(\zeta)\\
 &=\int_A\int_{\T}|u+r\zeta v|^4\,dm(\zeta)\,d\mu\\
 &=\int_A\bigl(|u|^4+4r^2|u|^2|v|^2+r^4|v|^4\bigr)\,d\mu\\
 &=1+4r^2\int_A|u|^2|v|^2\,d\mu+r^4,
\end{align*}
where $\int_A|u|^2|v|^2\,d\mu\le\norm u_4^2\norm v_4^2=1$ by H\"older's
inequality. Applying the same formula to $(ru,v)$ gives
\[
 M_4(ru,v)^4=r^4+4r^2\int_A|u|^2|v|^2\,d\mu+1=M_4(u,rv)^4.
\]
The identity
\[
 (1+r)(u+\zeta v)=(u+r\zeta v)+(ru+\zeta v)
\]
and Minkowski's inequality in $L_4(\T\times A,m\times\mu)$ give
\[
 (1+r)M_4(u,v)\le M_4(u,rv)+M_4(ru,v)=2M_4(u,rv).
\]
Thus $(1+r)M_4(u,v)/M_4(u,rv)\le2$, with equality at $r=1$, so $\DW_{C,4}(X)=2$.
For counting measure on $\{1,2\}$, Theorem~\ref{pscale} gives
\[
 \DW_{C,4}(\ell_4^2)=2<\DC(\ell_4^2).
 \qedhere
\]
}
\end{proof}

\begin{proposition}\label{qlimit}
{For $1\le q<\infty$, define
\[
 b_q:=\left(\int_\T\left|\frac{1+\zeta}{2}\right|^q\,dm(\zeta)\right)^{1/q}.
\]
Then, for every nonzero complex Banach space $X$,
\[
 |\DW_{C,q}(X)-\DC(X)|\le\tfrac94(1-b_q).
\]
Consequently,} as $q\to\infty$, $\DW_{C,q}(X)\to\DC(X)$ uniformly over all nonzero
complex Banach spaces $X$. In particular,
\[
 \DW_{C,q}(\ell_\infty^2)<\tfrac94\quad(1\le q<\infty),\qquad
 \lim_{q\to\infty}\DW_{C,q}(\ell_\infty^2)=\tfrac94 .
\]
\end{proposition}
\begin{proof}
Fix $1\le q<\infty$ and $x,y\in X$. Since $m(\T)=1$,
\[
 M_q(x,y)=\left(\int_\T\norm{x+\zeta y}^q\,dm(\zeta)\right)^{1/q}
 \le\max_{\zeta\in\T}\norm{x+\zeta y}=M(x,y).
\]
If $M(x,y)=0$, both means vanish. Otherwise, by the Hahn--Banach formula
\eqref{dual}, take $f_0\in B_{X^*}$ such that
\[
 |f_0(x)|+|f_0(y)|=M(x,y).
\]
Set $A=|f_0(x)|$ and $B=|f_0(y)|$, so $A+B=M(x,y)>0$.
Independent phase rotations of $x$ and $y$ preserve both means.
We may therefore assume $f_0(x)=A$ and $f_0(y)=B$. Then
\[
 |f_0(x+\zeta y)|=|A+B\zeta|\le\norm{x+\zeta y}
 \qquad(\zeta\in\T).
\]
Put $\alpha=A/(A+B)\in[0,1]$. Since
\[
 |A+B\zeta|=(A+B)|\alpha+(1-\alpha)\zeta|,
\]
we have
\[
 \begin{aligned}
 M_q(x,y)&\ge\left(\int_\T|A+B\zeta|^q\,dm(\zeta)\right)^{1/q}\\
 &=(A+B)\left(\int_\T|\alpha+(1-\alpha)\zeta|^q\,dm(\zeta)\right)^{1/q}.
 \end{aligned}
\]
For $\alpha\in[0,1]$ and $\zeta\in\T$,
\[
 |\alpha+(1-\alpha)\zeta|^2
 =\left|\frac{1+\zeta}{2}\right|^2+
 \left(\alpha-\frac12\right)^2|1-\zeta|^2
 \ge\left|\frac{1+\zeta}{2}\right|^2.
\]
Equality holds at $\alpha=1/2$. Hence
\[
 \min_{0\le\alpha\le1}
 \left(\int_\T|\alpha+(1-\alpha)\zeta|^q\,dm(\zeta)\right)^{1/q}
 =\left(\int_\T\left|\frac{1+\zeta}{2}\right|^q\,dm(\zeta)\right)^{1/q}=b_q.
\]
\begingroup
\addtolength{\abovedisplayskip}{-2pt}
\addtolength{\belowdisplayskip}{-2pt}
\addtolength{\belowdisplayshortskip}{-2pt}
It follows that $M_q(x,y)\ge(A+B)b_q=b_q M(x,y)$, and therefore
\[
 b_q M(x,y)\le M_q(x,y)\le M(x,y)\qquad(x,y\in X).
\]

By the definition of $b_q$, $0<b_q\le1$. For $u,v\in S_X$ and
$0\le r\le1$, \eqref{meanbounds} gives $M(u,rv)\ge M_q(u,rv)\ge1$.
The comparison of the means at the two radii yields
\[
 \begin{aligned}
 (1+r)\frac{M_q(u,v)}{M_q(u,rv)}
 &\le(1+r)\frac{M(u,v)}{b_q M(u,rv)}
 \le\frac{1}{b_q}\DC(X),\\
 (1+r)\frac{M_q(u,v)}{M_q(u,rv)}
 &\ge(1+r)\frac{b_q M(u,v)}{M(u,rv)}.
 \end{aligned}
\]
Taking suprema, we obtain
\[
 b_q\DC(X)\le\DW_{C,q}(X)\le\frac{1}{b_q}\DC(X).
\]
\needspace{8\baselineskip}
By Theorem~\ref{sharp} and the bound following \eqref{meanbounds},
both $\DC(X)$ and $\DW_{C,q}(X)$ are at most $9/4$. Consequently,
\[
 \begin{aligned}
 \DC(X)-\DW_{C,q}(X)&\le(1-b_q)\DC(X)\le\tfrac94(1-b_q),\\
 \DW_{C,q}(X)-\DC(X)&\le(1-b_q)\DW_{C,q}(X)\le\tfrac94(1-b_q),
 \end{aligned}
\]
and hence
\[
 |\DW_{C,q}(X)-\DC(X)|\le\tfrac94(1-b_q).
\]

It remains to show that $b_q\to1$ as $q\to\infty$.
Put $g(\zeta)=|(1+\zeta)/2|$. Since $g$ is continuous,
$0\le g\le1$ and $g(1)=1$, for $0<\varepsilon<1$ the set
$I_\varepsilon=\{\zeta\in\T:g(\zeta)>1-\varepsilon\}$
contains an open arc about $1$, so $m(I_\varepsilon)>0$. Thus
\[
 b_q^q=\int_\T g(\zeta)^q\,dm(\zeta)
 \ge\int_{I_\varepsilon}g(\zeta)^q\,dm(\zeta)
 \ge(1-\varepsilon)^q m(I_\varepsilon).
\]
Taking $q$th roots gives
\[
 (1-\varepsilon)m(I_\varepsilon)^{1/q}\le b_q\le1.
\]
Since $m(I_\varepsilon)^{1/q}\to1$ as $q\to\infty$,
\[
 1-\varepsilon\le\liminf_{q\to\infty}b_q
 \le\limsup_{q\to\infty}b_q\le1.
\]
Letting $\varepsilon\downarrow0$, we obtain $b_q\to1$. Hence
\[
 |\DW_{C,q}(X)-\DC(X)|\le\tfrac94(1-b_q)\longrightarrow0
 \qquad(q\to\infty).
\]
The estimate is independent of $X$, so the convergence is uniform.
In particular, Theorem~\ref{sharp} gives
\[
 \lim_{q\to\infty}\DW_{C,q}(\ell_\infty^2)=\DC(\ell_\infty^2)=\tfrac94.
\]
By Corollary~\ref{means}, $\DW_{C,q}(\ell_\infty^2)<9/4$ for every finite $q$.\qedhere
\par\endgroup
\end{proof}

\subsection{Bounds from complex convexity moduli}
{Throughout the remainder of this section, set $M_\infty=M$ and $\DW_{C,\infty}=\DC$, and use $H_\infty^X(r)=\inf_{u,v\in S_X}M(u,rv)-1$. We first give an upper bound for $\DW_{C,q}(X)$ in terms of $H_q^X(1/2)$.}

\begin{theorem}\label{one-radius}
{Let $X$ be a nonzero complex Banach space and $1\le q\le\infty$. Then}
\[
 \boxed{\displaystyle \DW_{C,q}(X)\le\frac94-\bigl(H_q^X(1/2)\bigr)^2.}
\]
{The coefficient $1$ is optimal as a universal constant.
Equality holds for $X=\C$ and $q=\infty$, with
\[
 H_\infty^{\C}(1/2)=\frac12,\qquad \DC(\C)=2.
\]}
\end{theorem}
\begin{proof}
{
Fix $u,v\in S_X$. For $0\le r\le1$, put
\[
 G_r(\zeta)=u+r\zeta v,\qquad \varphi(r)=M_q(u,rv)=\norm{G_r}_{L_q(\T;X)}.
\]
For $q<\infty$, the pointwise triangle inequality and scalar Minkowski inequality
\cite[Chapter~1, Theorem~1.2]{SteinShakarchiFA} give the triangle inequality
in $L_q(\T;X)$. At $q=\infty$ we use the supremum norm. For $r,s,\lambda\in[0,1]$,
\[
 \begin{aligned}
 \varphi((1-\lambda)r+\lambda s)&=\norm{(1-\lambda)G_r+\lambda G_s}_{L_q(\T;X)}\\
 &\le(1-\lambda)\varphi(r)+\lambda \varphi(s),\\
 |\varphi(r)-\varphi(s)|&\le\norm{G_r-G_s}_{L_q(\T;X)}=|r-s|.
 \end{aligned}
\]
Since $m(\T)=1$ and $\int_\T\zeta\,dm(\zeta)=0$, the integral triangle
inequality and H\"older's inequality \cite[Chapter~1, Theorem~1.1]{SteinShakarchiFA}
(with $q=1,\infty$ immediate) yield
\[
 \varphi(0)=1,\qquad
 1=\left\|\int_\T G_r(\zeta)\,dm(\zeta)\right\|
 \le\int_\T\norm{G_r(\zeta)}\,dm(\zeta)
 \le\varphi(r)\le1+r.
\]
Thus, by the definition of $H_q^X$,
\[
 h:=H_q^X(1/2)\in[0,1/2],\qquad a:=\tfrac12-h\in[0,1/2],
 \qquad \varphi(1/2)\ge1+h.
\]
The Lipschitz estimate with $s=1$ yields $\varphi(1)\le\varphi(r)+1-r$.
Thus
\[
 Q(r):=(1+r)\frac{\varphi(1)}{\varphi(r)}
 \le(1+r)\left(1+\frac{1-r}{\varphi(r)}\right).
\]

\proofheading{Case 1. $0\le r\le a$.}
Since $\varphi(r)\ge1$ and $\frac{d}{dr}[(1+r)(2-r)]=1-2r\ge0$,
\[
 Q(r)\le(1+r)(2-r)\le(1+a)(2-a).
\]

\proofheading{Case 2. $a\le r\le1/2$.}
The Lipschitz estimate gives
\[
 \varphi(r)\ge \varphi(1/2)-(\tfrac12-r)\ge1+h-\tfrac12+r=1+r-a.
\]
Consequently,
\[
 Q(r)\le(1+r)\left(1+\frac{1-r}{1+r-a}\right)
       =(2-a)\psi(r),\qquad \psi(r):=\frac{1+r}{1+r-a}.
\]
Since
\[
 \psi'(r)=\frac{-a}{(1+r-a)^2}\le0,\qquad
 \psi(r)\le\psi(a)=1+a,
\]
the first two cases give
\[
 Q(r)\le(1+a)(2-a)=(\tfrac32-h)(\tfrac32+h)=\tfrac94-h^2
 \qquad(0\le r\le\tfrac12).
\]

\proofheading{Case 3. $1/2\le r\le1$.}
Since $\tfrac12=(1-\tfrac1{2r})\cdot0+\tfrac1{2r}\cdot r$, convexity gives
\[
 1+h\le\varphi(1/2)\le
 \left(1-\frac1{2r}\right)\varphi(0)+\frac1{2r}\varphi(r)
 =1+\frac{\varphi(r)-1}{2r}.
\]
Hence $\varphi(r)\ge1+2hr$, and
\[
 Q(r)\le(1+r)\left(1+\frac{1-r}{1+2hr}\right)
 =\frac{(1+r)[2+(2h-1)r]}{1+2hr}=:F(r).
\]
Using $r(1-r)\le1/4$ and $0\le h\le1/2$, we obtain
\[
 F(r)-2=\frac{(1-2h)r(1-r)}{1+2hr}
 \le\frac{1-2h}{4}
 =\frac14-h^2-h(\tfrac12-h)\le\frac14-h^2.
\]
Taking the supremum over all three intervals and all unit pairs yields
\[
 \DW_{C,q}(X)=\sup_{\substack{u,v\in S_X\\0\le r\le1}}
 (1+r)\frac{M_q(u,v)}{M_q(u,rv)}
 \le\frac94-\bigl(H_q^X(1/2)\bigr)^2.
\]
For $X=\C$ and $q=\infty$, $|u+r\zeta v|\le1+r$, with equality at
$\zeta=u\bar v$ for every unit pair. Thus $M_\infty(u,rv)=1+r$, and
\[
 H_\infty^\C(1/2)=\tfrac12,\qquad
 Q(r)=(1+r)\frac{2}{1+r}=2,\qquad
 \DC(\C)=2=\tfrac94-(\tfrac12)^2.
\]
Any universal coefficient $c$ in place of $1$ would therefore satisfy
$2\le9/4-c/4$, so $c\le1$.\qedhere
}
\end{proof}

\begin{corollary}\label{hilbert-modulus}
Let $(X_n)_{n\ge1}$ be a sequence of complex Banach spaces with $\dim_{\C}X_n\ge2$. If $\DC(X_n)\to2$, then
\[
 \sup_{\substack{r\ge0\\ 2\le q\le\infty}}
 \left|\frac{1+H_q^{X_n}(r)}{\sqrt{1+r^2}}-1\right|\longrightarrow0 .
\]
In particular, if $\dim_{\C}X\ge2$, then
\[
 \DC(X)=2\quad\Longrightarrow\quad
 H_q^X(r)=\sqrt{1+r^2}-1\qquad(2\le q\le\infty,\ r\ge0).
\]
\end{corollary}
\begin{proof}
{
For $r\ge0$ and $2\le q\le\infty$, write
\[
 R_X(r,q):=\frac{1+H_q^X(r)}{\sqrt{1+r^2}}
 =\inf_{u,v\in S_X}\frac{M_q(u,rv)}{\sqrt{1+r^2}}.
\]

In the defining inequality for $C_{NJ}(X)$, replacing $x$ and $y$ by $x+y$ and $x-y$,  we obtain
\[
 \begin{aligned}
 4(\norm{x}^2+\norm{y}^2)
 &=\norm{(x+y)+(x-y)}^2+\norm{(x+y)-(x-y)}^2\\
 &\le 2C_{NJ}(X)\bigl(\norm{x+y}^2+\norm{x-y}^2\bigr).
 \end{aligned}
\]
Take $x=u$ and $y=r\zeta v$, where $u,v\in S_X$ and $\zeta\in\T$
\[
 \norm{u+r\zeta v}^2+\norm{u-r\zeta v}^2
 \ge\frac{2(1+r^2)}{C_{NJ}(X)}.
\]
Invariance of $m$ under $\zeta\mapsto-\zeta$ gives
\[
 \begin{aligned}
 M_2(u,rv)^2
 &=\int_\T\norm{u+r\zeta v}^2\,dm(\zeta)
   =\int_\T\norm{u-r\zeta v}^2\,dm(\zeta)\\
 &=\frac12\int_\T\bigl(\norm{u+r\zeta v}^2+\norm{u-r\zeta v}^2\bigr)\,dm(\zeta)
 \ge\frac{1+r^2}{C_{NJ}(X)}.
 \end{aligned}
\]
The lower estimate also follows from \cite[Corollary~3.5, Eq.~(3.8)]{LiZhaoLiVNJ}.
Since $m(\T)=1$, H\"older's inequality \cite[Chapter~1, Theorem~1.1]{SteinShakarchiFA}
for $2<q<\infty$ and the endpoint definitions yield
\[
 M_\infty(u,rv)\ge M_q(u,rv)\ge M_2(u,rv)
 \ge\frac{\sqrt{1+r^2}}{\sqrt{C_{NJ}(X)}}\qquad(2\le q\le\infty).
\]
Taking infima and using Corollary~\ref{nj-stability} gives
\[
 R_X(r,q)\ge C_{NJ}(X)^{-1/2},\qquad C_{NJ}(X_n)^{-1/2}\longrightarrow1.
\]

Fix $u_n\in S_{X_n}$. By Hahn--Banach \cite[Corollary to Theorem~3.3]{RudinFA},
choose $f_n\in S_{X_n^*}$ with $f_n(u_n)=1$. As $\dim_\C X_n\ge2$,
choose $v_n\in S_{X_n}\cap\ker f_n$ and set
\[
 T_n(a,b)=au_n+bv_n,\qquad N_n(a,b)=\norm{T_n(a,b)}\qquad((a,b)\in\C^2).
\]
Then $N_n(1,z)\ge|f_n(u_n+zv_n)|=1$ for all $z\in\C$. We claim
\[
 \delta_n:=\sup_{|z|\le1}\left|N_n(1,z)-\sqrt{1+|z|^2}\right|\longrightarrow0.
\]
Suppose, to the contrary, that $\delta_n\not\to0$.
Then there exist $\varepsilon>0$ and a subsequence, still indexed by $n$, such that
$\delta_n\ge\varepsilon$. For the $\ell_1$-norm on $\C^2$,
\[
 0\le N_n(w)\le\norm w_1,\qquad
 |N_n(w)-N_n(w')|\le N_n(w-w')\le\norm{w-w'}_1,
\]
By Arzel\`a--Ascoli \cite[Theorem~7.25(b)]{Rudin}, a further subsequence,
still indexed by $n$, converges uniformly to $N$ on the compact set
$K=\{w\in\C^2:\norm w_1=1\}$.
Extend $N$ by $N(0)=0$ and $N(w)=\norm w_1N(w/\norm w_1)$ for $w\ne0$. Then
\[
 \eta_n:=\sup_{w\in K}|N_n(w)-N(w)|\to0,\qquad
 |N_n(w)-N(w)|\le\eta_n\norm w_1\quad(w\in\C^2).
\]
So $N_n\to N$ uniformly on bounded sets and
\[
 N(\lambda w)=|\lambda|N(w),\qquad N(w+w')\le N(w)+N(w')
 \quad(\lambda\in\C,\ w,w'\in\C^2).
\]
Pass to the quotient by $\ker N$, equipped with the norm induced by $N$:
\[
 Z=\C^2/\ker N,\qquad \widehat w=w+\ker N,\qquad \norm{\widehat w}_Z=N(w).
\]
Since $N(e_1)=N(e_2)=1$, $Z$ is a nonzero finite-dimensional Banach space,and $\widehat u=\widehat e_1,\widehat v=\widehat e_2\in S_Z$.
For arbitrary $\widehat x,\widehat y\in S_Z$
with representatives $x,y$. Since $N_n(x),N_n(y)\to1$, when $n$ is sufficiently large,
\[
 x_n=\frac{x}{N_n(x)}\to x,\qquad y_n=\frac{y}{N_n(y)}\to y,\qquad
 T_nx_n,T_ny_n\in S_{X_n}.
\]
For $t\in[0,1]$, define
\[
 \begin{aligned}
 A_n(t)&:=M_{X_n}(T_nx_n,tT_ny_n)=\max_{\zeta\in\T}N_n(x_n+t\zeta y_n),\\
 A(t)&:=M_Z(\widehat x,t\widehat y)=\max_{\zeta\in\T}N(x+t\zeta y).
 \end{aligned}
\]
We have
\[
 \begin{aligned}
 |A_n(t)-A(t)|
 &\le\sup_{\zeta\in\T}|N_n(x_n+t\zeta y_n)-N(x+t\zeta y)|\\
 &\le\norm{x_n-x}_1+t\norm{y_n-y}_1+\eta_n(\norm x_1+t\norm y_1)
 \longrightarrow0.
 \end{aligned}
\]
By \eqref{dual}, $A_n(t),A(t)\ge1$, 
\[
 (1+t)\frac{A(1)}{A(t)}
 =\lim_{n\to\infty}(1+t)\frac{A_n(1)}{A_n(t)}
 \le\lim_{n\to\infty}\DC(X_n)=2.
\]
Taking the supremum, with equality attained at $t=1$, we obtain $\DC(Z)=2$.
Therefore, by Theorem~\ref{hilb-rigid}, $Z$ is a Hilbert space.

With the inner product linear in the first variable, set $c=\langle\widehat v,\widehat u\rangle$.
For $z\in\C$,
\[
 1\le\lim_{n\to\infty}N_n(1,z)^2=N(1,z)^2
 =\norm{\widehat u+z\widehat v}_Z^2=1+2\operatorname{Re}(zc)+|z|^2.
\]
Substituting $z=-\overline c$ gives $1\le1-|c|^2$, so $c=0$. Thus $\widehat u\perp\widehat v$, and $N(1,z)=\sqrt{1+|z|^2}$. In this way,
\[
\varepsilon\le\delta_n=\sup_{|z|\le1}|N_n(1,z)-N(1,z)|
\le\eta_n\sup_{|z|\le1}(1+|z|)=2\eta_n\longrightarrow0.
\]
But $\varepsilon>0$ is fixed in advance, while the right-hand side tends to $0$, which is a contradiction. So the assumption that $\delta_n\not\to0$ is false, so $\delta_n\to0$ holds for the entire sequence, not merely for some subsequence. We have
\[
\sup_{0\le r\le1}\left|M(u_n,rv_n)-\sqrt{1+r^2}\right|
\le\sup_{\substack{0\le r\le1\\\zeta\in\T}}
\left|N_n(1,r\zeta)-\sqrt{1+r^2}\right|=\delta_n.
\]
Using $u_n,v_n$ in the infimum gives, for $0\le r\le1$ and $2\le q\le\infty$,
\[
 R_{X_n}(r,q)\le\frac{M_q(u_n,rv_n)}{\sqrt{1+r^2}}
 \le\frac{M(u_n,rv_n)}{\sqrt{1+r^2}}
 \le1+\frac{\delta_n}{\sqrt{1+r^2}}\le1+\delta_n.
\]

Conjugation preserves $m$ and the maximum on $\T$.For $r>0$,
\[
 \norm{u+r\zeta v}=r\norm{v+r^{-1}\bar\zeta u}
 \quad\Longrightarrow\quad
 M_q(u,rv)=rM_q(v,r^{-1}u).
\]
By swapping $u,v$ in the lower bound, we obtain
\[
 1+H_q^X(r)=r\inf_{v,u\in S_X}M_q(v,r^{-1}u)
 =r\bigl(1+H_q^X(r^{-1})\bigr).
\]
Using $\sqrt{1+r^2}=r\sqrt{1+r^{-2}}$, we obtain $R_X(r,q)=R_X(r^{-1},q)$, and
\[
 \begin{aligned}
 \sup_{\substack{r\ge0\\2\le q\le\infty}}|R_{X_n}(r,q)-1|
 &=\sup_{\substack{0\le r\le1\\2\le q\le\infty}}|R_{X_n}(r,q)-1|\\
 &\le\max\left\{1-C_{NJ}(X_n)^{-1/2},\,\delta_n\right\}\longrightarrow0.
 \end{aligned}
\]
If $\DC(X)=2$ and $\dim_{\C}X\ge2$, then by Theorem~\ref{hilb-rigid}, $X$ itself is a Hilbert space, and hence $C_{NJ}(X)=1$. Let $\{u,v\}$ be an orthonormal pair of vectors; then for every $\zeta\in\T$, we have $\norm{u+r\zeta v}^2=1+r^2$. Therefore, when $2\le q<\infty$,
\[
M_q(u,rv)=\left(\int_\T(1+r^2)^{q/2}\,dm(\zeta)\right)^{1/q}
=\sqrt{1+r^2}=M_\infty(u,rv).
\]
Combining the lower bound above with this pair of $u,v$, we have
\[
\sqrt{1+r^2}\le1+H_q^X(r)\le M_q(u,rv)=\sqrt{1+r^2}.
\]
Thus $H_q^X(r)=\sqrt{1+r^2}-1$ holds for all $r\ge0$ and $2\le q\le\infty$.\qedhere
}
\end{proof}

\begin{proposition}\label{Lpmod}
Let $2\le p<\infty$ and $p\le q\le\infty$. If a complex $L_p(\mu)$ space contains two unit functions with disjoint supports up to null sets, then for every $r\ge0$,
\[
 H_q^{L_p(\mu)}(r)=(1+r^p)^{1/p}-1 .
\]
On every nonzero complex subspace $Y$ of any $L_p(\mu)$, equipped with the inherited norm, one has
\[
 \DW_{C,q}(Y)\le\frac94-\big[(1+2^{-p})^{1/p}-1\big]^2.
\]
For the space $L_1(\T)$,
\[
 H_q^{L_1(\T)}(r)=\int_\T|1+r\zeta|\,dm(\zeta)-1
 \qquad(1\le q\le\infty,\ r\ge0).
\]
\end{proposition}
\begin{proof}
Fix $r\ge0$. Since $m(\T)=1$, H\"older's inequality
\cite[Chapter~1, Theorem~1.1]{SteinShakarchiFA} gives
$M_s(x,y)\le M_t(x,y)$ for $1\le s\le t\le\infty$.

\proofheading{The modulus of $L_p(\mu)$.}
Let $X=L_p(\Omega,\mu)$. If $u_0,v_0\in S_X$ have disjoint supports, then
for every $\zeta\in\T$,
\[
 \norm{u_0+r\zeta v_0}_p^p
 =\int_\Omega(|u_0|^p+r^p|v_0|^p)\,d\mu=1+r^p.
\]
Hence $M_q(u_0,rv_0)=(1+r^p)^{1/p}$, including $q=\infty$.
For $a,b\in\C$, the monotonicity of the means, $\int_\T\zeta\,dm(\zeta)=0$
and $p/2\ge1$ give
\[
 \begin{aligned}
 \int_\T|a+\zeta b|^p\,dm(\zeta)
 &\ge\left(\int_\T|a+\zeta b|^2\,dm(\zeta)\right)^{p/2}\\
 &=(|a|^2+|b|^2)^{p/2}\ge|a|^p+|b|^p.
 \end{aligned}
\]
For $u,v\in S_X$, choose measurable representatives and set
$A=\{|u|+|v|>0\}$. The restriction $\mu|_A$ is $\sigma$-finite since
\[
 A=\bigcup_{k\ge1}A_k,\quad A_k=\{|u|^p+|v|^p\ge1/k\},\quad
 \mu(A_k)\le k\int_\Omega(|u|^p+|v|^p)\,d\mu=2k.
\]
By Tonelli's theorem \cite[Chapter~6, proof of Theorem~3.3]{SteinShakarchiReal}
and the scalar estimate,
\[
 \begin{aligned}
 M_p(u,rv)^p
 &=\int_\T\int_A|u+r\zeta v|^p\,d\mu\,dm(\zeta)\\
 &=\int_A\int_\T|u+r\zeta v|^p\,dm(\zeta)\,d\mu\\
 &\ge\int_A(|u|^p+r^p|v|^p)\,d\mu=1+r^p.
 \end{aligned}
\]
Since $q\ge p$, we have $M_q(u,rv)\ge M_p(u,rv)\ge(1+r^p)^{1/p}$.
If there exist disjoint pairs $u_0,v_0$, then
\[
 1+H_q^X(r)=\inf_{u,v\in S_X}M_q(u,rv)=M_q(u_0,rv_0)=(1+r^p)^{1/p}.
\]

\proofheading{Subspaces of $L_p(\mu)$.}
For a nonzero complex subspace $Y\subseteq X$, let $Z=\overline Y$.
Since $S_Y\subseteq S_Z\subseteq S_X$, the preceding lower bound gives
\[
 H_q^Y(r)\ge H_q^Z(r)\ge(1+r^p)^{1/p}-1\ge0.
\]
By restricting the supremum in the definition and applying Theorem~\ref{one-radius} to $Z$,
\[
 \DW_{C,q}(Y)\le\DW_{C,q}(Z)
 \le\frac94-\bigl(H_q^Z(1/2)\bigr)^2
 \le\frac94-\bigl[(1+2^{-p})^{1/p}-1\bigr]^2.
\]

\proofheading{The modulus of $L_1(\T)$.}
Let $1\le q\le\infty$. Take $U(z)=1$ and $V(z)=z$ in $S_{L_1(\T)}$.
Rotation invariance gives
\[
 \norm{U+r\zeta V}_1=\int_\T|1+r\zeta z|\,dm(z)
 =\int_\T|1+r\eta|\,dm(\eta)=:I(r)\qquad(\zeta\in\T).
\]
Thus $M_q(U,rV)=I(r)$. For $u,v\in S_{L_1(\T)}$, the argument in the proof
of Theorem~\ref{one} applies for every $r\ge0$, where $|u|+r|v|$ is an integrable control function on $\T^2$. Therefore
\[
 \begin{aligned}
 M_q(u,rv)&\ge M_1(u,rv)
 =\int_\T\int_\T\bigl|\,|u(z)|+r\zeta|v(z)|\,\bigr|\,dm(z)\,dm(\zeta)\\
 &\ge\int_\T\left|\int_\T\bigl(|u(z)|+r\zeta|v(z)|\bigr)\,dm(z)\right|dm(\zeta)
 =I(r).
 \end{aligned}
\]
The pair $(U,V)$ attains the infimum, so $1+H_q^{L_1(\T)}(r)=I(r)$.\qedhere
\end{proof}

For $X=c_0$ or $\ell_\infty^2$, when $1\le q\le\infty$ and $r\ge0$, the averaging and phase invariance yield
\[
 M_q(u,rv)\ge1,\qquad M_q(u,rv)=M_q(rv,u)\ge r
 \qquad(u,v\in S_X).
\]
The coordinate vectors satisfy
\[
 \norm{e_1+r\zeta e_2}_\infty=\max\{1,r\}\qquad(\zeta\in\T).
\]
Consequently,
\[
 H_q^{c_0}(r)=H_q^{\ell_\infty^2}(r)=\max\{1,r\}-1
 \qquad(1\le q\le\infty,\ r\ge0).
\]
By Corollary~\ref{means},
\[
 \DW_{C,q}(\ell_\infty^2)<\frac94=\DW_{C,q}(c_0)
 \qquad(1\le q<\infty).
\]
Therefore, for any finite $q$, the family of complex convexity moduli cannot determine $\DW_{C,q}(X)$.

\needspace{15\baselineskip}
\subsection{Comparison with the phase-orbit quotient}
For $x,y\in X$, define the distance between their phase orbits by
\[
 d(x,y):=\min_{\zeta\in\T}\norm{x-\zeta y}.
\]
The map $\zeta\mapsto\norm{x-\zeta y}$ is continuous on the compact
circle $\T$, so the minimum is attained. In particular,
\[
 d(x,y)=0
 \quad\Longleftrightarrow\quad
 x=\zeta y\quad\text{for some }\zeta\in\T.
\]
The induced metric on the orbit space $X/\T$ is used by
Alaifari and Grohs \cite[Section~1]{AG}.
For $\dim_{\C}X\ge2$, define
\[
 \DW_{\mathrm{proj}}(X):=
 \sup_{\substack{x,y\in X\setminus\{0\}\\d(x,y)>0}}
 (\norm{x}+\norm{y})
 \frac{d\left(\dfrac{x}{\norm{x}},\dfrac{y}{\norm{y}}\right)}{d(x,y)}.
\]
{ In the one-dimensional case, the unit sphere is a phase orbit. For nonzero $x,y$, we have $d(x,y)=|\norm{x}-\norm{y}|$, so the same formula gives zero for all pairs of norms that differ.}

\begin{proposition}\label{orbit}
Let $X$ be a complex Banach space with $\dim_{\C}X\ge2$. Then
$2\le\DW_{\mathrm{proj}}(X)\le\DW(X)$. If $H$ is a complex Hilbert space of dimension at least two, then $\DW_{\mathrm{proj}}(H)=2$. Moreover,
\[
 \DW_{\mathrm{proj}}(\ell_1^2)=\DW_{\mathrm{proj}}(\ell_\infty^2)=4.
\]
\end{proposition}
\begin{proof}
\leavevmode\par\nopagebreak[4]\proofheading{General bounds.}
Since $\dim_{\C}X\ge2$, we can choose linearly independent $u,v\in S_X$.
Thus $d(u,v)>0$, and taking $x=u$, $y=v$ gives
\[
 \DW_{\mathrm{proj}}(X)\ge
 (\norm{u}+\norm{v})\frac{d(u,v)}{d(u,v)}=2.
\]
For arbitrary nonzero $x,y$ with $d(x,y)>0$, let
\[
 a=\norm{x},\qquad b=\norm{y},\qquad
 u=\widehat x=\frac{x}{a},\qquad v=\widehat y=\frac{y}{b}.
\]
Choose $\zeta_0\in\T$ with $\norm{x-\zeta_0 y}=d(x,y)$.
Then $d(u,v)\le\norm{u-\zeta_0v}$. Since $x\ne\zeta_0 y$ and
$\norm{\zeta_0 y}=b$, the definition of $\DW(X)$ gives
\[
 \begin{aligned}
 (a+b)\frac{d(u,v)}{d(x,y)}
 &\le\frac{a+b}{\norm{x-\zeta_0 y}}\norm{u-\zeta_0 v}\\
 &=\frac{\norm{x}+\norm{\zeta_0 y}}{\norm{x-\zeta_0 y}}
 \left\|\frac{x}{\norm{x}}-\frac{\zeta_0 y}{\norm{\zeta_0 y}}\right\|
 \le\DW(X).
 \end{aligned}
\]
Taking the supremum yields $\DW_{\mathrm{proj}}(X)\le\DW(X)$.

\proofheading{Hilbert spaces.}
Let $X=H$. For $x,y\in H\setminus\{0\}$ with $d(x,y)>0$, using the above notation $a,b,u,v$, and letting $c=|\langle u,v\rangle|\in[0,1]$. With the inner product is linear in the first variable,
\[
 \norm{au-\zeta bv}^2
 =a^2+b^2-2ab\operatorname{Re}\bigl(\bar\zeta\langle u,v\rangle\bigr).
\]
The maximum of $\operatorname{Re}(\bar\zeta\langle u,v\rangle)$ over
$\T$ is $c$, attained at $\zeta=\langle u,v\rangle/c$ if $c>0$
and at every $\zeta\in\T$ if $c=0$. Thus
\[
 \begin{aligned}
 d(x,y)^2&=\min_{\zeta\in\T}\norm{au-\zeta bv}^2=a^2+b^2-2abc,\\
 d(u,v)^2&=\min_{\zeta\in\T}\norm{u-\zeta v}^2=2(1-c).
 \end{aligned}
\]
It follows that
\[
 \begin{aligned}
 4d(x,y)^2-(a+b)^2d(u,v)^2
 &=4(a^2+b^2-2abc)-2(a+b)^2(1-c)\\
 &=2(a-b)^2(1+c)\ge0.
 \end{aligned}
\]
Taking square roots and dividing by $d(x,y)>0$ gives
\[
 (a+b)\frac{d(u,v)}{d(x,y)}\le2.
\]
Equality holds for $a=b=1$ and linearly independent $u,v\in S_H$.
Hence $\DW_{\mathrm{proj}}(H)=2$.

\proofheading{The planes $\ell_1^2$ and $\ell_\infty^2$.}
From the comparison just proved and the calculations in the proof, it follows that
Corollary~\ref{duality},
\[
 \DW_{\mathrm{proj}}(X)\le\DW(X)=4
 \qquad\bigl(X\in\{\ell_1^2,\ell_\infty^2\}\bigr).
\]
For the lower bounds, observe that for $s,t\ge0$ and $\zeta\in\T$,
\[
 |s-\zeta t|^2=(s-t)^2+2st(1-\operatorname{Re}\zeta)\ge(s-t)^2.
\]
Therefore, for vectors with nonnegative coordinates, $\zeta=1$ simultaneously minimizes the absolute value of each coordinate difference. This holds for the original and normalized vectors in each of the following pairs.

In $\ell_1^2$, take $x=(1,\varepsilon)$ and $y=(1,0)$ with $\varepsilon>0$.
Then
\[
 a=1+\varepsilon,\qquad b=1,\qquad
 u=\frac{(1,\varepsilon)}{1+\varepsilon},\qquad v=(1,0).
\]
It follows that
\[
 \begin{aligned}
 d(x,y)&=\min_{\zeta\in\T}\bigl(|1-\zeta|+\varepsilon\bigr)=\varepsilon,\\
 d(u,v)&=\min_{\zeta\in\T}\left(
 \left|\frac{1}{1+\varepsilon}-\zeta\right|
 +\frac{\varepsilon}{1+\varepsilon}\right)\\
 &=\left|\frac{1}{1+\varepsilon}-1\right|
 +\frac{\varepsilon}{1+\varepsilon}
 =\frac{2\varepsilon}{1+\varepsilon}.
 \end{aligned}
\]

In $\ell_\infty^2$, set $x=(1,1)$ and $y=(1-\varepsilon,1+\varepsilon)$
for $0<\varepsilon<1$.
Let $a=\|x\|=1$, $b=\|y\|=1+\varepsilon$, and define the normalized vectors
\[
u=(1,1),\qquad v=\left(\frac{1-\varepsilon}{1+\varepsilon},1\right).
\]
Choosing the optimal phase $\zeta\in\mathbb T$, we obtain
\[
d(x,y)=\max\{|1-\zeta(1-\varepsilon)|,|1-\zeta(1+\varepsilon)|\}=\varepsilon.
\]
For the pair $u,v$, the same choice of phase gives
\[
d(u,v)=\frac{2\varepsilon}{1+\varepsilon}.
\]

In both cases $d(x,y)=\varepsilon>0$ and
\[
 \DW_{\mathrm{proj}}(X)\ge
 (a+b)\frac{d(u,v)}{d(x,y)}
 =\frac{2+\varepsilon}{\varepsilon}\,
 \frac{2\varepsilon}{1+\varepsilon}
 =\frac{2(2+\varepsilon)}{1+\varepsilon}
 \longrightarrow4\qquad(\varepsilon\downarrow0).
\]
Together with the upper bound, this yields
$\DW_{\mathrm{proj}}(\ell_1^2)=\DW_{\mathrm{proj}}(\ell_\infty^2)=4$.\qedhere
\end{proof}

Using $M_q\ge M_1$ in the first-mean estimate from the proof of
Theorem~\ref{one}, and the bound $M_q(u,rv)\ge r$ for unit vectors, we obtain
\[
 H_q^{\ell_1^2}(r)\ge
 \begin{cases}
 r^2/4,&0<r\le1,\\
 r-1,&r>1,
 \end{cases}
 \qquad(1\le q\le\infty).
\]
Hence $H_q^{\ell_1^2}(r)>0$ for every $r>0$ and $1\le q\le\infty$,
while $\DW_{\mathrm{proj}}(\ell_1^2)=4$.

\section{Open problems}
The exact value of $\DC(\ell_1^2)$ remains open.
In particular, is the lower bound in \eqref{onebound} sharp?

For any sequence $(X_n)$ of nonzero complex Banach spaces, Corollary~\ref{nj-stability} establishes the equivalence
\[
 \DC(X_n)\to2
 \quad\Longleftrightarrow\quad
 C_{NJ}(X_n)\to1.
\]
It remains to obtain explicit dimension-independent estimates relating
$C_{NJ}(X)-1$ and $\DC(X)-2$, and to determine their optimal asymptotic orders.

Corollary~\ref{means} gives
\[
 \DW_{C,4}(\ell_4^2)=2<\DC(\ell_4^2).
\]
For each $1\le q<\infty$, characterize the complex Banach spaces $X$
satisfying $\DW_{C,q}(X)=2$.

\section*{Acknowledgements}
\addcontentsline{toc}{section}{Acknowledgements}

Research supported by the National Natural Science Foundation of China (Nos.12471130; 11771126).

\begingroup
\hypersetup{linkcolor=black,urlcolor=black}

\endgroup
\end{document}